\documentclass[a4paper,11pt]{amsart}

\usepackage[a4paper,left=35.5mm,top=31.6mm,
textwidth=139mm,textheight=249.2mm,
headheight=14pt,headsep=8mm,footskip=10mm]{geometry}

\usepackage[english,ngerman]{babel}
\usepackage{array,tikz,libertine,enumitem}
\usepackage[hypertexnames=false]{hyperref}

\numberwithin{equation}{section}
\numberwithin{table}{section}
\numberwithin{figure}{section}
\makeatletter
\@addtoreset{section}{part} 
\@addtoreset{equation}{part}
\@addtoreset{figure}{part}
\@addtoreset{table}{part}
\@addtoreset{footnote}{section}
\makeatother
\newcommand\invisiblepart[1]{%
  \refstepcounter{part}%
  \addcontentsline{toc}{part}{#1}%
}
\makeatletter
\let\@cleartopmattertags\relax
\makeatother

\newif\ifen
\newcommand{\en}[1]{\ifen#1\fi} 
\newcommand{\de}[1]{\ifen\else#1\fi} 

\newtheorem{defi}{\en{Definition}\de{Definition}}[section]
\newtheorem{lem}[defi]{\en{Lemma}\de{Lemma}}
\newtheorem{thm}[defi]{\en{Proposition}\de{Satz}}

\newtheorem{bem}[defi]{\en{Remark}\de{Bemerkung}}
\usepackage{mdframed}
\definecolor{lightergray}{rgb}{0.9, 0.9, 0.9}
\newmdtheoremenv[innertopmargin=0pt, backgroundcolor=lightergray, linecolor=gray, linewidth=1pt, topline=false, bottomline=false]{theo}[defi]{\en{Theorem}\de{Theorem}}

\usepackage{fancyhdr}
\makeatletter
  \def\section{\@startsection{section}{1}%
    \z@{.7\linespacing\@plus\linespacing}{.6\linespacing}%
    {\Large\normalfont\scshape\bfseries\centering}}
\makeatother

\newcommand{\ko}{\en{.}\de{{,}}} 
\newcommand{\im}{\operatorname{Im}} 
\newcommand{\kommentInh}[2]{{\noindent\textbf{\ref{\en{EN}#1}.~~~\nameref{\en{EN}#1}~~\dotfill~~\pageref{\en{EN}#1}}\par\vspace*{1.5pt}
\noindent\narrower\narrower{\itshape #2 }\par\vspace*{7pt}}}
\def\lk{\mathopen{}\left(}
\def\rk{\right)\mathclose{}}

  \usepackage{framed}
 \usetikzlibrary{patterns}
 \usepackage{float}
 \def\und{\en{and}\de{und}}
 \def\mitt{\en{with}\de{mit}}

\newcommand{\transl}[3]{\ifen#1\else#3\fi}

\begin{document}

\title{\large{A detailed proof of Ramanujan's $\pi$ formula\\using basic complex analysis}\\[2ex]
        \hrule~\\[2ex]
        \large{Ein ausführlicher Beweis von Ramanujans $\pi$-Formel\\mit elementarer Funktionentheorie}}

    \author{Lorenz Milla, 12/2026 }

  \entrue
  \invisiblepart{English version}
  \selectlanguage{ngerman}

\maketitle

\thispagestyle{empty}
\vspace*{2cm}
\label{\en{EN}titlepage}

{\narrower\narrower\narrower{
\noindent{\scshape Abstract.} In this paper we give a new proof of Ramanujan's fastest series for $1/\pi$ -- in much more detail, using elementary methods of complex analysis and real analysis.
$$\frac{1}{\pi} = \frac{2\sqrt{2}}{9801}\cdot\sum_{n=0}^\infty \frac{(4n)!}{(n!)^4}\cdot\frac{1103 + 26390 n}{ 396^{4n}}$$
The proof builds on our detailed proof \cite{\en{EN}Milla} of the Chudnovsky formula. All advanced theorems we need (e.g. the Picard Fuchs differential equation) are proved in detail (either here or in \cite{\en{EN}Milla}). Only in the tenth chapter do we refer to external literature.

\vspace*{2mm}
{\begin{center}\emph{English version:
pp.~\pageref{ENtitlepage}--\pageref{ENliterat}
}\end{center}}

\vspace*{1.5cm}

\noindent{\scshape Zusammenfassung.} In diesem Aufsatz wird Ramanujans schnellste Reihe für $1/\pi$ erneut bewiesen -- wesentlich ausführlicher, mit elementaren Methoden der Funktionentheorie und der Analysis.
$$\frac{1}{\pi} = \frac{2\sqrt{2}}{9801}\cdot\sum_{n=0}^\infty \frac{(4n)!}{(n!)^4}\cdot\frac{1103 + 26390 n}{ 396^{4n}}$$
Der Beweis baut auf unserem ausführlichen Beweis \cite{\en{EN}Milla} der Chudnovsky-Formel auf. Alle benötigten fortgeschrittenen Sätze (z.B. die Picard-Fuchs-Differentialgleichung) werden (hier oder in \cite{\en{EN}Milla}) ausführlich bewiesen. Nur im zehnten Kapitel verweisen wir auf externe Quellen.

\vspace*{2mm}
{\begin{center}\emph{Deutsche Version:
S.~\pageref{titlepage}--\pageref{literat}
}\end{center}}

~
}}

\vfill\pagebreak
\en{\selectlanguage{english}}\de{\selectlanguage{ngerman}}
\fancyhead[OL]{\emph{\thesection.~\leftmark}}
\section*{\en{Introduction}\de{Einleitung}}\label{\en{EN}kapEinleitung}
\renewcommand{\leftmark}{\en{Introduction}\de{Einleitung}}
 \transl{In 1914, Srinivasa Ramanujan published seventeen hypergeometric series for $1/\pi$ in \cite[eq.~(28)--(44)]{\en{EN}rama1914}. The fastest of them, eq.~(44), }%
{}%
{Im Jahr 1914 veröffentlichte Srinivasa Ramanujan in \cite[Gl.~(28)--(44)]{\en{EN}rama1914} siebzehn hypergeometrische Reihen für $1/\pi$. Die schnellste davon, Gl.~(44),}
\transl{reads in today's notation }%
{}{lautet in heutiger Notation}
\begin{align}
    \frac{1}{\pi} = \frac{2\sqrt{2}}{9801}\cdot \sum_{n=0}^\infty \frac{(4n)!}{(n!)^4}\cdot \frac{1103 + 26390 n}{ 396^{4n}}.\label{\en{EN}ramaformel}
\end{align}
\transl{It yields $\log_{10}(99^4)\approx 7.98$ decimal places per term. In 1985, Bill Gos\-per used this formula to compute the continued fraction expansion of $\pi$ (and, as a by-product, its decimals) to an unprecedented precision of $17\cdot 10^6$ decimal places. The first proof of this formula is due to Jonathan and Peter Borwein \cite{\en{EN}Borwein:1987:agm}, so at the time of Gosper's computation the formula had not yet been proven. }%
{}%
{Sie liefert pro Summand $\log_{10}(99^4)\approx 7{,}98$ Dezimalen. Im Jahr 1985 berechnete Bill Gos\-per mit dieser Formel die Kettenbruchentwicklung von $\pi$ (und als Nebenprodukt auch die Dezimalen) auf eine damals unerreichte Genauigkeit von $17\cdot 10^6$ Dezimalen. Der erste Beweis dieser Formel stammt von Jonathan und Peter Borwein \cite{\en{EN}Borwein:1987:agm}, zum Zeitpunkt von Gospers Berechnung war die Formel also noch nicht bewiesen.}

\transl{In practice, Ramanujan's formula is still the second-fastest known method for computing $\pi$, after the Chudnovsky formula. The Chudnovsky formula yields $\log_{10}(53360^3)\approx 14.18$ decimal digits per term and reads}%
{}%
{In der Praxis stellt die Ramanujan-Formel, nach der Chudnovsky-Formel, immer noch das zweitschnellste bekannte Verfahren zur Berechnung von $\pi$ dar. Die Chudnovsky-Formel liefert $\log_{10}(53360^3)\approx14{,}18$ Dezimalen pro Summand und lautet}
$$\frac{1}{\pi} = 12\cdot\sum_{n=0}^\infty \frac{(-1)^n(6n)!}{(3n)!(n!)^3}\cdot \frac{13591409 + 545140134 n}{ 640320^{3n+3/2}}.$$

\transl{In \cite{\en{EN}Milla} we have already given a detailed proof of the Chudnovsky formula using complex analysis and real analysis. The present paper proves the Ramanujan formula (building on the Chudnovsky proof) in just as much detail, again using complex analysis and real analysis. Propositions that were proven in \cite{\en{EN}Milla} are not proven again here. The notation, however, carries over seamlessly, like a sequel. }%
{}%
{In \cite{\en{EN}Milla} haben wir bereits einen ausführlichen Beweis der Chudnovsky-Formel mit Funktionentheorie und Analysis geführt. Der vorliegende Aufsatz beweist (aufbauend auf dem Chudnovsky-Beweis) die Ramanujan-Formel genauso ausführlich, ebenfalls mit Funktionentheorie und Analysis. Sätze, die in \cite{\en{EN}Milla} bewiesen wurden, werden hier nicht erneut bewiesen. Die Notation greift aber nahtlos, wie eine Fortsetzung.}

\transl{For $\tau$ in the upper half-plane $\mathbb H$ (i.e.\ $\im(\tau)>0)$, we use the nor\-malized Eisenstein series $E_k$ and the discriminant
$\Delta(\tau)=\frac{(2\pi)^{12}}{1728}\left(E_4(\tau)^3-E_6(\tau)^2\right)$ to define the coordinates $s$, $w$ and $v$ as follows: }%
{}%
{Für $\tau$ in der oberen Halbebene $\mathbb H$ (d.h. $\im(\tau)>0)$ definieren wir mit Hilfe der nor\-mierten Eisensteinreihen $E_k$ und der Diskriminante
$\Delta(\tau)=\frac{(2\pi)^{12}}{1728}\left(E_4(\tau)^3-E_6(\tau)^2\right)$ die Koordinaten $s$, $w$ und $v$ wie folgt:}
$$    s = 64\frac{\Delta(2\tau)}{\Delta(\tau)},\qquad
      w = \frac{4s}{(1+s)^2},\qquad
      v = \frac{1}{w}.$$
      
\transl{In Thm.~\ref{\en{EN}theoJt} we prove that $J=\frac{(1+4s)^3}{27s}$, using only the half-period values of the Weierstraß $\wp$ function and Liouville's theorem. Furthermore, we define $s_2$ and $\lambda$ in terms of $s$ and the Eisenstein series: }%
{}%
{In Thm.~\ref{\en{EN}theoJt} beweisen wir nur mit Hilfe der Halbwerte der Weierstraß'schen $\wp$-Funktion und des Satzes von Liouville, dass $J=\frac{(1+4s)^3}{27s}$ gilt. Weiter definieren wir $s_2$ und $\lambda$ mit Hilfe von $s$ und den Eisensteinreihen:}
\begin{align*}
    s_2(\tau) = \frac{E_4(\tau)}{E_6(\tau)}\cdot\left(E_2(\tau)-\frac{3}{\pi \im(\tau)}\right), \quad
    \lambda(\tau) = \frac{1-2s}{6(1-s)}-\frac{(1+s)(1-8s)}{6(1+4s)(1-s)}\cdot s_2(\tau).
\end{align*}

\transl{We prove the Picard Fuchs differential equation for holomorphic families of lattices (Lemma~\ref{\en{EN}lemPQRholom}). All further auxiliary results are also proven completely (either here or in the proof \cite{\en{EN}Milla} of the Chudnovsky formula), up to the Main Theorem: }%
{}%
{Wir beweisen die Picard-Fuchs-Differentialgleichung für holomorphe Gitterfamilien (Lemma~\ref{\en{EN}lemPQRholom}). Auch alle weiteren Hilfssätze werden (entweder hier oder im Beweis \cite{\en{EN}Milla} der Chudnovsky-Formel) vollständig bewiesen, bis zum Hauptsatz:}\vspace*{2mm}
\begin{theo}[=Theorem~\ref{\en{EN}theowfstr}] \transl{For all $\tau$ with $\im(\tau)>1$ we have: }%
{}{Für alle $\tau$ mit $\im(\tau)>1$ gilt:} \label{\en{EN}theoeinlei}
\begin{align*}
    \frac{1}{2\pi\im(\tau)\sqrt{1-w}} &= \sum_{n=0}^{\infty} \frac{(4n)!}{(n!)^4}\cdot \frac{n+\lambda(\tau)}{ (256v)^n}.
\end{align*}
\transl{Here $\sqrt{\phantom{J}}$ is the principal branch of the square root. The equation also holds for $\tau=i$ if $\lambda(\tau)$ is continuously extended to this point.}%
{}{Dabei ist $\sqrt{\phantom{J}}$ der Hauptzweig der Quadratwurzel. Die Gleichung gilt auch für $\tau=i$, wenn man $\lambda(\tau)$ dort stetig fortsetzt.}
\end{theo}\vspace*{2mm}

\transl{Only \emph{after this} do we need (in the proofs of Props.~\ref{\en{EN}SatzJProdGanz} and \ref{\en{EN}lambdaratio}) some knowledge of algebra and modular polynomials in order to prove that for certain values of $\tau$: }%
{}{\emph{Danach} erst benötigen wir (in den Beweisen der Sätze \ref{\en{EN}SatzJProdGanz} und \ref{\en{EN}lambdaratio}) etwas Wissen über Algebra und Modulpolynome, um zu beweisen, dass für gewisse Werte von $\tau$ gilt:}
$$1728J(\tau)\cdot1728J(2\tau)\in\mathbb Z,\qquad \lambda(\tau)\in\mathbb Q.$$
\transl{Here (and nowhere else) we refer to external literature. After that, we prove an explicit bound for the denominator of $\lambda$ and can thus compute exactly $v=v(\tau)= 99^4$ and $\lambda(\tau) = \frac{1103}{26390}$ for $\tau=\frac{i\sqrt{58}}{2}$. This yields Ramanujan's formula (\ref{\en{EN}ramaformel}) and eleven further rational hypergeometric formulae for $1/\pi$ in Thm.~\ref{\en{EN}theoformeln12}. }%
{}%
{Hier (und nirgendwo sonst) verweisen wir auf externe Literatur. Danach beweisen wir für den Nenner von $\lambda$ eine explizite Schranke und können somit für $\tau=\frac{i\sqrt{58}}{2}$ exakt $v=v(\tau)= 99^4$ und $\lambda(\tau) = \frac{1103}{26390}$ berechnen. Daraus folgt Ramanujans Formel (\ref{\en{EN}ramaformel}) und weitere elf rationale hypergeometrische Formeln für $1/\pi$ in Thm.~\ref{\en{EN}theoformeln12}.}

\transl{An overview of all 36 known rational hypergeometric series for $1/\pi$ is given by Henri Cohen and Jesús Guillera in \cite[p.~7]{\en{EN}CohenGuillera}. A great inspiration to me was the article \cite{\en{EN}CGG} by Imin Chen, Gleb Glebov and Ritesh Goenka, which is also the source of the formulation of the Picard Fuchs differential equation (they use $t=-1/s$). }%
{}%
{Ein Überblick über alle 36 bekannten rationalen hypergeometrischen Reihen für $1/\pi$ findet sich bei Henri Cohen und Jesús Guillera in \cite[S.~7]{\en{EN}CohenGuillera}. Eine große Inspiration war mir der Artikel \cite{\en{EN}CGG} von Imin Chen, Gleb Glebov und Ritesh Goenka, von dort stammt auch die Formulierung der Picard-Fuchs-Differentialgleichung (sie nutzen $t=-1/s$).}

\section*{\en{Commented Table of Contents}\de{Kommentiertes Inhaltsverzeichnis}}\label{\en{EN}kapInhalt}
 \vspace*{0.2cm}

{\noindent\textbf{\nameref{\en{EN}kapEinleitung}~~\dotfill~~\pageref{\en{EN}kapEinleitung}}\par\vspace*{8pt}}

\kommentInh{kapGrundlagen}{\transl{Supplementing the preliminaries in the Chudnovsky proof \cite{\en{EN}Milla}, we use the half-period values of the Weierstraß $\wp$ function to prove that the discriminant satisfies $\Delta\neq 0$ and that for the coordinate $s=\frac{64\Delta(2\tau)}{\Delta(\tau)}$ we have $J=\frac{(1+4s)^3}{27s}$. }%
{}{Ergänzend zu den Grundlagen im Chudnovsky-Beweis \cite{\en{EN}Milla} beweisen wir mit Hilfe der Halbwerte der Weierstraß'schen $\wp$-Funktion, dass die Diskriminante $\Delta\neq 0$ ist und dass für die Koordinate $s=\frac{64\Delta(2\tau)}{\Delta(\tau)}$ gilt: $J=\frac{(1+4s)^3}{27s}$.}}

\kommentInh{kapDGLperiod}{\transl{For holomorphic families of lattices $L(\xi)$ with Weierstraß invariants $A(\xi):=g_2(L(\xi))$ and $B(\xi):=g_3(L(\xi))$, we prove the Picard Fuchs differential equation for the periods and quasi-periods of $L(\xi)$. }%
{}{Wir beweisen für holomorphe Gitterfamilien $L(\xi)$ mit Weierstraß-Invarianten $A(\xi):=g_2(L(\xi))$ und $B(\xi):=g_3(L(\xi))$ die Picard-Fuchs-Differentialgleichung der Perioden und Quasiperioden von $L(\xi)$.}}

\kommentInh{kapProd}{\transl{In this chapter we use the Picard Fuchs differential equation of the family of lattices $L_\tau$ to prove the derivatives of the Eisenstein series and the product representations of $\Delta$ and of $s$. }%
{}{In diesem Kapitel nutzen wir die Picard-Fuchs-Differentialgleichung der Gitterfamilie $L_\tau$, um die Ableitungen der Eisensteinreihen und die Produktdarstellungen von $\Delta$ und von $s$ zu beweisen.}}

\kommentInh{kapHalbebene}{\transl{We prove some estimates that hold for $\im(\tau)>1$. These show that all denominators in the following chapters are nonzero. }%
{}{Wir beweisen einige Abschätzungen, die für $\im(\tau)>1$ gelten. Diese begründen, dass in den folgenden Kapiteln alle Nenner ungleich Null sind.}}

\kommentInh{kapKurvenGitter}{\transl{We define a family $\widehat{E}(s)$ of elliptic curves with suitable Weierstraß invariants. Then we construct the associated period lattice $\widehat{L}(s)$ and determine the coefficients of the Picard Fuchs differential equa\-tion for $\widehat{L}(s)$. }%
{}{Wir definieren eine Familie $\widehat{E}(s)$ elliptischer Kurven mit passenden Weierstraß-Invarianten. Dann konstruieren wir das zugehörige Periodengitter $\widehat{L}(s)$ und ermitteln die Koeffizienten der Picard-Fuchs-Differentialglei\-chung für $\widehat{L}(s)$.}}

\kommentInh{kapHyperDarstPeriode}{\transl{In this chapter we prove a representation of $\widehat{\omega_1}(s)^2$ as a hypergeometric ${_3F_2}$ series, which also yields a representation of $E_6/E_4$ as a ${_3F_2}$ series. }%
{}{In diesem Kapitel beweisen wir eine Darstellung von $\widehat{\omega_1}(s)^2$ als hypergeometrische ${_3F_2}$-Reihe, was auch eine Darstellung von $E_6/E_4$ als ${_3F_2}$-Reihe liefert.}}

\kommentInh{kapHauptsatz}{\transl{We prove the Main Theorem (Introduction, Thm.~\ref{\en{EN}theoeinlei}) for $\tau$ with $\im(\tau)>1$. }%
{}{Wir beweisen den Hauptsatz (Thm.~\ref{\en{EN}theoeinlei} aus der Einleitung) für $\tau$ mit $\im(\tau)>1$.}}

\kommentInh{kapforts}{\transl{We study the limit $\tau\rightarrow i$, extend the range of validity of the Main Theorem to this point, and obtain a further formula for $\pi$. }%
{}{Wir untersuchen den Grenzwert $\tau\rightarrow i$, erweitern den Gültigkeitsbereich des Hauptsatzes dorthin, und erhalten eine weitere Formel für $\pi$.}}

\kommentInh{kapFricke}{\transl{We prove how $s$, $s_2$ and $\lambda$ transform under $\tau\rightarrow \frac{-1}{\tau}$ and $\tau\rightarrow \frac{-1}{2\tau}$. The invariance of $\lambda$ under $\tau\rightarrow \frac{-1}{2\tau}$ is needed to prove the rationality of $\lambda$ in Prop.~\ref{\en{EN}lambdaratio}. }%
{}{Wir beweisen das Transformationsverhalten von $s$, $s_2$ und $\lambda$ unter den Transformationen $\tau\rightarrow \frac{-1}{\tau}$ bzw. $\tau\rightarrow \frac{-1}{2\tau}$. Die Invarianz von $\lambda$ bei $\tau\rightarrow \frac{-1}{2\tau}$ benötigen wir für den Beweis der Rationalität von $\lambda$ in Satz \ref{\en{EN}lambdaratio}.}}

\kommentInh{kapWerteFormeln}{\transl{We determine the exact values of $v$ and $\lambda$ at certain points $\tau_N$. These values yield twelve formulae for $\pi$, among them Ramanujan's formula (\ref{\en{EN}ramaformel}). }%
{}{Wir ermitteln die exakten Werte von $v$ und $\lambda$ an bestimmten Stellen $\tau_N$. Aus diesen Werten folgen zwölf $\pi$-Formeln, darunter auch die Formel (\ref{\en{EN}ramaformel}) von Ramanujan.}}

{\noindent\textbf{\nameref{\en{EN}declAI}~~\dotfill~~\pageref{\en{EN}declAI}}\par\vspace*{8pt}}

{\noindent\textbf{\en{\hyperref[ENliterat]{References}}\de{\hyperref[literat]{Literatur}}~~\dotfill~~\pageref{\en{EN}literat}}\par}

\pagebreak
\section{\en{Preliminaries: Weierstraß \texorpdfstring{$\wp$}{p} Function and the Coordinate \texorpdfstring{$s$}{\emph{s}}}\de{Grundlagen: Weierstraß'sche \texorpdfstring{$\wp$}{p}-Funktion und die Koordinate \texorpdfstring{$s$}{\emph{s}}}}\label{\en{EN}kapGrundlagen}
\renewcommand{\leftmark}{\en{Preliminaries: Weierstraß $\wp$ Function and the Coordinate $s$}\de{Grundlagen: Weierstraß'sche $\wp$-Funktion und die Koordinate $s$}}
\transl{The preliminaries (definitions and proofs) can be found in }%
{}{Die Grundlagen (Definitionen und Beweise) stehen in} \cite[\en{sect.}\de{Kap.}~1-4]{\en{EN}Milla}.
\transl{In addition, we prove here that the discriminant satisfies $\Delta\neq 0$, and we introduce the coordinate }%
{}{Ergänzend beweisen wir hier, dass die Diskriminante $\Delta\neq 0$ ist und führen die Koordinate}
$$s=s(\tau):=64\frac{\Delta(2\tau)}{\Delta(\tau)}$$
\transl{and then prove Theorem \ref{\en{EN}theoJt} with the help of an auxiliary lemma. }%
{}{ein und beweisen dann Theorem \ref{\en{EN}theoJt} mit Hilfe eines Hilfslemmas.}

\begin{thm}\label{\en{EN}satzDeltaNull}
    \transl{For all lattices $L$ we have $\Delta(L)\neq 0$, more precisely: }%
    {}{Für alle Gitter $L$ gilt $\Delta(L)\neq 0$, genauer:}
    $$\Delta(L):=g_2(L)^3-27g_3(L)^2 = 16\,(e_1-e_2)^2(e_1-e_3)^2(e_2-e_3)^2\neq 0,$$
    \transl{where $e_{1;2;3}$ denote the pairwise distinct half-period values of $\wp(z;L)$. }%
    {}{wobei die $e_{1;2;3}$ die paarweise verschiedenen Halbwerte von $\wp(z;L)$ bezeichnen.}
\end{thm}
\begin{proof}
    \transl{By \cite[Props.~1.20 and~1.21]{\en{EN}Milla} we have: }%
    {}%
    {Nach \cite[Sätze~1.20 und~1.21]{\en{EN}Milla} gilt:}
    $$4\wp^3-g_2\wp-g_3=\wp'^2=4(\wp-e_1)(\wp-e_2)(\wp-e_3).$$
    \transl{Comparing the coefficients of these two representations yields }%
    {}%
    {Aus dem Koeffizientenvergleich dieser beiden Darstellungen folgt}
    \begin{align}\label{\en{EN}vieta-halbw}
        e_1+e_2+e_3 = 0,\qquad
        e_1e_2+e_2e_3+e_3e_1 = -\tfrac{g_2}{4},\qquad
        e_1e_2e_3 = \tfrac{g_3}{4}.
    \end{align}
    \transl{Here we introduce the following abbreviations: }%
    {}%
    {Hier legen wir folgende Abkürzungen fest:}
    $$a:=e_1,\qquad c:=e_2,\qquad U:=a^2+ac+c^2,\qquad M:=ac.$$
    \transl{Then $e_3=-a-c$ follows from the first equation in (\ref{\en{EN}vieta-halbw}). From the second one we then obtain }%
    {}%
    {Dann folgt $e_3=-a-c$ aus der ersten Gleichung in (\ref{\en{EN}vieta-halbw}). Aus der zweiten folgt dann}
    $$g_2 =-4(e_1e_2+e_3(e_1+e_2)) = -4(ac+(-a-c)(a+c)) = 4a^2+4ac+4c^2 = 4U$$
    \transl{and from the third one $g_3 = -4M(a+c)$. Moreover, $(a+c)^2 = U+M$. This implies: }%
    {}%
    {und aus der dritten $g_3 = -4M(a+c)$. Außerdem ist $(a+c)^2 = U+M$. Daraus folgt:}
    \begin{align*}
        \Delta&=g_2^3-27g_3^2=(4U)^3-27\cdot 4^2M^2(a+c)^2=16(4U^3-27M^2(U+M))
    \end{align*}
    \transl{Moreover, $(e_1-e_2)^2 = (a-c)^2=U-3M$ and
$(e_1-e_3)(e_2-e_3) = (2a+c)(a+2c)=2a^2+5ac+2c^2=2U+3M,$
hence }%
    {}%
    {Außerdem gilt $(e_1-e_2)^2 = (a-c)^2=U-3M$ und
    $(e_1-e_3)(e_2-e_3) = (2a+c)(a+2c)=2a^2+5ac+2c^2=2U+3M,$
    also}
    \begin{align*}
        {\prod_{k<l}}(e_k-e_l)^2 &= (U-3M)(2U+3M)^2=(U-3M)(4U^2+12UM+9M^2)\\[-8pt]
        &=4U^3+12U^2M+9UM^2-12U^2M-36UM^2-27M^3\\
        &=4U^3-27UM^2-27M^3=4U^3-27M^2(U+M)
    \end{align*}
    \transl{Comparing these two representations gives $\Delta=16\prod_{k<l}(e_k-e_l)^2$.
By \cite[Prop.~1.21]{\en{EN}Milla}, the half-period values $e_1$, $e_2$ and $e_3$ are pairwise distinct, hence $\Delta(L)\neq 0$. }%
    {}%
    {Der Vergleich dieser beiden Darstellungen liefert $\Delta=16\prod_{k<l}(e_k-e_l)^2$.
    Nach \cite[Satz 1.21]{\en{EN}Milla} sind die Halbwerte $e_1$, $e_2$ und $e_3$ paarweise verschieden, also folgt $\Delta(L)\neq 0$.}
\end{proof}

\begin{lem}\label{\en{EN}lemabe}
    \transl{Let }%
    {}{Sei} $\tau\in\mathbb H$ \und~$L_\tau = \mathbb Z +\mathbb Z \tau$ \transl{be the corresponding lattice, and $L'$ the following lattice: }%
{}{das entsprechende Gitter und $L'$ das folgende Gitter:}
    $$L':=\tfrac{1}{2}\mathbb Z + \mathbb Z \tau=\tfrac{1}{2}(\mathbb Z +\mathbb Z~2\tau)=\tfrac{1}{2}L_{2\tau}$$
    \transl{Furthermore, we introduce the following notation for the half-period values of the $\wp$ function: }%
    {}{Weiter führen wir die folgenden Bezeichnungen für die Halbwerte der $\wp$-Funktion ein:}
    \begin{align*}
        a := e_1,\quad
        b := e_2 e_3
    \quad\text{\mitt}\quad
        e_1:=\wp\lk\tfrac{1}{2};L_\tau\rk,\quad
        e_2:=\wp\lk\tfrac{\tau}{2};L_\tau\rk,\quad
        e_3:=\wp\lk\tfrac{1+\tau}{2};L_\tau\rk.        
    \end{align*}
    \transl{Then the Weierstraß invariants and the discriminants have the following representations: }%
    {}{Dann gelten für die Weierstraß-Invarianten und die Diskriminanten folgende Darstellungen:}
     \begin{align}
        \begin{aligned}
            g_2(L_\tau) &= 4a^2-4b\\
            g_3(L_\tau) &= 4ab\\
            \Delta(L_\tau) &= 16(a^2-4b)(2a^2+b)^2
        \end{aligned}\qquad\begin{aligned}
            g_2(L') &= 44a^2+16b\\
            g_3(L') &= 56a^3+32ab\\
            \Delta(L') &= 256(a^2-4b)^2(2a^2+b)
        \end{aligned}\label{\en{EN}vier-zwo}
    \end{align}
    \transl{Here the Weierstraß invariants are defined via the Eisenstein series as in \cite[Prop.~1.20]{\en{EN}Milla}, $g_2=60G_4$ and $g_3=140G_6$. }%
    {}{Dabei sind die Weierstraß-Invarianten wie in \cite[Satz~1.20]{\en{EN}Milla} über die Eisensteinreihen definiert, $g_2=60G_4$ und $g_3=140G_6$.}
\end{lem}
\begin{proof}
    \transl{First we prove the following representation of the Weierstrass $\wp$ function of the lattice $L'$: }%
    {}%
    {Zunächst beweisen wir die folgende Darstellung der Weierstraßschen $\wp$-Funktion des Gitters $L'$:}
    \begin{align}
        \wp(z;L') = \wp\lk z;L_\tau\rk+\wp\lk z+\tfrac{1}{2};L_\tau\rk - \wp\lk\tfrac{1}{2};L_\tau\rk.\label{\en{EN}wpl2}
    \end{align}
    \transl{We denote the right-hand side by $f(z)$. It follows directly from \cite[Prop.~1.15]{\en{EN}Milla} that $f(z+\tau)=f(z)$ and $f(z+\tfrac{1}{2})=\wp(z+\tfrac{1}{2})+\wp(z+1)-e_1=f(z)$, so $f$ is an elliptic function for the lattice $L'$.
Now we examine the poles of $f$:
At $z=0$ we have $\wp(z)=z^{-2}+O(z^2)$ by \cite[Prop.~1.19]{\en{EN}Milla}.
From $\wp(z)=\wp(-z)$ in \cite[Prop.~1.14]{\en{EN}Milla} and $\wp(z+1)=\wp(z)$ in \cite[Prop.~1.15]{\en{EN}Milla} it follows that $\wp(\tfrac{1}{2}+u)=\wp(-\tfrac{1}{2}-u)=\wp(\tfrac{1}{2}-u)$, so $\wp(z+\tfrac{1}{2})-e_1 = O(z^2)$ is also an even function.

Hence $f(z)=z^{-2}+O(z^2)$. The difference $f(z)-\wp(z;L')$ therefore has no poles, so it is constant by Liouville's first theorem \cite[Prop.~1.6]{\en{EN}Milla}, and it vanishes at $z=0$. This proves (\ref{\en{EN}wpl2}). }%
    {}%
    {Wir bezeichnen die rechte Seite mit $f(z)$. Aus \cite[Satz~1.15]{\en{EN}Milla} folgt direkt $f(z+\tau)=f(z)$ und $f(z+\tfrac{1}{2})=\wp(z+\tfrac{1}{2})+\wp(z+1)-e_1=f(z)$, also ist $f$ eine elliptische Funktion zum Gitter $L'$.
    Nun untersuchen wir die Pole von $f$:
    In $z=0$ gilt nach \cite[Satz~1.19]{\en{EN}Milla} $\wp(z)=z^{-2}+O(z^2)$.
    Aus $\wp(z)=\wp(-z)$ in \cite[Satz~1.14]{\en{EN}Milla} und $\wp(z+1)=\wp(z)$ in \cite[Satz~1.15]{\en{EN}Milla} folgt $\wp(\tfrac{1}{2}+u)=\wp(-\tfrac{1}{2}-u)=\wp(\tfrac{1}{2}-u)$, also ist $\wp(z+\tfrac{1}{2})-e_1 = O(z^2)$ ebenfalls eine gerade Funktion.
    
    Also folgt $f(z)=z^{-2}+O(z^2)$. Die Differenz $f(z)-\wp(z;L')$ hat also keine Pole und ist nach dem ersten Liouville'schen Satz \cite[Satz~1.6]{\en{EN}Milla} konstant und verschwindet bei $z=0$, somit ist (\ref{\en{EN}wpl2}) bewiesen.}

    \transl{Now we prove the six equations in (\ref{\en{EN}vier-zwo}). First, we have the following two representations of $\wp'^2$ for the lattice $L_\tau$ (see \cite[Prop.~1.20]{\en{EN}Milla} and \cite[Prop.~1.21]{\en{EN}Milla}): }%
    {}%
    {Nun beweisen wir die sechs Gleichungen aus (\ref{\en{EN}vier-zwo}). Zunächst gelten die beiden folgenden Darstellungen von $\wp'^2$ für das Gitter $L_\tau$ (siehe \cite[Satz~1.20]{\en{EN}Milla} und \cite[Satz~1.21]{\en{EN}Milla}):}
    $$\wp'^2 = 4\wp^3-g_2\wp-g_3 = 4(\wp-e_1)(\wp-e_2)(\wp-e_3)$$
    \transl{Comparing the coefficients of $\wp^2$ yields $e_1+e_2+e_3=0$ and hence $e_2+e_3 = -e_1 = -a$.
The coefficients of $\wp^1$ and $\wp^0$ are therefore }%
    {}%
    {Der Koeffizientenvergleich vor $\wp^2$ liefert $e_1+e_2+e_3=0$ und somit $e_2+e_3 = -e_1 = -a$.
    Die Koeffizienten vor $\wp^1$ und $\wp^0$ sind somit}
    \begin{align*}
        g_2(L_\tau)=-4(e_1e_2+e_2e_3+e_3e_1)&=-4(e_1(e_2+e_3)+e_2e_3)\\
                                            &=-4(a(-a)+b)=4a^2-4b\\
        g_3(L_\tau)=4e_1e_2e_3&=4ab
    \end{align*}
    \transl{It follows that the discriminant satisfies}%
    {}%
    {Für die Diskriminante folgt hiermit}
    \begin{align*}
        \Delta(L_\tau)&=g_2^3-27g_3^2 = 4^3(a^6-3a^4b+3a^2b^2-b^3)-27\cdot 4^2a^2b^2\\
        &= 4^2(4a^6-12a^4b+12a^2b^2-4b^3-27a^2b^2)
    \end{align*}
    \transl{This is equivalent to the claimed representation of $\Delta(L_\tau)$: }%
    {}%
    {Das ist äquivalent zur behaupteten Darstellung von $\Delta(L_\tau)$:}
    \begin{align*}
        16(a^2-4b)(2a^2+b)^2 &= 16(a^2-4b)(4a^4+4a^2b+b^2) \\
        &=16(4a^6+4a^4b+a^2b^2-16a^4b-16a^2b^2-4b^3)
    \end{align*}
    \transl{Thus the representations of $g_2(L_\tau)$, $g_3(L_\tau)$ and $\Delta(L_\tau)$ in (\ref{\en{EN}vier-zwo}) are proven. }%
    {}%
    {Somit sind die Darstellungen von $g_2(L_\tau)$, $g_3(L_\tau)$ und $\Delta(L_\tau)$ aus (\ref{\en{EN}vier-zwo}) bewiesen.}
    \transl{For the representations of the invariants of $L'$, we expand (\ref{\en{EN}wpl2}) around $z=0$: }%
    {}%
    {Für die Darstellungen der Invarianten von $L'$ entwickeln wir (\ref{\en{EN}wpl2}) um $z=0$:}
    \transl{On the left-hand side of (\ref{\en{EN}wpl2}) we have around $z=0$ by \cite[Prop.~1.19]{\en{EN}Milla}: }%
    {}%
    {Auf der linken Seite von (\ref{\en{EN}wpl2}) gilt um $z=0$ nach \cite[Satz~1.19]{\en{EN}Milla}:}
    $$\wp(z;L') = z^{-2}+3G_4(L')z^2+5G_6(L')z^4+O(z^6)$$
    \transl{On the right-hand side (called $f(z)$) we have around $z=0$: }%
    {}%
    {Auf der rechten Seite (genannt $f(z)$) gilt um $z=0$:}
    \begin{align*}
        f(z)&=z^{-2}+3G_4(L_\tau)z^2+5G_6(L_\tau)z^4+O(z^6)\\
        &~~~~ + \wp(\tfrac{1}{2},L_\tau)+\tfrac{z^2}{2!}\wp''(\tfrac{1}{2},L_\tau)+\tfrac{z^4}{4!}\wp''''(\tfrac{1}{2},L_\tau)+O(z^6)-\wp(\tfrac{1}{2},L_\tau)
    \end{align*}
    \transl{From this we first obtain }%
    {}%
    {Hieraus folgt zunächst}
    \begin{align}
        3G_4(L') &= 3G_4(L_\tau)+\tfrac{1}{2} \wp''(\tfrac{1}{2}, L_\tau)\label{\en{EN}dreiGvier}\\
        5G_6(L') &= 5G_6(L_\tau)+\tfrac{1}{24} \wp''''(\tfrac{1}{2}, L_\tau)\label{\en{EN}fuenfGsechs}
    \end{align}
    \transl{The values of the second and fourth derivative of the $\wp$ function for the lattice $L_\tau$ follow from the differential equation \cite[Prop.~1.20]{\en{EN}Milla} by repeated differentiation with respect to $z$: }%
    {}%
    {Die Werte der zweiten und vierten Ableitung der $\wp$-Funktion zum Gitter $L_\tau$ folgen aus der Differentialgleichung \cite[Satz~1.20]{\en{EN}Milla} durch mehrmaliges Differenzieren nach $z$:}
    \begin{align*}
        \wp'^2 &= 4\wp^3-g_2\wp-g_3\\
        2\wp'\wp'' &= 12\wp^2\wp' - g_2\wp'\quad\Longrightarrow\quad
        \wp'' = 6\wp^2-\tfrac{1}{2}g_2\\
        \wp''' &= 12\wp\wp'\\
        \wp'''' &= 12\wp'^2+12\wp\wp'' = 12\wp'^2+12\wp(6\wp^2-\tfrac{1}{2}g_2)
    \end{align*}
    \transl{Here we can now insert $\wp(\tfrac{1}{2};L_\tau)=e_1=a$ and $\wp'(\tfrac{1}{2};L_\tau)=0$ and obtain }%
    {}%
    {Hier können wir nun $\wp(\tfrac{1}{2};L_\tau)=e_1=a$ und $\wp'(\tfrac{1}{2};L_\tau)=0$ einsetzen und erhalten}
    \begin{align*}
         \wp''(\tfrac{1}{2}, L_\tau) &= 6 a^2- \tfrac{1}{2} g_2(L_\tau),\quad
        \wp''''(\tfrac{1}{2}, L_\tau) =12\cdot 0^2 + 12a(6a^2-\tfrac{1}{2}g_2(L_\tau)).
    \end{align*}
    \transl{Now we insert everything into (\ref{\en{EN}dreiGvier}) and (\ref{\en{EN}fuenfGsechs}), respectively: }%
    {}%
    {Nun setzen wir alles in (\ref{\en{EN}dreiGvier}) bzw. (\ref{\en{EN}fuenfGsechs}) ein:}
    \begin{align*}
        g_2(L') &= 60 G_4(L') = 60 G_4(L_\tau)+ 10\wp''(\tfrac{1}{2}, L_\tau)
        = g_2(L_\tau)+ 10\cdot(6 a^2- \tfrac{1}{2} g_2(L_\tau))\\
        &= 60a^2-4g_2(L_\tau) = 60a^2-4\cdot(4a^2-4b) = 44a^2+16b\\
        g_3(L') &= 140 G_6(L') = 140 G_6(L_\tau)+\tfrac{28}{24}\wp''''(\tfrac{1}{2}, L_\tau)\\
        &= g_3(L_\tau)+\tfrac{28}{24}\cdot12a(6a^2-\tfrac{1}{2}g_2(L_\tau))
        = g_3(L_\tau)+ 84a^3 - 7a\cdot g_2(L_\tau)\\
        &= 4ab + 84a^3 -7a\cdot (4a^2-4b)= 56a^3+32ab
    \end{align*}
    \transl{Here we recognize the two representations of $g_2(L')$ and $g_3(L')$ from (\ref{\en{EN}vier-zwo}).
Hence for the discriminant we obtain }%
    {}%
    {Hier erkennen wir die beiden Darstellungen von $g_2(L')$ und $g_3(L')$ aus (\ref{\en{EN}vier-zwo}).
    Somit folgt für die Diskriminante} 
    \begin{align*}
        \Delta(L') &= g_2(L')^3-27g_3(L')^2 = (44a^2+16b)^3-27(56a^3+32ab)^2\\
        &= 4^3(11a^2+4b)^3-27\cdot 8^2\cdot(7a^3+4ab)^2\\
        \Rightarrow \tfrac{1}{64}\Delta(L')&=(11a^2+4b)^3-27(7a^3+4ab)^2\\
        &=8 a^6 - 60 a^4 b + 96 a^2 b^2 + 64 b^3=4(a^2-4b)^2(2a^2+b)
    \end{align*}
    \transl{Thus all six representations in (\ref{\en{EN}vier-zwo}) are proven. }%
    {}%
    {Somit sind alle sechs Darstellungen aus (\ref{\en{EN}vier-zwo}) bewiesen.}
\end{proof}

\begin{theo}\label{\en{EN}theoJt}
   \transl{For all $\tau\in\mathbb H$ we have }%
   {}{Für alle $\tau\in\mathbb H$ gilt}
   $$J(\tau)=\frac{(1+4s)^3}{27s}\qquad\text{\und}\qquad J(\tau)-1=\frac{(1-8s)^2(1+s)}{27s}$$
   \transl{with the coordinate }%
   {}{mit der Koordinate} $s=s(\tau)=64{\Delta(2\tau)}/{\Delta(\tau)}$.\\
   \transl{Here the absolute invariant $J=J(L_\tau)=J(\tau)$ and the discriminant $\Delta$ of the lattice $L_\tau$ are defined as in \cite[Def.~3.5 and Rem.~3.6]{\en{EN}Milla}: $\Delta=g_2^3-27g_3^2$ and $J=g_2^3/\Delta$. }%
   {}{Dabei sind die absolute Invariante $J=J(L_\tau)=J(\tau)$ und die Diskriminante $\Delta$ des Gitters $L_\tau$ wie in \cite[Def.~3.5 und Bem.~3.6]{\en{EN}Milla} definiert: $\Delta=g_2^3-27g_3^2$ und $J=g_2^3/\Delta$.}
\end{theo}
\begin{proof}
    \transl{In the notation of Lemma \ref{\en{EN}lemabe} we have $L'=\tfrac{1}{2}L_{2\tau}$ and hence $\Delta(L')=2^{12}\Delta(2\tau)$. }%
    {}%
    {In der Notation von Lemma \ref{\en{EN}lemabe} gilt $L'=\tfrac{1}{2}L_{2\tau}$ und somit $\Delta(L')=2^{12}\Delta(2\tau)$.}
    \transl{Thus for the coordinate $s$ we have: }%
    {}%
    {Also gilt für die Koordinate $s$:}
    \begin{align*}
        s=64\frac{\Delta(2\tau)}{\Delta(\tau)} = \frac{\Delta(L')}{64\Delta(L_\tau)}&=\frac{256(a^2-4b)^2(2a^2+b)}{64\cdot16(a^2-4b)(2a^2+b)^2} =\frac{a^2-4b}{4(2a^2+b)},
    \end{align*}
    \transl{where we were allowed to cancel because $\Delta\neq 0$. This implies }%
    {}%
    {wobei wir wegen $\Delta\neq 0$ kürzen durften.    Hieraus folgt}
    $$1+4s = \frac{(2a^2+b)+(a^2-4b)}{2a^2+b}=\frac{3(a^2-b)}{2a^2+b}$$
    \transl{and hence }%
    {}%
    {und somit}
    \begin{align*}
        \frac{(1+4s)^3}{27s}&= \frac{3^3(a^2-b)^3}{(2a^2+b)^3}\cdot\frac{4(2a^2+b)}{27(a^2-4b)} = \frac{4(a^2-b)^3}{(2a^2+b)^2(a^2-4b)}.
    \end{align*}
    \transl{On the other hand, Lemma \ref{\en{EN}lemabe} gives: }%
    {}%
    {Andererseits folgt aus Lemma \ref{\en{EN}lemabe}:}
    \begin{align*}
        J(L_\tau) &= \frac{g_2(L_\tau)^3}{\Delta(L_\tau)} = \frac{(4a^2-4b)^3}{16(a^2-4b)(2a^2+b)^2} = \frac{4(b-a^2)^3}{(b+2a^2)^2(4b-a^2)}.
    \end{align*}
    \transl{These representations are equivalent, hence $J(\tau)=\frac{(1+4s)^3}{27s}$.
Finally, }%
    {}%
    {Diese Darstellungen sind äquivalent, also folgt $J(\tau)=\frac{(1+4s)^3}{27s}$.
    Schließlich ist}
    $$(1+4s)^3-27s=1-15s+48s^2+64s^3=(1-8s)^2(1+s),$$
    \transl{so $J-1=\frac{(1+4s)^3-27s}{27s}=\frac{(1-8s)^2(1+s)}{27s}$, and Thm.~\ref{\en{EN}theoJt} is proven. }%
    {}%
    {also $J-1=\frac{(1+4s)^3-27s}{27s}=\frac{(1-8s)^2(1+s)}{27s}$ und Thm.~\ref{\en{EN}theoJt} ist bewiesen.}
\end{proof}

\section{\en{Picard Fuchs Equation of Holomorphic Families of Lattices}\de{Die Picard-Fuchs-Gleichung holomorpher Gitterfamilien}}\label{\en{EN}kapDGLperiod}
\renewcommand{\leftmark}{\en{Picard Fuchs Equation of Holomorphic Families of Lattices}\de{Die Picard-Fuchs-Gleichung holomorpher Gitterfamilien}}
\transl{In this chapter we first prove the Picard Fuchs differential equation for the periods and quasi-periods of general holomorphic families of lattices (Lemma~\ref{\en{EN}lemPQRholom}). Then we apply the lemma to the lattice $L_\tau=\mathbb Z+\mathbb Z\tau$ and obtain Ramanujan's derivatives of the Eisenstein series (Prop.~\ref{\en{EN}abdelt}). Later, in Thm.~\ref{\en{EN}theopicfu}, we will also apply the lemma to the family of lattices $\widehat L(s)$. }%
{}%
{In diesem Kapitel beweisen wir zunächst für allgemeine holomorphe Gitterfamilien die Picard-Fuchs-Differentialgleichung der Perioden und Quasiperioden (Lemma~\ref{\en{EN}lemPQRholom}). Dann wenden wir das Lemma auf das Gitter $L_\tau=\mathbb Z+\mathbb Z\tau$ an und erhalten Ramanujans Ableitungen der Eisensteinreihen (Satz~\ref{\en{EN}abdelt}). Später in Thm.~\ref{\en{EN}theopicfu} werden wir das Lemma auch noch auf die Gitterfamilie $\widehat L(s)$ anwenden.}

\begin{defi}\label{\en{EN}DefGitterFam}
    \transl{Let $U\subseteq\mathbb C$ be open and let }%
    {}%
    {Sei $U\subseteq\mathbb C$ offen und sei }
    $$L(\xi)=\mathbb Z \omega_1(\xi) + \mathbb Z \omega_2(\xi)$$
    \transl{with $\xi\in U$ be a family of lattices whose basic periods $\omega_{1;2}(\xi)$ (linearly independent over $\mathbb R$) are holomorphic functions on $U$. }%
    {}%
    {mit $\xi\in U$ eine Familie von Gittern, deren (über $\mathbb R$ linear unabhängigen) Basisperioden $\omega_{1;2}(\xi)$ holomorphe Funktionen in $U$ sind.}
    \transl{Then we call $L(\xi)$ a ``family of lattices holomorphic in $U$'' and use the notation }%
    {}%
    {Dann nennen wir $L(\xi)$ eine \glqq in $U$ holomorphe Gitterfamilie\grqq\ und verwenden die Bezeichnungen}
    $$A(\xi):=g_2(L(\xi))\qquad\text{\und}\qquad B(\xi):=g_3(L(\xi))$$
    \transl{for the Weierstraß invariants (which are then holomorphic as well). }%
    {}%
    {für die (dann ebenfalls holomorphen) Weierstraß-Invarianten.}
    \transl{Furthermore, as usual, we write $\Delta:=A^3-27B^2$ for the discriminant of $L(\xi)$ and }%
    {}%
    {Weiter schreiben wir wie üb\-lich $\Delta:=A^3-27B^2$ für die Diskriminante von $L(\xi)$ und}
\begin{align*}
P &:= \frac{6 A B'-9 B A'}{2\Delta},\qquad
Q := \frac{\Delta'}{12\Delta},\qquad
R := \frac{A}{12}\cdot P,
\end{align*}
\transl{where the prime denotes the derivative $\mathrm{d}/\mathrm{d}\xi$. }%
{}%
{wobei der Strich für die Ableitung $\mathrm{d}/\mathrm{d}\xi$ steht.}
\end{defi}
\begin{bem}
    \transl{The holomorphy of the Weierstraß invariants follows from the locally uni\-form convergence of the Eisenstein series $G_4$ and $G_6$.
Since moreover $\Delta=\Delta(L(\xi))\neq 0$ (see Prop.~\ref{\en{EN}satzDeltaNull}), $P$, $Q$ and $R$ are also holomorphic in $U$. }%
    {}%
    {Die Holomorphie der Weierstraß-Invarianten folgt aus der lokal gleich\-mäßigen Konvergenz der Eisensteinreihen $G_4$ und $G_6$.
     Weil zudem $\Delta=\Delta(L(\xi))\neq 0$ ist (siehe Satz~\ref{\en{EN}satzDeltaNull}), sind auch $P$, $Q$ und $R$ holomorph in $U$.}
\end{bem}

\begin{lem}\label{\en{EN}lemPQRholom}\transl{Let $U\subseteq \mathbb C$ be open and let $L(\xi)$ be a family of lattices holomorphic in $U$, with the notation of Definition \ref{\en{EN}DefGitterFam}. Furthermore, we choose a basic period $\omega=\omega_k(\xi)$ with $k\in\{1;2\}$ and the corresponding basic quasi-period $\eta=\eta_k(\xi)=\zeta(z+\omega_k;L(\xi))-\zeta(z;L(\xi))$ as in \cite[Def.~2.2]{\en{EN}Milla}.
Then: $\omega(\xi)$ and $\eta(\xi)$ are holomorphic in $U$ with }%
{}%
{Sei $U\subseteq \mathbb C$ offen und $L(\xi)$ eine in $U$ holomorphe Gitterfamilie mit den Bezeichnungen aus Definition \ref{\en{EN}DefGitterFam}. Weiter wählen wir mit $k\in\{1;2\}$ eine Basisperiode $\omega=\omega_k(\xi)$ und die zugehörige Basisquasiperiode $\eta=\eta_k(\xi)=\zeta(z+\omega_k;L(\xi))-\zeta(z;L(\xi))$ wie in \cite[Def.~2.2]{\en{EN}Milla}.
Dann gilt: $\omega(\xi)$ und $\eta(\xi)$ sind holomorph in $U$ mit}
\begin{align*}
    \omega' = -Q \omega - P \eta
    \qquad\text{\und}\qquad
    \eta' = R \omega + Q \eta
\end{align*}
\transl{and in $\left\{\xi\in U\mid P(\xi)\neq 0\right\}$ the basic period $\omega$ satisfies the differential equation }%
{}%
{und die Basisperiode $\omega$ erfüllt in $\left\{\xi\in U\mid P(\xi)\neq 0\right\}$ die  Differentialgleichung}
\begin{align*}
\omega''+\varrho_1\omega'+\varrho_0\omega=0
\qquad\text{\mitt}\quad\varrho_1:=-\frac{P'}{P}
\quad\text{\und}\quad\varrho_0:=PR-Q^2+Q'-\frac{QP'}{P}.
\end{align*}
\end{lem}
\begin{proof}
    \transl{We start with the integral representations of the basic periods and basic quasi-periods from \cite[Prop.~2.9]{\en{EN}Milla}: }%
    {}%
    {Wir beginnen mit den Integraldarstellungen der Basisperioden und Basisquasiperioden aus \cite[Satz~2.9]{\en{EN}Milla}:}
    $$\omega_k = \oint_{\alpha_k}\frac{\mathrm{d}x}{y}\qquad\text{\und}\qquad\eta_k = - \oint_{\alpha_k}\frac{x~\mathrm{d}x}{y}$$
    \transl{The equation of the corresponding elliptic curve (cf.~\cite[Def.~2.5]{\en{EN}Milla}) reads $y^2=4x^3-Ax-B$. It follows that }%
    {}%
    {Die Gleichung der zugehörigen elliptischen Kurve (vgl.~\cite[Def.~2.5]{\en{EN}Milla}) lautet $y^2=4x^3-Ax-B$. Es folgt}
    $$\frac{\mathrm{d}}{\mathrm{d}\xi}\lk\frac{1}{y}\rk =\frac{-1}{2y^3}\frac{\mathrm{d}}{\mathrm{d}\xi}\lk y^2\rk=\frac{-1}{2y^3}\left(-A'\cdot x - B'\right)=\frac{A'\cdot x + B'}{2y^3}.$$
    \transl{We insert this into the integral representations and use the Leibniz rule: }%
    {}%
    {Das setzen wir in die Integraldarstellungen ein und nutzen die Leibnizregel:}
    \begin{align}
        \frac{\mathrm{d}\omega_k}{\mathrm{d}\xi}&=\frac{\mathrm{d}}{\mathrm{d}\xi}\lk\oint_{\alpha_k}\frac{\mathrm{d}x}{y}\rk=\oint_{\alpha_k}\frac{\mathrm{d}}{\mathrm{d}\xi}\lk\frac{1}{y}\rk\mathrm{d}x=\oint_{\alpha_k}\frac{A'\cdot x + B'}{2y^3}\mathrm{d}x\label{\en{EN}oben}\\
        \frac{\mathrm{d}\eta_k}{\mathrm{d}\xi}&=\frac{\mathrm{d}}{\mathrm{d}\xi}\lk-\oint_{\alpha_k}\frac{x~\mathrm{d}x}{y}\rk=-\oint_{\alpha_k}\frac{\mathrm{d}}{\mathrm{d}\xi}\lk\frac{1}{y}\rk x~\mathrm{d}x=\oint_{\alpha_k}\frac{-A'\cdot x^2 - B'x}{2y^3}\mathrm{d}x\label{\en{EN}unten}
    \end{align}
    \transl{It remains to compute the values of the integrals $I_n:=\oint_{\alpha_k}\frac{x^n dx}{2y^3}$ for $n=0,1,2$. }%
    {}%
    {Es verbleibt, die Werte der Integrale $I_n:=\oint_{\alpha_k}\frac{x^n dx}{2y^3}$ für $n=0,1,2$ zu berechnen.}
    \transl{For this we use the functions $f_n(x):=\frac{x^n}{y}$ with $n=0,1,2$, first differentiating $f_0(x)=\frac 1 y$: }%
    {}%
    {Hierfür verwenden wir die Funktionen $f_n(x):=\frac{x^n}{y}$ mit $n=0,1,2$, wobei wir zunächst $f_0(x)=\frac 1 y$ ableiten:}
\begin{align*}
    f_0'(x) &= \frac{d}{dx}\lk\frac 1 y\rk = \frac{-1}{2y^3}\cdot\frac{d}{dx}(y^2) = \frac{-1}{2y^3}\cdot \frac{d}{dx}(4x^3-Ax-B)\\
            &= \frac{-1}{2y^3}\cdot(12x^2-A)=\frac{A-12x^2}{2y^3}\\
    f_1'(x) &= f_0(x)+x\cdot f_0'(x) = \frac 1 y + x \cdot \frac{A-12x^2}{2y^3} = \frac 1 y + \frac{Ax-3(y^2+Ax+B)}{2y^3}\\
            &= \frac{-1}{2y}-\frac{2Ax+3B}{2y^3}\\
    f_2'(x) &= f_1(x)+x\cdot f_1'(x)=\frac{x}{y}-\frac{x}{2y}-\frac{2Ax^2+3Bx}{2y^3}=\frac{x}{2y}-\frac{2Ax^2+3Bx}{2y^3}
    \end{align*}
    \transl{It follows from \cite[Prop.~2.9]{\en{EN}Milla} that $\alpha$ is a closed curve which avoids the zeros of $\wp'$ and the poles of the $\wp$ function (cf.~\cite[Rem.~2.8]{\en{EN}Milla}). This implies: }%
    {}%
    {Aus \cite[Satz~2.9]{\en{EN}Milla} folgt, dass $\alpha$ eine geschlossene Kurve ist, die die Nullstellen von $\wp'$ und Polstellen der $\wp$-Funktion vermeidet (vgl.~\cite[Bem.~2.8]{\en{EN}Milla}). Hieraus folgt:}
$$\oint_{\alpha} f_n'(x)dx=\int_0^1f_n'(\alpha(\theta))\alpha'(\theta)d\theta=\left[f_n(\alpha(\theta))\right]_0^1=0$$
\transl{Using the derivatives of $f_0$, $f_1$ and $f_2$ computed above, we obtain the following relations between the integrals $I_n=\oint_{\alpha} \frac{x^n~dx}{2y^3}$: }%
{}%
{Wenn wir die oben berechneten Ableitungen von $f_0$, $f_1$ und $f_2$ verwenden erhalten wir die folgenden Beziehungen zwischen den Integralen $I_n=\oint_{\alpha} \frac{x^n~dx}{2y^3}$:}
\begin{align*}
    0= \oint_\alpha f_0'(x)dx &= \qquad\qquad\qquad~ A \cdot \oint_\alpha \frac {dx} {2y^3}\quad ~~- 12 \cdot \oint_\alpha \frac {x^2~dx} {2y^3}\\
    0= \oint_\alpha f_1'(x)dx &= - \underbrace{\oint_\alpha \frac {dx} {2y}}_{=~\frac 1 2 \omega_k}\quad  - ~ 2A \cdot \oint_\alpha \frac {x~dx} {2y^3}\quad - 3B\cdot \oint_\alpha \frac {dx} {2y^3}\\
    0=\oint_\alpha f_2'(x)dx &= \underbrace{\oint_\alpha \frac {x~dx} {2y}}_{=~-\frac 1 2 \eta_k}\quad - ~2A \cdot \oint_\alpha \frac {x^2~dx} {2y^3}\quad  -3B \cdot \oint_\alpha \frac {x~dx} {2y^3}
\end{align*}
\transl{Thus the integrals $I_0,I_1,I_2$ satisfy the following system of linear equations: }%
{}%
{Also gilt für die Integrale $I_0,I_1,I_2$ folgendes lineares Gleichungssystem:}
\begin{align*}
    \left|\begin{aligned}
        \phantom{3}A\cdot I_0 \phantom{~+2A\cdot I_1}-12\cdot I_2 &= 0 \\
        ~3 B \cdot I_0 + 2A\cdot I_1 \phantom{-12g\cdot I_2} &= -\frac 1 2 \cdot \omega_k~ \\
        \phantom{3g\cdot I_0 +} 3B\cdot I_1 + 2A\cdot I_2 &= -\frac 1 2\cdot \eta_k~
    \end{aligned}\right|~~\begin{aligned}\text{(I)}\\\text{(II)}\vphantom{\frac12}\\\text{(III)}\vphantom{\frac12}\end{aligned}
\end{align*}
\transl{From (I) we get $I_2=\frac{A}{12}I_0$. Then (III) gives: }%
{}%
{Aus (I) folgt $I_2=\frac{A}{12}I_0$. Dann folgt mit (III):}
$$3B\,I_1+\frac{A^2}{6}I_0=-\frac12\eta_k\quad\Longrightarrow\quad I_1=-\frac{3\eta_k+A^2I_0}{18B}.$$
\transl{Inserting this into (II) yields $3BI_0-\frac{A(3\eta_k+A^2I_0)}{9B}=-\frac12\omega_k$. }%
{}%
{Das in (II) einsetzen liefert $3BI_0-\frac{A(3\eta_k+A^2I_0)}{9B}=-\frac12\omega_k$.}
\transl{Multiplying by $18B$ yields }%
{}%
{Multiplikation mit $18B$ liefert}
$$54B^2I_0-2A(3\eta_k+A^2I_0)=-9B\omega_k
\quad\text{\en{and}\de{bzw.}}\quad
(54B^2-2A^3)I_0=6A\eta_k-9B\omega_k.$$
\transl{With $\Delta := A^3-27B^2$ we obtain $I_0$: }%
{}%
{Mit $\Delta := A^3-27B^2$ folgt $I_0$:}
$$I_0=\frac{-6A\eta_k+9B\omega_k}{2\Delta}\qquad\text{\mitt}\qquad \Delta := A^3-27B^2$$
\transl{and hence also $I_2$: }%
{}%
{und somit auch $I_2$:}
$$I_2=\frac{A}{12}I_0=\frac{A(-6A\eta_k+9B\omega_k)}{24\Delta}=\frac{3AB\omega_k-2A^2\eta_k}{8\Delta}.$$
\transl{We insert this into the above representation of $I_1$: }%
{}%
{Das setzen wir in obige Darstellung von $I_1$ ein}
\begin{align*}I_1&=-\frac{3\eta_k+A^2I_0}{18B}
=-\frac{3\eta_k+A^2\frac{-6A\eta_k+9B\omega_k}{2\Delta}}{18B}\\
&= -\frac{6\eta_k(A^3-27B^2)+A^2(-6A\eta_k+9B\omega_k)}{36B\Delta}\\
&= -\frac{-6\eta_k\cdot27B^2+9A^2B\omega_k}{36B\Delta}
=\frac{18B\eta_k-A^2\omega_k}{4\Delta}.
\end{align*}
\transl{In the last step we cancelled $B$. The solution is nevertheless also correct for $B=0$, because then equation (II) directly gives $I_1 = \frac{-\omega_k}{4A}$, which, due to $B=0$ and hence $\Delta=A^3$, is equivalent to the above solution. }%
{}%
{Im letzten Schritt haben wir mit $B$ gekürzt. Die Lösung stimmt für $B=0$ aber trotzdem, weil dann aus Gleichung (II) direkt $I_1 = \frac{-\omega_k}{4A}$ folgt, was wegen $B=0$ und somit $\Delta=A^3$ äquivalent zur obigen Lösung ist.}

\transl{We now insert this solution into (\ref{\en{EN}oben}) and (\ref{\en{EN}unten}) and obtain }%
{}%
{Diese Lösung setzen wir nun in (\ref{\en{EN}oben}) und (\ref{\en{EN}unten}) ein und erhalten}
\begin{align*}
        \frac{\mathrm{d}\omega_k}{\mathrm{d}\xi}=\phantom{-}A'\cdot I_1 + B'\cdot I_0
        &=A'\cdot \frac{18B\eta_k-A^2\omega_k}{4\Delta} + B'\cdot \frac{-6A\eta_k+9B\omega_k}{2\Delta}\\
         &=\frac{-A^2A'+18BB'}{4\Delta}\cdot\omega_k+\frac{9BA'-6AB'}{2\Delta}\cdot\eta_k,\\
        \frac{\mathrm{d}\eta_k}{\mathrm{d}\xi}=-A'\cdot I_2 - B'\cdot I_1
        &=-A'\cdot \frac{3AB\omega_k-2A^2\eta_k}{8\Delta} - B'\cdot \frac{18B\eta_k-A^2\omega_k}{4\Delta}\\
         &=\frac{-3ABA'+2A^2B'}{8\Delta}\cdot \omega_k + \frac{A^2A'-18BB'}{4\Delta}\cdot \eta_k.
    \end{align*}
\transl{With $\Delta'=3A^2A'-54BB'$ and the values of $P$, $Q$ and $R$ from Definition \ref{\en{EN}DefGitterFam}, that is, }%
{}%
{Mit $\Delta'=3A^2A'-54BB'$ und den Werten von $P$, $Q$ und $R$ aus Definition \ref{\en{EN}DefGitterFam}, also}
\begin{align*}
P &= \frac{6 A B'-9 B A'}{2\Delta},\qquad
Q = \frac{\Delta'}{12\Delta},\qquad
R = \frac{A}{12}\cdot P=\frac{2 A^2 B'-3 AB A'}{8\Delta},
\end{align*}
\transl{these differential equations can be written as follows: }%
{}%
{schreiben sich diese Differentialgleichungen so:}
\begin{align}
        \label{\en{EN}omeg-xi}\tfrac{\mathrm{d}\omega_k}{\mathrm{d}\xi}&=-Q\cdot \omega_k - P\cdot \eta_k,\\
        \label{\en{EN}eta-xi}\tfrac{\mathrm{d}\eta_k}{\mathrm{d}\xi}&=R\cdot \omega_k + Q\cdot \eta_k.
    \end{align}
\transl{Here we recognize the first equations claimed in Lemma~\ref{\en{EN}lemPQRholom}. }%
{}%
{Hier erkennen wir die ersten von Lemma~\ref{\en{EN}lemPQRholom} behaupteten Gleichungen.}
\transl{Now we differentiate (\ref{\en{EN}omeg-xi}) once more and obtain }%
{}%
{Nun leiten wir (\ref{\en{EN}omeg-xi}) nochmal ab und erhalten}
$$\omega''=-Q'\omega-Q\omega'-P'\eta -P\eta'$$
\transl{Here we first replace $\eta'$ using (\ref{\en{EN}eta-xi}): }%
{}%
{Hier ersetzen wir zunächst $\eta'$ mit Hilfe von (\ref{\en{EN}eta-xi}):}
$$\omega''=-Q'\omega-Q\omega'-P'\eta -P(R\omega + Q \eta)=-(Q'+PR)\omega-Q\omega'-(P'+PQ)\eta$$
\transl{And then we replace $\eta$ using (\ref{\en{EN}omeg-xi}): }%
{}%
{Und dann ersetzen wir $\eta$ mit Hilfe von (\ref{\en{EN}omeg-xi}):}
\begin{align*}
    \omega''&=-(Q'+PR)\omega-Q\omega'-(P'/P+Q)(-Q\omega-\omega')\\
    &=\omega'\cdot\left[-Q+\frac{P'}{P}+Q\right]+\omega\cdot\left[Q\frac{P'}{P}-Q'+Q^2-PR\right]
    =-\varrho_1\omega'-\varrho_0\omega.
\end{align*}
\transl{This proves the lemma. }%
{}%
{Somit ist das Lemma bewiesen.}
\end{proof}

\section{\en{Derivatives of Eisenstein Series and Product Representations of \texorpdfstring{$\Delta$}{Delta} and \texorpdfstring{$s$}{s}}%
\de{Ableitungen der Eisensteinreihen und Produktdarstellungen von \texorpdfstring{$\Delta$}{Delta} und \texorpdfstring{$s$}{s}}}\label{\en{EN}kapProd}
\renewcommand{\leftmark}{\en{Derivatives of Eisenstein Series and Product Representations of $\Delta$ and $s$}%
\de{Ableitungen der Eisensteinreihen und Produktdarstellungen von $\Delta$ und $s$}}
\transl{In this chapter we use the Picard Fuchs differential equation of the family of lattices $L_\tau$ to prove the derivatives of the Eisenstein series and the product representations of $\Delta$ and of $s$. }%
{}%
{In diesem Kapitel nutzen wir die Picard-Fuchs-Differentialgleichung der Gitterfamilie $L_\tau$, um die Ableitungen der Eisensteinreihen und die Produktdarstellungen von $\Delta$ und von $s$ zu beweisen.}

\begin{lem}\label{\en{EN}lemabstri}
  \transl{For $P$, $Q$ and $R$ as in Def.~\ref{\en{EN}DefGitterFam} we have }%
  {}%
  {Für $P$, $Q$ und $R$ wie in Def.~\ref{\en{EN}DefGitterFam} gilt}
  $$A' = 4QA+6PB \qquad\text{\und}\qquad B' = 6QB+\tfrac13 PA^2.$$
\end{lem}
\begin{proof}
    \transl{With $\Delta = A^3-27B^2$, hence $\Delta' = 3A^2A'-54BB'$, we have, since $Q=\frac{\Delta'}{12\Delta}$: }%
    {}%
    {Mit $\Delta = A^3-27B^2$, also $\Delta' = 3A^2A'-54BB'$, gilt wegen $Q=\frac{\Delta'}{12\Delta}$:}
  \begin{align*}
    \Delta\cdot\left(4QA+6PB\right)
      &= \tfrac13 A\Delta'+3B(6AB'-9BA')\\
      &= A^3A' - 18ABB' + 18ABB' - 27B^2A' = \Delta\cdot A',\\
    \Delta\cdot\left(6QB+\tfrac13PA^2\right)
      &= \tfrac12 B\Delta'+\tfrac16 A^2(6AB'-9BA')\\
      &= \tfrac32A^2BA' - 27B^2B' + A^3B' - \tfrac32A^2BA' = \Delta\cdot B'.
  \end{align*}
  \transl{Since $\Delta\neq0$, both statements follow. }%
  {}%
  {Wegen $\Delta\neq0$ folgen beide Aussagen.}
\end{proof}

\begin{thm}\label{\en{EN}abdelt}
    \transl{For the normalized Eisenstein series $E_k$ and $\delta:=\frac{1}{2\pi i}\frac{\mathrm d}{\mathrm d\tau}= q\frac{\mathrm d}{\mathrm dq}$ we have: }%
    {}%
    {Für die normierten Eisensteinreihen $E_k$ und $\delta:=\frac{1}{2\pi i}\frac{\mathrm d}{\mathrm d\tau}= q\frac{\mathrm d}{\mathrm dq}$ gilt:}
    $$\delta[E_2]=\frac{E_2^2-E_4}{12},\qquad \delta[E_4]=\frac{E_2E_4-E_6}{3},\qquad \delta[E_6]=\frac{E_2E_6-E_4^2}{2}.$$
    \transl{For the discriminant $\Delta$ and the invariant $J$ we have: }%
    {}%
    {Für die Diskriminante $\Delta$ und die Invariante $J$ gilt:}
    $$\frac{\delta[\Delta]}{\Delta}=E_2,\qquad \frac{\delta[J]}{J}=-\frac{E_6}{E_4}.$$
\end{thm}
\begin{proof}
    \transl{We apply Lemma~\ref{\en{EN}lemPQRholom} to the family of lattices $L_\tau$. Here $\omega_1=1$ and $\omega_2=\tau$. Since $\omega_1'=0$ and $\omega_2'=1$, Lemma~\ref{\en{EN}lemPQRholom} therefore gives: }%
    {}%
    {Wir wenden Lemma~\ref{\en{EN}lemPQRholom} auf die Gitterfamilie $L_\tau$ an. Für diese gilt $\omega_1=1$ und $\omega_2=\tau$. Wegen $\omega_1'=0$ und $\omega_2'=1$ folgt somit aus Lemma~\ref{\en{EN}lemPQRholom}:}
    $$0=-Q-P\eta_1\qquad\text{\und}\qquad 1=-Q\tau-P\eta_2.$$
    \transl{The left equation gives $-Q\tau=P\eta_1\tau$. With the right one it follows that $1=P\eta_1\tau-P\eta_2$.
The Legendre relation \cite[Prop.~2.4]{\en{EN}Milla} for the lattice $L_\tau$ reads $\eta_1\tau-\eta_2=2\pi i$, and hence $1=P(\eta_1\tau-\eta_2)=2\pi i P$, so }%
    {}%
    {Die linke Gleichung liefert $-Q\tau=P\eta_1\tau$. Mit der rechten folgt dann $1=P\eta_1\tau-P\eta_2$.
    Die Legendre-Relation \cite[Satz~2.4]{\en{EN}Milla} fürs Gitter $L_\tau$ lautet $\eta_1\tau-\eta_2=2\pi i$, und somit $1=P(\eta_1\tau-\eta_2)=2\pi i P$, also}
    $$P=\frac{1}{2\pi i}\qquad\text{\und}\qquad Q=-P\eta_1=-\frac{\eta_1}{2\pi i}.$$
    \transl{By \cite[Thm.~4.5]{\en{EN}Milla} we have: }%
    {}%
    {Nach \cite[Thm.~4.5]{\en{EN}Milla} gilt:}
    \begin{align*}
        A=g_2(L_\tau) &=\frac{4\pi^4}{3}E_4,\\
        B=g_3(L_\tau) &= \frac{8\pi^6}{27}E_6,\\
        \eta_1(L_\tau) &=\frac{\pi^2}{3}E_2.
    \end{align*}
    \transl{Hence for $P$, $Q$ and $R$: }%
    {}%
    {Somit folgt für $P$, $Q$ und $R$:}
   $$P = \frac{1}{2\pi i},\qquad
     Q = \frac{\eta_1(L_\tau)}{-2\pi i} = \frac{\pi i}{6}E_2,\qquad 
     R = \frac{P}{12}\cdot A = \frac{-\pi^3 i}{18}E_4.$$
    \transl{From the definition $Q:=\frac{\Delta'}{12\Delta}$ it therefore follows that }%
    {}%
    {Aus der Definition $Q:=\frac{\Delta'}{12\Delta}$ folgt somit }
    $$\frac{\delta[\Delta]}{\Delta}=\frac{\Delta'}{2\pi i\Delta}=\frac{12Q}{2\pi i}=E_2. $$
   \transl{The second equation from \ref{\en{EN}lemPQRholom} reads $\eta'=R\omega+Q\eta$. With $\omega_1=1$ it follows that }%
   {}%
   {Die zweite Gleichung aus \ref{\en{EN}lemPQRholom} lautet $\eta'=R\omega+Q\eta$. Mit $\omega_1=1$ folgt}
   \begin{align*}
       \frac{\pi^2}{3}E_2' = \frac{-\pi^3 i}{18}E_4 + \frac{\pi^3 i}{18}E_2^2.
   \end{align*}
       \transl{Multiplying by $\frac{3}{2\pi^3 i}$ yields }%
       {}%
       {Multiplikation mit $\frac{3}{2\pi^3 i}$ liefert}
   $$\delta[E_2] = \frac{1}{2\pi i}E_2' = \frac{E_2^2-E_4}{12}.$$
    \transl{Lemma \ref{\en{EN}lemabstri} states that $A'=4QA+6PB$ and $B' = 6QB+\tfrac13 PA^2$, so }%
    {}%
    {Lemma \ref{\en{EN}lemabstri} besagt $A'=4QA+6PB$ und $B' = 6QB+\tfrac13 PA^2$, also}
    \begin{align*}
\frac{4\pi^4}{3} E_4' = \frac{8\pi^5 i E_2E_4}{9}-\frac{8\pi^5 i E_6}{9}
\qquad\text{\und}\qquad
\frac{8\pi^6}{27}E_6' = \frac{8\pi^7 i}{27}E_2E_6-\frac{8\pi^7 i}{27}E_4^2.
    \end{align*}
    \transl{Multiplying by $\frac{3}{8\pi^5 i}$ and by $\frac{27}{16\pi^7 i}$, respectively, yields }%
    {}%
    {Multiplikation mit $\frac{3}{8\pi^5 i}$ bzw. mit $\frac{27}{16\pi^7 i}$ liefert}
   $$\delta[E_4] = \frac{1}{2\pi i}E_4' = \frac{E_2E_4-E_6}{3}
   \qquad\text{\und}\qquad
   \delta[E_6] = \frac{1}{2\pi i}E_6' = \frac{E_2E_6-E_4^2}{2}.$$
   \transl{Finally, it follows from $J=\frac{g_2^3}{\Delta}=\frac{A^3}{\Delta}$, $A'=4QA+6PB$ and $Q=\frac{\Delta'}{12\Delta}$ that }%
   {}%
   {Schließlich folgt aus $J=\frac{g_2^3}{\Delta}=\frac{A^3}{\Delta}$ und $A'=4QA+6PB$ und $Q=\frac{\Delta'}{12\Delta}$, dass }
   $$\frac{J'}{J}=3\frac{A'}{A}-\frac{\Delta'}{\Delta}
   =3\frac{4QA+6PB}{A}-12Q = \frac{18PB}{A}=\frac{18}{2\pi i}\cdot \frac{8\pi^6}{27}E_6\cdot \frac{3}{4\pi^4E_4}=\frac{-2\pi i E_6}{E_4}$$
   \transl{and hence $\frac{\delta[J]}{J}=\frac{1}{2\pi i}\frac{J'}{J}=-\frac{E_6}{E_4}$. }%
   {}%
   {und somit $\frac{\delta[J]}{J}=\frac{1}{2\pi i}\frac{J'}{J}=-\frac{E_6}{E_4}$ gilt.}
\end{proof}

\begin{lem}\transl{For meromorphic functions $f_k$ without zeros we have: }%
{}%
{Für meromorphe nullstellenfreie Funktionen $f_k$ gilt:}\label{\en{EN}lemlogabl}
    $$f=\prod_k f_k\qquad\Longrightarrow\qquad \frac{f'}{f}=\sum_k \frac{f_k'}{f_k}.$$
    \transl{$f'/f$ is also called the ``logarithmic derivative'', because for positive real-valued functions $f$ the chain rule gives $\ln(f)'=f'/f$. }%
    {}%
    {$f'/f$ heißt auch \glqq logarithmische Ableitung\grqq~, weil für positiv-rellwertige Funktionen $f$ nach der Kettenregel $\ln(f)'=f'/f$ gilt.}
\end{lem}
\begin{proof}
    \transl{For $f=f_1\cdot f_2$, the product rule gives }%
    {}%
    {Für $f=f_1\cdot f_2$ gilt nach der Produktregel }
    $$\frac{f'}{f}=\frac{f_1'f_2+f_1f_2'}{f_1f_2}=\frac{f_1'}{f_1}+\frac{f_2'}{f_2}.$$
    \transl{For finite products of $n$ functions, the statement follows by induction on $n$.
For $n\rightarrow\infty$, the statement follows from the Weierstraß convergence theorem. }%
    {}%
    {Bei endlichen Produkten von $n$ Funktionen folgt die Aussage per Induktion über $n$.
    Für $n\rightarrow\infty$ folgt die Aussage aus dem Weierstraß'schen Konvergenzsatz.}
\end{proof}

\begin{thm}\label{\en{EN}satzproddelta}
\transl{For all $\tau\in\mathbb H$, with $q=e^{2\pi i \tau}$, the discriminant satisfies: }%
{}%
{Für alle $\tau\in\mathbb H$ gilt mit $q=e^{2\pi i \tau}$ für die Diskriminante:}
$$\Delta(\tau)=(2\pi)^{12}q\prod_{n=1}^\infty(1-q^n)^{24}.$$
\transl{Using the Dedekind $\eta$ function, this can also be written as follows: }%
{}%
{Mit der Dedekind'schen $\eta$-Funktion kann man das auch wie folgt schreiben:}
$$\Delta(\tau)=(2\pi)^{12}\eta(\tau)^{24}\qquad\text{\mitt}\qquad\eta(\tau):=e^{{\pi i\tau}/{12}}\prod_{n=1}^\infty(1-q^n).$$
\end{thm}
\begin{proof}
    \transl{On compact subsets of $\mathbb H$ we have $0<|q|=e^{-2\pi\im(\tau)}\leq r<1$.
Therefore the sum $\sum_n|q|^n$ converges uniformly on compact subsets of $\mathbb H$.
Hence the product $\Pi:=q\prod_{n=1}^\infty(1-q^n)^{24}$ converges absolutely and locally uniformly in $\mathbb H$.
Thus $\Pi$ is holomorphic and has no zeros in $\mathbb H$ (no factor is zero).
With $\frac{\mathrm d}{\mathrm d \tau}=2\pi i q \frac{\mathrm d}{\mathrm d q}$ it follows that }%
    {}%
    {In kompakten Teilmengen von $\mathbb H$ gilt $0<|q|=e^{-2\pi\im(\tau)}\leq r<1$.
    Die Summe $\sum_n|q|^n$ ist in kompakten Teilmengen von $\mathbb H$ deshalb gleichmäßig konvergent.
    Das Produkt $\Pi:=q\prod_{n=1}^\infty(1-q^n)^{24}$ konvergiert somit absolut und lokal gleichmäßig in $\mathbb H$.
    $\Pi$ ist also in $\mathbb H$ holomorph und nullstellenfrei (kein Faktor ist Null).
    Mit $\frac{\mathrm d}{\mathrm d \tau}=2\pi i q \frac{\mathrm d}{\mathrm d q}$ folgt}
    \begin{align*}
        \frac{\Pi'(\tau)}{\Pi(\tau)} &= 2\pi i q\frac{\frac{\mathrm d}{\mathrm d q} \Pi(q)}{\Pi(q)}.
    \end{align*}
    \transl{Now we use Lemma~\ref{\en{EN}lemlogabl} with $f_0(q)=q$ and $f_n(q)=(1-q^n)^{24}$: }%
    {}%
    {Nun nutzen wir Lemma~\ref{\en{EN}lemlogabl} mit $f_0(q)=q$ und $f_n(q)=(1-q^n)^{24}$:}
    \begin{align*}
        \frac{\Pi'(\tau)}{\Pi(\tau)} &= 2\pi i q\left(\frac{1}{q}+\sum_{n=1}^\infty\frac{24(1-q^n)^{23}\cdot(-nq^{n-1})}{(1-q^n)^{24}}\right)
        =2\pi i\underbrace{\left(1-24\sum_{n=1}^\infty\frac{nq^n}{1-q^n}\right)}_{= E_2(\tau)}.
    \end{align*}
    \transl{By Prop.~\ref{\en{EN}abdelt} we also have $\Delta'/\Delta = 2\pi i E_2(\tau)$, so
$\Delta'/\Delta=\Pi'/\Pi$ and $\Delta'\Pi=\Delta\Pi'$, and hence
$\frac{\mathrm d}{\mathrm d \tau}\lk\frac{\Delta}{\Pi}\rk=\frac{\Delta'\Pi-\Delta\Pi'}{\Pi^2}=0$, so $\Delta/\Pi=C$ with a constant $C\in\mathbb C$.
The prefactor $C=(2\pi)^{12}$ now follows from comparing the $q$-expansions of $\Pi=q+O(q^2)$ and $\Delta=\frac{(2\pi)^{12}}{1728}(E_4^3-E_6^2)=\frac{(2\pi)^{12}}{1728}\cdot(1+720q-(1-1008q)+O(q^2))={(2\pi)^{12}}q+O(q^2)$. }%
    {}%
    {Nach Satz \ref{\en{EN}abdelt} gilt auch $\Delta'/\Delta = 2\pi i E_2(\tau)$, also 
    $\Delta'/\Delta=\Pi'/\Pi$ und $\Delta'\Pi=\Delta\Pi'$ und somit
    $\frac{\mathrm d}{\mathrm d \tau}\lk\frac{\Delta}{\Pi}\rk=\frac{\Delta'\Pi-\Delta\Pi'}{\Pi^2}=0$, also $\Delta/\Pi=C$ mit konstantem $C\in\mathbb C$.
    Der Vorfaktor $C=(2\pi)^{12}$ folgt nun aus dem Vergleich der $q$-Entwicklungen von $\Pi=q+O(q^2)$ und $\Delta=\frac{(2\pi)^{12}}{1728}(E_4^3-E_6^2)=\frac{(2\pi)^{12}}{1728}\cdot(1+720q-(1-1008q)+O(q^2))={(2\pi)^{12}}q+O(q^2)$.}
\end{proof}

\begin{thm}\label{\en{EN}prods}
\transl{For all $\tau\in\mathbb H$, with $q=e^{2\pi i \tau}$, the coordinate $s$ satisfies: }%
{}%
{Für alle $\tau\in\mathbb H$ gilt mit $q=e^{2\pi i \tau}$ für die Koordinate $s$:}
$$s=64q\prod_{n=1}^\infty(1+q^n)^{24}=\sum_{n=1}^\infty c_n q^n
\qquad\text{\mitt}\qquad c_n\geq 0\qquad\text{\und}\qquad c_1=64.$$
\end{thm}
\begin{proof}
    \transl{The product formula for $s$ follows directly from Prop.~\ref{\en{EN}satzproddelta} and $1-q^{2n}=(1-q^n)(1+q^n)$: }%
    {}%
    {Die Produktformel von $s$ folgt direkt aus Satz \ref{\en{EN}satzproddelta} und $1-q^{2n}=(1-q^n)(1+q^n)$:}
    \begin{align*}
        s=64\frac{\Delta(2\tau)}{\Delta(\tau)}=64\frac{q^2}{q}\prod_{n=1}^\infty\left(\frac{1-q^{2n}}{1-q^n}\right)^{24}
        =64q\prod_{n=1}^\infty(1+q^n)^{24}.
    \end{align*}
    \transl{The coefficients $c_n$ are nonnegative, because a product of power series with nonnegative coefficients is again a power series with nonnegative coefficients. }%
    {}%
    {Die Koeffizienten $c_n$ sind nichtnegativ, weil das Produkt von Potenzreihen mit nichtnegativen Koeffizienten wieder eine Potenzreihe mit nichtnegativen Koeffizienten liefert.}
\end{proof}

\section{\en{Estimates for}\de{Abschätzungen für} \texorpdfstring{$\im(\tau)>1$}{Im(tau)>1}}\label{\en{EN}kapHalbebene}
\renewcommand{\leftmark}{\en{Estimates for}\de{Abschätzungen für} $\im(\tau)>1$}
\transl{We prove some estimates that hold for $\im(\tau)>1$. These show that all denominators in the following chapters are nonzero. }%
{}%
{Wir beweisen einige Abschätzungen, die für $\im(\tau)>1$ gelten. Diese begründen, dass in den folgenden Kapiteln alle Nenner ungleich Null sind.}

\begin{lem}\label{\en{EN}lemwerti}\transl{At the point $\tau=i$ we have: }%
{}%
{An der Stelle $\tau=i$ gilt:}
    $$E_6(i)=0,\qquad J(i)=1,\qquad s(i)=\tfrac{1}{8}\qquad\text{\und}\qquad w(i)=\tfrac{32}{81}.$$
\end{lem}
\begin{proof}
     \transl{The lattice $L_i$ and the scaled lattice $i\cdot L_i$ consist of the same lattice points. This implies $G_6(L_i)=G_6(i\cdot L_i)$, and by the transformation behaviour: $G_6(L_i)=G_6(i\cdot L_i)=i^{-6}\cdot G_6(L_i)=-G_6(L_i)$, hence $G_6(L_i)=0$, that is, $E_6(i)=0$. From $J=\frac{g_2^3}{g_2^3-27g_3^2}$ and $g_3=0$ we get $J=1$, and with Thm.~\ref{\en{EN}theoJt} it follows that
$J-1=\frac{(1-8s)^2(1+s)}{27s}=0$, hence $s=-1$ or $s=\frac{1}{8}$. Since $q=e^{-2\pi}>0$, Prop.~\ref{\en{EN}prods} shows that $s>0$ and therefore $s=\frac{1}{8}$. Inserting this into the definition of $w$ yields $w=\frac{32}{81}$. }%
     {}%
     {Das Gitter $L_i$ und das skalierte Gitter $i\cdot L_i$ enthalten die gleichen Gitterpunkte. Daraus folgt $G_6(L_i)=G_6(i\cdot L_i)$ und auf Grund des Transformationsverhaltens: $G_6(L_i)=G_6(i\cdot L_i)=i^{-6}\cdot G_6(L_i)=-G_6(L_i)$ und somit $G_6(L_i)=0$ bzw. $E_6(i)=0$. Aus $J=\frac{g_2^3}{g_2^3-27g_3^2}$ und $g_3=0$ folgt $J=1$ und mit Thm.~\ref{\en{EN}theoJt} folgt 
     $J-1=\frac{(1-8s)^2(1+s)}{27s}=0$ und somit $s=-1$ oder $s=\frac{1}{8}$. Wegen $q=e^{-2\pi}>0$ folgt aus Satz \ref{\en{EN}prods}, dass $s>0$ ist und somit $s=\frac{1}{8}$. Einsetzen in die Definition von $w$ liefert $w=\frac{32}{81}$.}
\end{proof}

\begin{thm}\label{\en{EN}satz1234}
    \transl{For all $\tau$ with $\im(\tau)>1$ we have }%
    {}%
    {Für alle $\tau$ mit $\im(\tau)>1$ gilt}
    \begin{enumerate}
        \item $|s|<\frac{1}{8}$
        \item $|w|<\frac{32}{49}<1$
        \item \transl{$s\notin\left\{0,-1,1,\frac18,-\frac14\right\}$, hence $s(s+1)(s-1)(8s-1)(4s+1)\neq0$. }%
{}%
{$s\notin\left\{0,-1,1,\frac18,-\frac14\right\}$, also $s(s+1)(s-1)(8s-1)(4s+1)\neq0$.}
        \item \transl{$E_4(\tau)\neq0$ and $E_6(\tau)\neq 0$ }%
{}%
{$E_4(\tau)\neq0$ und $E_6(\tau)\neq 0$}
    \end{enumerate}
   
\end{thm}
\begin{proof}
\begin{enumerate}
    \item \transl{$s$ is a power series in $q$ with nonnegative coefficients (Prop.~\ref{\en{EN}prods}).
This implies the following estimate, valid for all $\tau\in\mathbb H$: }%
{}%
{$s$ ist eine Potenzreihe in $q$ mit nichtnegativen Koeffizienten (Satz~\ref{\en{EN}prods}).
    Daraus folgt die für alle $\tau\in\mathbb H$ gültige Abschätzung}
    $$|s(q)|\leq s(|q|).$$
    \transl{For $\im(\tau)>1$, however, $|q_\tau|=e^{-2\pi\im(\tau)}<e^{-2\pi}=q_i$ and hence $|s(q_\tau)|<s(q_i)$, or in $\tau$-notation $|s(\tau)|<s(i)$ with $s(i)=\frac{1}{8}$ from Lem.~\ref{\en{EN}lemwerti}. }%
    {}%
    {Für $\im(\tau)>1$ gilt aber $|q_\tau|=e^{-2\pi\im(\tau)}<e^{-2\pi}=q_i$ und somit $|s(q_\tau)|<s(q_i)$ bzw. in $\tau$-Notation $|s(\tau)|<s(i)$ mit $s(i)=\frac{1}{8}$ aus Lem.~\ref{\en{EN}lemwerti}.}
    \item \transl{From $|s|<\frac18$ it then follows for $w=\frac{4s}{(1+s)^2}$ that $|w|\leq\frac{4|s|}{(1-|s|)^2}<\frac{32}{49}<1$. }%
{}%
{Aus $|s|<\frac18$ folgt dann für $w=\frac{4s}{(1+s)^2}$, dass $|w|\leq\frac{4|s|}{(1-|s|)^2}<\frac{32}{49}<1$ gilt.}
    \item \transl{First, $s=64\Delta(2\tau)/\Delta(\tau)\neq 0$, because $\Delta\neq 0$ (by Prop.~\ref{\en{EN}satzDeltaNull}).
The other values are excluded since $|s|<\frac18$. }%
{}%
{Zunächst ist $s=64\Delta(2\tau)/\Delta(\tau)\neq 0$, weil (nach Satz \ref{\en{EN}satzDeltaNull}) $\Delta\neq 0$ ist.
    Die anderen Werte sind wegen $|s|<\frac18$ ausgeschlossen.}
    \item \transl{Thm.~\ref{\en{EN}theoJt} gives $\frac{g_2^3}{\Delta}=J=\frac{(1+4s)^3}{27s}$ and $\frac{27g_3^2}{\Delta}=J-1=\frac{(1-8s)^2(1+s)}{27s}$. By step~(3), this implies $g_2\neq0$ and $g_3\neq 0$, that is, $E_4(\tau)\neq0$ and $E_6(\tau)\neq 0$. }%
{}%
{Aus Thm.~\ref{\en{EN}theoJt} folgt $\frac{g_2^3}{\Delta}=J=\frac{(1+4s)^3}{27s}$ und $\frac{27g_3^2}{\Delta}=J-1=\frac{(1-8s)^2(1+s)}{27s}$. Aus Schritt~(3) folgt hieraus $g_2\neq0$ und $g_3\neq 0$ bzw. $E_4(\tau)\neq0$ und $E_6(\tau)\neq 0$.}\hfill\qedhere
\end{enumerate}
\end{proof}

\begin{thm}\label{\en{EN}satzumkehr}
   \transl{For all $\tau$ with $\im(\tau)>1$ we have }%
   {}%
   {Für alle $\tau$ mit $\im(\tau)>1$ gilt }
   $$\frac{\mathrm ds}{\mathrm d\tau}=2\pi i\cdot s\cdot \frac{1+4s}{1-8s}\cdot\frac{E_6}{E_4}\neq0.$$
   \transl{Hence the map $s=s(\tau)$ is locally invertible with a locally defined inverse function $\tau=\tau(s)$. In particular, all functions $\Phi(\tau)$ can locally be regarded as functions $\Psi(s)=\Phi(\tau(s))$. }%
   {}%
   {Somit ist die Abbildung $s=s(\tau)$ lokal invertierbar mit lokal definierter Umkehrfunktion $\tau=\tau(s)$. Insbesondere können alle Funktionen $\Phi(\tau)$ lokal als Funktionen $\Psi(s)=\Phi(\tau(s))$ aufgefasst werden.}
\end{thm}
\begin{proof}
 \transl{We start with $J=\frac{(1+4s)^3}{27s}$ from Thm.~\ref{\en{EN}theoJt} and hence }%
 {}%
 {Wir starten mit $J=\frac{(1+4s)^3}{27s}$ aus Thm.~\ref{\en{EN}theoJt} und somit}
    \begin{align*}
       \frac{\mathrm dJ}{\mathrm ds}&=\frac{12(1+4s)^2\cdot 27s-(1+4s)^3\cdot 27}{(27s)^2}
       =\frac{(1+4s)^2(12s-(1+4s))}{27s^2}\\
       &=\frac{(1+4s)^2(8s-1)}{27s^2}=\frac{8s-1}{4s+1}\cdot \frac{J}{s}.
    \end{align*}
    \transl{For the differential operator $\delta:=\frac{1}{2\pi i}\frac{\mathrm d}{\mathrm d\tau}= q\frac{\mathrm d}{\mathrm dq}$, the chain rule reads $\delta[J]=\frac{\mathrm dJ}{\mathrm ds}\delta[s]$, and hence }%
    {}%
    {Für den Ableitungsoperator $\delta:=\frac{1}{2\pi i}\frac{\mathrm d}{\mathrm d\tau}= q\frac{\mathrm d}{\mathrm dq}$ lautet die Kettenregel $\delta[J]=\frac{\mathrm dJ}{\mathrm ds}\delta[s]$ und somit}
    \begin{align*}
        \frac{\delta[s]}{s}=\frac{\delta[J]}{s\frac{\mathrm dJ}{\mathrm ds}}=\frac{4s+1}{8s-1}\frac{\delta[J]}{J}
    \end{align*}
\transl{By Prop.~\ref{\en{EN}abdelt} we have $\frac{\delta[J]}{J}=-\frac{E_6}{E_4}$ and hence $\frac{\mathrm ds}{\mathrm d\tau}=2\pi i s \frac{1+4s}{1-8s}\frac{E_6}{E_4}$.
Prop.~\ref{\en{EN}satz1234} then gives $\frac{\mathrm ds}{\mathrm d\tau}\neq 0$.
The invertibility of the map $s=s(\tau)$ now follows from the inverse function theorem. }%
{}%
{Nach Satz~\ref{\en{EN}abdelt} gilt $\frac{\delta[J]}{J}=-\frac{E_6}{E_4}$ und somit $\frac{\mathrm ds}{\mathrm d\tau}=2\pi i s \frac{1+4s}{1-8s}\frac{E_6}{E_4}$.
Aus Satz~\ref{\en{EN}satz1234} folgt dann $\frac{\mathrm ds}{\mathrm d\tau}\neq 0$.
    Die Umkehrbarkeit der Abbildung $s=s(\tau)$ folgt nun aus dem Umkehrsatz.}
\end{proof}

\section{\en{Elliptic Curves}\de{Elliptische Kurven} \texorpdfstring{$\widehat{E}(s)$}{\emph{E(s)}} \en{and their Lattices}\de{und ihre Gitter} \texorpdfstring{$\widehat{L}(s)$}{\emph{L(s)}}}\label{\en{EN}kapKurvenGitter}
\renewcommand{\leftmark}{\en{Elliptic Curves}\de{Elliptische Kurven} $\widehat{E}(s)$ \en{and their Lattices}\de{und ihre Gitter} $\widehat{L}(s)$}
\transl{In this chapter we define a family $\widehat{E}(s)$ of elliptic curves via two Weierstraß invariants $\widehat{g_2}(s)$ and $\widehat{g_3}(s)$ which match exactly $J=\frac{(1+4s)^3}{27s}$ from Thm.~\ref{\en{EN}theoJt}. Then we construct a holomorphic family of lattices $\widehat{L}(s)$ which is the period lattice of this family of elliptic curves.
Finally, we determine the coefficients of the Picard Fuchs differential equation for this family of lattices. }%
{}%
{In diesem Kapitel definieren wir über zwei Weierstraß-Invarianten $\widehat{g_2}(s)$ und $\widehat{g_3}(s)$, die genau zu $J=\frac{(1+4s)^3}{27s}$ aus Thm.~\ref{\en{EN}theoJt} passen, eine Familie $\widehat{E}(s)$ von elliptischen Kurven. Dann konstruieren wir eine holomorphe Gitterfamilie $\widehat{L}(s)$, die das Periodengitter dieser elliptischen Kurvenfamilie ist.
Schließlich ermitteln wir noch die Koeffizienten der Picard-Fuchs-Differentialgleichung für diese Gitterfamilie.}

\begin{defi}\label{\en{EN}defig2hut}
    \transl{For $s\in\mathbb C$ we define }%
    {}%
    {Für $s\in\mathbb C$ definieren wir}
    $$\widehat{g_2}(s):=27(1+s)(1+4s)\qquad\text{\und}\qquad\widehat{g_3}(s)=27(1+s)^2(1-8s).$$
    \transl{The family $\widehat E$ then assigns to each $s\in\mathbb C\setminus\{0;-1\}$ the following set of points: }%
    {}%
    {Die Familie $\widehat E$ ordnet dann jedem $s\in\mathbb C\setminus\{0;-1\}$ die folgende Punktemenge zu:}
    $$\widehat{E}(s) = \left\{(x,y)\in\mathbb C^2\left| y^2=4x^3-\widehat{g_2}(s) x - \widehat{g_3}(s)\right.\right\}$$    
\end{defi}

\begin{lem}\label{\en{EN}J-hut}
    \transl{For all $s\in\mathbb C\setminus\{0;-1\}$, the sets $\widehat{E}(s)$ from Definition \ref{\en{EN}defig2hut} are elliptic curves with discriminant and invariant }%
    {}%
    {Die Punktemengen $\widehat{E}(s)$ aus Definition \ref{\en{EN}defig2hut} sind für alle $s\in\mathbb C\setminus\{0;-1\}$ elliptische Kurven mit Diskriminante und Invariante}
    $$\widehat{\Delta}(s) = 27^4s(1+s)^3,\qquad \widehat{J}(s)=\frac{(1+4s)^3}{27s}.$$
\end{lem}
\begin{proof}
    \transl{The discriminant $\widehat{\Delta}$ of $\widehat{E}(s)$ is }%
    {}%
    {Die Diskriminante $\widehat{\Delta}$ von $\widehat{E}(s)$ ist}
    \begin{align*}
        \widehat{\Delta}(s) &= \widehat{g_2}(s)^3-27\widehat{g_3}(s)^2=27^3(1+s)^3\left[(1+4s)^3-(1+s)(1-8s)^2\right]
    \end{align*}
    \transl{Since $(1+4s)^3=1+12s+48s^2+64s^3$ and $(1+s)(1-8s)^2=(1+s)(1-16s+64s^2)=1-15s+48s^2+64s^3$, the square bracket has the value $27s$, so }%
    {}%
    {Mit $(1+4s)^3=1+12s+48s^2+64s^3$ und $(1+s)(1-8s)^2=(1+s)(1-16s+64s^2)=1-15s+48s^2+64s^3$ folgt, dass die eckige Klammer den Wert $27s$ hat, also gilt}
    \begin{align*}
        \widehat{\Delta}(s) = \widehat{g_2}(s)^3-27\widehat{g_3}(s)^2 = 27^4 s (1+s)^3.
    \end{align*}
    \transl{Thus for $s\notin\{0;-1\}$ we have $\widehat{\Delta}(s)\neq 0$, and $\widehat{E}(s)$ is an elliptic curve.
Furthermore, for the invariant $\widehat{J}$ of this elliptic curve: }%
    {}%
    {Für $s\notin\{0;-1\}$ gilt also $\widehat{\Delta}(s)\neq 0$ und $\widehat{E}(s)$ ist eine elliptische Kurve.
    Weiter folgt für die Invariante $\widehat{J}$ dieser elliptischen Kurve:}\belowdisplayskip=-12pt
    \begin{align*}
        \widehat{J}(s)= \frac{\widehat{g_2}(s)^3}{\widehat{\Delta}(s)} = \frac{27^3(1+s)^3(1+4s)^3}{27^4 s (1+s)^3}=\frac{(1+4s)^3}{27s}.
    \end{align*}
\end{proof}

\begin{lem}\label{\en{EN}lemg2g3}
    \transl{If $\im(\tau)>1$, $s=s(\tau)$ is defined as in Thm.~\ref{\en{EN}theoJt} and $\widehat{g_{k}}$ as in Def.~\ref{\en{EN}defig2hut}, then the Weierstraß invariants of $L_\tau$ satisfy: }%
    {}%
    {Wenn $\im(\tau)>1$ und $s=s(\tau)$ wie in Thm.~\ref{\en{EN}theoJt} definiert ist und $\widehat{g_{k}}$ wie in Def.~\ref{\en{EN}defig2hut}, dann gelten folgende Darstellungen der Weierstraß-Invarianten von $L_\tau$:}
    $$\frac{g_2(L_\tau)^3}{g_3(L_\tau)^2}=\frac{27(1+4s)^3}{(1+s)(1-8s)^2}=\frac{\widehat{g_2}(s)^3}{\widehat{g_3}(s)^2}.$$
\end{lem}
\begin{proof}
    \transl{From $J:=\frac{g_2^3}{g_2^3-27g_3^2}$ it follows that $(g_2^3-27g_3^2)J=g_2^3$, that is, $g_2^3\cdot(J-1)=27g_3^2\cdot J$, so }%
    {}%
    {Aus $J:=\frac{g_2^3}{g_2^3-27g_3^2}$ folgt $(g_2^3-27g_3^2)J=g_2^3$ bzw. $g_2^3\cdot(J-1)=27g_3^2\cdot J$, also}
    $$\frac{g_2(L_\tau)^3}{g_3(L_\tau)^2}=\frac{27J(L_\tau)}{J(L_\tau)-1}.$$
    \transl{By Thm.~\ref{\en{EN}theoJt} we have $J=\frac{(1+4s)^3}{27s}$ and $J-1=\frac{(1-8s)^2(1+s)}{27s}$, so }%
    {}%
    {Nach Thm.~\ref{\en{EN}theoJt} gilt $J=\frac{(1+4s)^3}{27s}$ und $J-1=\frac{(1-8s)^2(1+s)}{27s}$, also}
    $$\frac{g_2(L_\tau)^3}{g_3(L_\tau)^2}=\frac{27J(L_\tau)}{J(L_\tau)-1}=\frac{27(1+4s)^3}{(1-8s)^2(1+s)}.$$
    \transl{The same holds for $\widehat{g_2}$ and $\widehat{g_3}$: }%
    {}%
    {Für $\widehat{g_2}$ und $\widehat{g_3}$ gilt das Gleiche:}\belowdisplayskip=-12pt
    \begin{align*}\frac{\widehat{g_2}(s)^3}{\widehat{g_3}(s)^2}=\frac{27^3(1+s)^3(1+4s)^3}{27^2(1+s)^4(1-8s)^2}=\frac{27(1+4s)^3}{(1-8s)^2(1+s)}.\end{align*}
\end{proof}

\begin{thm}\label{\en{EN}sateindeut}
    \transl{The Weierstraß invariants $(g_2,g_3)$ uniquely determine a lattice. That is, if two lattices $L$ and $L'$ satisfy $g_2(L)=g_2(L')$ and $g_3(L)=g_3(L')$, then $L=L'$. }%
    {}%
    {Die Weierstraß-Invarianten $(g_2,g_3)$ legen ein Gitter eindeutig fest. Wenn also für zwei Gitter $L$ und $L'$ gilt: $g_2(L)=g_2(L')$ und $g_3(L)=g_3(L')$, dann folgt $L=L'$.}
\end{thm}
\begin{proof}
    \transl{By \cite[Prop.~1.19]{\en{EN}Milla}, we have the following Laurent series expansion around $z=0$: }%
    {}%
    {Nach \cite[Satz~1.19]{\en{EN}Milla} gilt um $z=0$ die Laurent-Entwicklung:}
    $$\wp(z;L)=\frac{1}{z^2}+S(z)\qquad\text{\mitt}\qquad S(z):=\sum_{n=1}^\infty (2n+1)G_{2n+2}(L) z^{2n}.$$
    \transl{From the differential equation of the $\wp$ function in \cite[Prop.~1.20]{\en{EN}Milla}, differentiation gives }%
    {}%
    {Aus der Differentialgleichung der $\wp$-Funktion in \cite[Satz~1.20]{\en{EN}Milla} folgt durch Ableiten}
    $$\wp''(z;L)=6\wp(z;L)^2-\tfrac12 g_2(L).$$
    \transl{On the left-hand side we obtain }%
    {}%
    {Auf der linken Seite erhalten wir}    
    $$\wp''(z;L)=\frac{6}{z^4}+\sum_{n=1}^\infty(2n+1)2n(2n-1)G_{2n+2}(L)z^{2n-2}$$
    \transl{and on the right-hand side, with $g_2(L):=60G_4(L)$, }%
    {}%
    {und rechts mit $g_2(L):=60G_4(L)$}
    $$6\wp(z;L)^2-\tfrac12 g_2(L)=\frac{6}{z^4}+\frac{12}{z^2}S(z)+6S(z)^2-30G_4(L).$$
    \transl{This implies }%
    {}%
    {Daraus folgt}
    \begin{align*}
       &\sum_{n=1}^\infty(2n+1)2n(2n-1)G_{2n+2}(L)z^{2n-2} \\
    &= 12\sum_{n=1}^\infty (2n+1)G_{2n+2}(L) z^{2n-2}+6\left(\sum_{n=1}^\infty (2n+1)G_{2n+2}(L) z^{2n}\right)^2-30 G_4(L)
    \end{align*}
    \transl{The constant terms cancel as expected ($6G_4=36G_4-30G_4$), and we are left with }%
    {}%
    {Die konstanten Terme heben sich wie erwartet auf ($6G_4=36G_4-30G_4$), es verbleibt}
    \begin{align*}
       &\sum_{n=2}^\infty(2n+1)[2n(2n-1)-12]G_{2n+2}(L)z^{2n-2} 
    &= 6\left(\sum_{n=1}^\infty (2n+1)G_{2n+2}(L) z^{2n}\right)^2.
    \end{align*}
    \transl{Here the square bracket satisfies $2n(2n-1)-12=4n^2-2n-12=2(n-2)(2n+3)$, so the sum effectively starts only at $n=3:$ }%
    {}%
    {Hier gilt in der eckigen Klammer $2n(2n-1)-12=4n^2-2n-12=2(n-2)(2n+3)$, also beginnt die Summe effektiv erst bei $n=3:$}
    \begin{align*}
       &\sum_{n=3}^\infty2(n-2)(2n+3)(2n+1)G_{2n+2}(L)z^{2n-2} 
    &= 6\left(\sum_{n=1}^\infty (2n+1)G_{2n+2}(L) z^{2n}\right)^2.
    \end{align*}
    \transl{Comparing the coefficients of $z^{2k-2}$ yields, for $k\ge3$, the recursion }%
    {}%
    {Ein Koeffizientenvergleich vor $z^{2k-2}$ liefert für $k\ge3$ die Rekursion}
    $$ 2(k-2)(2k+3)(2k+1)G_{2k+2}(L)=\sum_{\substack{i+j=k-1\\ i,j\ge1}}6(2i+1)(2j+1)\,G_{2i+2}(L)\,G_{2j+2}(L).$$
    \transl{Therefore $G_{2k+2}$ for $k\geq 3$ can be expressed in terms of smaller $G_{2i+2}$ with $i<k$, and hence ultimately as a polynomial in $G_4=\frac{1}{60}g_2$ and in $G_6=\frac{1}{140}g_3$.
So the Laurent series of $\wp(z;L)$ is already uniquely determined by $g_2$ and $g_3$.
Thus for two lattices with the same Weierstraß invariants, the identity theorem gives $\wp(z;L)=\wp(z;L')$.
The lattices are therefore the sets of poles of the same function and hence equal. }%
    {}%
    {Somit kann $G_{2k+2}$ für $k\geq 3$ durch kleinere $G_{2i+2}$ mit $i<k$ ausgedrückt werden, also letztlich als Polynom in $G_4=\frac{1}{60}g_2$ und in $G_6=\frac{1}{140}g_3$.
    Die Laurentreihe von $\wp(z;L)$ ist also durch $g_2$ und $g_3$ bereits eindeutig festgelegt.
    Für zwei Gitter mit gleichen Weierstraß-Invarianten gilt also nach dem Identitätssatz $\wp(z;L)=\wp(z;L')$.
    Die Gitter sind also Polstellenmengen der selben Funktion und somit gleich.}
\end{proof}

\begin{thm}[\en{Period lattice $\widehat L$}\de{Periodengitter $\widehat L$ zur Kurve $\widehat E(s)$}]\label{\en{EN}satz63}
    \transl{For $\im\tau>1$ and $s=s(\tau)$ we define }%
    {}%
    {Für $\im\tau>1$ und $s=s(\tau)$ definieren wir}
    \begin{align*}
   \mu=\mu(\tau)&:=\frac{1+4s}{(1+s)(1-8s)}\cdot\frac{2\pi^2}{9}\cdot\frac{E_6(\tau)}{E_4(\tau)}.
    \end{align*}
    \transl{This is a holomorphic function of $\tau$, and we have }%
    {}%
    {Das ist eine holomorphe Funktion in $\tau$ und es gilt}
    $$\mu(\tau)=\frac{\widehat{g_2}(s)}{\widehat{g_3}(s)}\frac{g_3(L_\tau)}{g_2(L_\tau)}$$
    \transl{with the functions $\widehat{g_k}$ from Def.~\ref{\en{EN}defig2hut} and the Weierstraß invariants $g_k$ of $L_\tau$. }%
    {}%
    {mit den Funktionen $\widehat{g_k}$ aus Def.~\ref{\en{EN}defig2hut} und den Weierstraß-Invarianten $g_k$ von $L_\tau$.}
    \transl{Then we choose an analytic branch of the square root and define the lattice }%
    {}%
    {Dann wählen wir einen analytischen Zweig der Quadratwurzel und definieren das Gitter} $$\widehat{L}:=\widehat{\omega_1}\cdot L_\tau\qquad\text{\mitt}\qquad \widehat{\omega_1}:=\sqrt{\mu(\tau)}.$$
    \transl{This lattice $\widehat{L}$ has the basic periods $\widehat{\omega_1}$ and $\widehat{\omega_2}=\widehat{\omega_1}\tau$ and the Weierstraß invariants }%
    {}%
    {Dieses Gitter $\widehat{L}$ hat die Basisperioden $\widehat{\omega_1}$ und $\widehat{\omega_2}=\widehat{\omega_1}\tau$ und die Weierstraß-Invarianten}
    $$g_2(\widehat{L}) = \widehat{g_2}(s)\qquad\text{\und}\qquad g_3(\widehat{L}) = \widehat{g_3}(s).$$
    \transl{In particular, $\widehat L$ is then the period lattice of the elliptic curve $\widehat E(s)$. }%
    {}%
    {Insbesondere ist $\widehat L$ dann das Periodengitter zur elliptischen Kurve $\widehat E(s)$.}
\end{thm}
\begin{proof}
    \transl{By Prop.~\ref{\en{EN}satz1234} we have $E_4E_6\neq 0$ and $s\notin \{-1,-\frac14,\frac18\}$.
Hence the numerator and denominator of $\mu$ are finite and nonzero.
Furthermore, it follows from \cite[Thm.~4.5]{\en{EN}Milla} that }%
    {}%
    {Nach Satz~\ref{\en{EN}satz1234} gilt $E_4E_6\neq 0$ und $s\notin \{-1,-\frac14,\frac18\}$.
    Also sind Zähler und Nenner von $\mu$ endlich und nicht Null.
    Weiter folgt aus \cite[Thm.~4.5]{\en{EN}Milla}}
    \begin{align*}
        \frac{\widehat{g_2}(s)}{\widehat{g_3}(s)}\frac{g_3(L_\tau)}{g_2(L_\tau)}
        &= \frac{27(1+s)(1+4s)}{27(1+s)^2(1-8s)}\frac{\frac{8\pi^6}{27}E_6}{\frac{4\pi^4}{3}E_4}
        =\frac{1+4s}{(1+s)(1-8s)}\cdot\frac{2\pi^2}{9}\cdot\frac{E_6(\tau)}{E_4(\tau)}=\mu(\tau).
    \end{align*}
    \transl{Moreover, $\{\tau:\im\tau>1\}$ is simply connected, so there exists an analytic branch $\widehat{\omega_1}:=\sqrt{\mu(\tau)}$ of the square root. The choice of branch does not matter, because later we only need a representation of $\widehat{\omega_1}^2$, and the other branch of the square root leads to $-\widehat{\omega_1}$, where $-\widehat{L}=\widehat L$.
Then we use the transformation behaviour of the $g_k$ from \cite[Prop.~3.7]{\en{EN}Milla} with $\widehat{L}:=\widehat{\omega_1}\cdot L_\tau$: }%
    {}%
    {Außerdem ist $\{\tau:\im\tau>1\}$ einfach zusammenhängend, also existiert ein analytischer Zweig $\widehat{\omega_1}:=\sqrt{\mu(\tau)}$ der Quadratwurzel. Die Wahl spielt hier keine Rolle, weil wir später nur eine Darstellung von $\widehat{\omega_1}^2$ benötigen und der andere Zweig der Quadratwurzel auf $-\widehat{\omega_1}$ führt und $-\widehat{L}=\widehat L$ ist.
    Dann nutzen wir das Transformationsverhalten der $g_k$ aus \cite[Satz~3.7]{\en{EN}Milla} mit $\widehat{L}:=\widehat{\omega_1}\cdot L_\tau$:}
    \begin{align*}
        g_2(\widehat{L}) &= \widehat{\omega_1}^{-4}g_2(L_\tau)=\mu^{-2}g_2(L_\tau)
        =\frac{\widehat{g_3}(s)^2}{\widehat{g_2}(s)^2}\frac{g_2(L_\tau)^2}{g_3(L_\tau)^2}g_2(L_\tau)
        =\frac{\widehat{g_3}(s)^2}{\widehat{g_2}(s)^2}\cdot\frac{g_2(L_\tau)^3}{g_3(L_\tau)^2}\\
        g_3(\widehat{L}) &= \widehat{\omega_1}^{-6}g_3(L_\tau)=\mu^{-3}g_3(L_\tau)
        =\frac{\widehat{g_3}(s)^3}{\widehat{g_2}(s)^3}\frac{g_2(L_\tau)^3}{g_3(L_\tau)^3}g_3(L_\tau)
        =\frac{\widehat{g_3}(s)^3}{\widehat{g_2}(s)^3}\cdot\frac{g_2(L_\tau)^3}{g_3(L_\tau)^2}
    \end{align*}
    \transl{Here we additionally use Lemma \ref{\en{EN}lemg2g3} and obtain }%
    {}%
    {Hier nutzen wir noch Lemma \ref{\en{EN}lemg2g3} und erhalten}
    \begin{align*}
        g_2(\widehat{L}) &= \frac{\widehat{g_3}(s)^2}{\widehat{g_2}(s)^2}\cdot\frac{g_2(L_\tau)^3}{g_3(L_\tau)^2}
        =\frac{\widehat{g_3}(s)^2}{\widehat{g_2}(s)^2}\cdot\frac{\widehat{g_2}(s)^3}{\widehat{g_3}(s)^2}=\widehat{g_2}(s)\\
        g_3(\widehat{L}) &= \frac{\widehat{g_3}(s)^3}{\widehat{g_2}(s)^3}\cdot\frac{g_2(L_\tau)^3}{g_3(L_\tau)^2}
        =\frac{\widehat{g_3}(s)^3}{\widehat{g_2}(s)^3}\cdot\frac{\widehat{g_2}(s)^3}{\widehat{g_3}(s)^2}=\widehat{g_3}(s).
    \end{align*}
\transl{Thus the lattice $\widehat L$ has the same Weierstraß invariants as the elliptic curve $\widehat E(s)$ and is therefore, by Prop.~\ref{\en{EN}sateindeut}, its period lattice. }%
{}%
{Somit hat das Gitter $\widehat L$ die gleichen Weierstraß-Invarianten wie die elliptische Kurve $\widehat E(s)$ und ist also nach Satz \ref{\en{EN}sateindeut} ihr Periodengitter.}
\end{proof}

\begin{theo}[\en{Picard Fuchs}\de{Picard-Fuchs}]\label{\en{EN}theopicfu}
    \transl{The quantities $P$, $Q$ and $R$ from Def.~\ref{\en{EN}DefGitterFam} associated with $\widehat{L}(s)$ satisfy: }%
    {}%
    {Für die zu $\widehat{L}(s)$ gehörigen Größen $P$, $Q$ und $R$ aus Def.~\ref{\en{EN}DefGitterFam} gilt:}
    $$P=\frac{-1}{18s(s+1)},\qquad Q=\frac{4s+1}{12s(s+1)},\qquad R=-\frac{4s+1}{8s}.$$
    \transl{Therefore the basic periods $\widehat{\omega}_{1;2}$ of the lattice $\widehat{L}(s)$ locally satisfy }%
    {}%
    {Für die Basisperioden $\widehat{\omega}_{1;2}$ des Gitters $\widehat{L}(s)$ gilt deshalb lokal}
    $$\frac{\mathrm{d}^2\widehat{\omega}}{\mathrm{d}s^2}+\varrho_1\cdot\frac{\mathrm{d}\widehat{\omega}}{\mathrm{d}s}+\varrho_0\cdot\widehat{\omega} = 0\qquad\text{\mitt}\quad
    \varrho_1=\frac{2s+1}{s(s+1)}\quad\text{\und}\quad
    \varrho_0=\frac{4s+5}{16s(s+1)^2}.$$   
\end{theo}
\begin{proof}
    \transl{It follows from Prop.~\ref{\en{EN}satz63} that $\widehat{L}$ is the period lattice of $\widehat{E}(s)$.
By Prop.~\ref{\en{EN}satzumkehr} we have $\frac{\mathrm ds}{\mathrm d\tau}\neq 0$ for $\im(\tau)>1$, so $s$ is locally invertible and $\widehat{L}$ is locally a family of lattices holomorphic in $s$ in the sense of Def.~\ref{\en{EN}DefGitterFam}. By Lemma \ref{\en{EN}lemPQRholom}, the periods $\widehat{\omega}$ of $\widehat{L}(s)$ locally satisfy the differential equation }%
    {}%
    {Aus Satz \ref{\en{EN}satz63} folgt, dass $\widehat{L}$ das Periodengitter von $\widehat{E}(s)$ ist.
    Nach Satz \ref{\en{EN}satzumkehr} ist $\frac{\mathrm ds}{\mathrm d\tau}\neq 0$ für $\im(\tau)>1$, also ist $s$ lokal umkehrbar und $\widehat{L}$ lokal eine in $s$ holomorphe Gitterfamilie im Sinn von Def.~\ref{\en{EN}DefGitterFam}. Nach Lemma \ref{\en{EN}lemPQRholom} erfüllen die Perioden $\widehat{\omega}$ von $\widehat{L}(s)$ lokal die Differentialgleichung}
    \begin{align*}
    \omega''+\underbrace{\left(-\frac{P'}{P}\right)}_{=:\varrho_1}\omega' +\underbrace{\left(-Q^2+PR+Q'-\frac{QP'}{P}\right)}_{=:\varrho_0}\omega = 0.
    \end{align*}
    \transl{with $P$, $Q$ and $R$ from Def.~\ref{\en{EN}DefGitterFam}, where we insert $A=\widehat{g_2}(s)=27(1+s)(1+4s)$ and $B =\widehat{g_3}(s)= 27(1+s)^2(1-8s)$ from Def.~\ref{\en{EN}defig2hut}, as well as $\Delta = 27^4 s(1+s)^3$ from Lemma \ref{\en{EN}J-hut}. It remains to compute $(P,Q,R)$ and $(\varrho_0,\varrho_1)$. First, $A' = 27(8s+5)$ and }%
    {}%
    {mit $P$, $Q$ und $R$ aus Def.~\ref{\en{EN}DefGitterFam}, wobei wir $A=\widehat{g_2}(s)=27(1+s)(1+4s)$ und $B =\widehat{g_3}(s)= 27(1+s)^2(1-8s)$ aus Def.~\ref{\en{EN}defig2hut}, sowie $\Delta = 27^4 s(1+s)^3$ aus Lemma \ref{\en{EN}J-hut} einsetzen. Es verbleibt, $(P,Q,R)$ und $(\varrho_0,\varrho_1)$ zu berechnen. Zunächst ist $A' = 27(8s+5)$ und}
    \begin{align*}
    B' &= 27(2(1+s)(1-8s)-8(1+s)^2)
    =27(1+s)(2(1-8s)-8(1+s))\\
    &=27(1+s)(2-16s-8-8s)
    =-6\cdot27(1+s)(1+4s).
    \end{align*}
    \transl{This gives the numerator of $P$: }%
    {}%
    {Daraus folgt der Zähler von $P$:}
    \begin{align*}
    6AB'-9BA' &= -6^2\cdot 27^2(1+s)^2(1+4s)^2-9\cdot 27^2(1+s)^2(1-8s)(8s+5)\\
    &= -3^8(1+s)^2\left[4(1+4s)^2+(1-8s)(8s+5)\right]= -3^{10}(1+s)^2,
    \end{align*}
    \transl{since the square bracket gives $4(1+8s+16s^2)+8s+5-64s^2-40s=9$. }%
    {}%
    {denn die eckige Klammer liefert $4(1+8s+16s^2)+8s+5-64s^2-40s=9$.}
    \transl{Hence }%
    {}%
    {Also gilt}
    \begin{align*}
    P &= \frac{6 A B'-9 B A'}{2\Delta}
    =\frac{-3^{10}(1+s)^2}{2\cdot 27^4\cdot s(1+s)^3}=\frac{-1}{18s(s+1)}.
    \end{align*}
    \transl{The logarithmic derivative (Lem.~\ref{\en{EN}lemlogabl}) of $\Delta = 27^4 s(1+s)^3$ yields the value of $Q$: }%
    {}%
    {Die logarithmische Ableitung (Lem.~\ref{\en{EN}lemlogabl}) von $\Delta = 27^4 s(1+s)^3$ liefert den Wert von $Q$:}
    \begin{align*}
    Q &= \frac{\Delta'}{12\Delta}=\frac{1}{12}\left(\frac{1}{s}+\frac{3}{1+s}\right)=\frac{4s+1}{12s(s+1)}.
    \end{align*}
    \transl{Finally, $R$ as a function of $s$: }%
    {}%
    {Zuletzt noch $R$ als Funktion von $s$:}
    \begin{align*}
    R &= \frac{A}{12}\cdot P =\frac{27(1+s)(1+4s)}{12}\cdot\frac{-1}{18s(s+1)}= -\frac{4s+1}{8s}.
    \end{align*}
    \transl{The logarithmic derivative of $P=\frac{-1}{18s(s+1)}$ is }%
    {}%
    {Für die logarithmische Ableitung von $P=\frac{-1}{18s(s+1)}$ gilt}
    $$\frac{P'}{P}=\frac{-1}{s}+\frac{-1}{s+1}=-\frac{2s+1}{s(s+1)},\qquad\text{\en{thus}\de{also}}\qquad\varrho_1=-\frac{P'}{P}=\frac{2s+1}{s(s+1)}.$$
    \transl{Furthermore, the quotient rule gives $Q' = \frac{48s(s+1)-(4s+1)\cdot12(1+2s)}{144s^2(1+s)^2}=-\frac{4s^2+2s+1}{12s^2(s+1)^2}$, so }%
    {}%
    {Weiter liefert die Quotientenregel $Q' = \frac{48s(s+1)-(4s+1)\cdot12(1+2s)}{144s^2(1+s)^2}=-\frac{4s^2+2s+1}{12s^2(s+1)^2}$, also}
    \begin{align*}
        Q'-Q\frac{P'}{P} &= -\frac{4s^2+2s+1}{12s^2(s+1)^2}+\frac{4s+1}{12s(s+1)}\cdot \frac{2s+1}{s(s+1)}\\
        &=\frac{-4s^2-2s-1+(4s+1)(2s+1)}{12s^2(s+1)^2}
         =\frac{4s^2+4s}{12s^2(s+1)^2}=\frac{1}{3s(s+1)}.
    \end{align*}
    \transl{Furthermore, }%
    {}%
    {Weiter ist}
    \begin{align*}
        Q^2-PR &= \frac{(4s+1)^2}{12^2s^2(s+1)^2}- \frac{1}{18s(s+1)}\cdot\frac{4s+1}{8s}
        = \frac{(4s+1)^2-(4s+1)(s+1)}{144s^2(s+1)^2}\\
        &= \frac{(4s+1)(4s+1-s-1)}{144s^2(s+1)^2}=\frac{(4s+1)\cdot 3s}{144s^2(s+1)^2}=\frac{4s+1}{48s(s+1)^2}.
        \end{align*}
        \transl{So for $\varrho_0=\left(Q'-Q\frac{P'}{P}\right)-(Q^2-PR)$ we have }%
        {}%
        {Für $\varrho_0=\left(Q'-Q\frac{P'}{P}\right)-(Q^2-PR)$ gilt also}
        \begin{align*}
         \varrho_0&=\frac{1}{3s(s+1)}-\frac{4s+1}{48s(s+1)^2}=\frac{16(s+1)-4s-1}{48s(s+1)^2} =\frac{4s+5}{16s(s+1)^2}.
    \end{align*}
    \transl{This proves the expressions for $(P,Q,R)$ and for $(\varrho_0,\varrho_1)$ in Thm.~\ref{\en{EN}theopicfu}. }%
    {}%
    {Somit sind die Ausdrücke für $(P,Q,R)$ und für $(\varrho_0,\varrho_1)$ aus Thm.~\ref{\en{EN}theopicfu} bewiesen.}
\end{proof}

\begin{lem}\label{\en{EN}lemquasi}
    \transl{The basic quasi-periods $\widehat{\eta}_{1;2}$ of the elliptic curve $\widehat{E}(s)$ can be expressed in terms of the corresponding period $\widehat{\omega}_{1;2}$: }%
    {}%
    {Die Basisquasiperioden $\widehat{\eta}_{1;2}$ der elliptischen Kurve $\widehat{E}(s)$ können durch die zugehörige Periode $\widehat{\omega}_{1;2}$ dargestellt werden:}
    $$\widehat{\eta}=18s(1+s)\frac{\mathrm{d}\widehat{\omega}}{\mathrm{d}s}+\frac32\left(1+4s\right)\widehat{\omega}.$$
\end{lem}
\begin{proof}
    \transl{In Lemma~\ref{\en{EN}lemPQRholom} we proved $\omega' = -Q \omega - P \eta$, and in Thm.~\ref{\en{EN}theopicfu} we computed $P$ and $Q$; therefore }%
    {}%
    {In Lemma~\ref{\en{EN}lemPQRholom} haben wir $\omega' = -Q \omega - P \eta$ bewiesen und in Thm.~\ref{\en{EN}theopicfu} $P$ und $Q$ berechnet, somit gilt}\belowdisplayskip=-12pt
    \begin{align*}
    \widehat{\eta} = \frac{-1}{P}\left(\frac{\mathrm{d}\widehat{\omega}}{\mathrm{d}s}+Q\widehat{\omega}\right)
    &= 18s(1+s)\left(\frac{\mathrm{d}\widehat{\omega}}{\mathrm{d}s}+\frac{1+4s}{12s(1+s)}\widehat{\omega}\right)\\
    &= 18s(1+s)\frac{\mathrm{d}\widehat{\omega}}{\mathrm{d}s}+\frac{18(1+4s)}{12}\widehat{\omega}.
    \end{align*}
\end{proof}

\section{\en{Hypergeometric Representation of the Fundamental Period}\de{Hypergeometrische Darstellung der Basisperiode}~\texorpdfstring{$\widehat{\omega_1}(s)$}{\emph{w1(s)}} }\label{\en{EN}kapHyperDarstPeriode}
\renewcommand{\leftmark}{\en{Hypergeometric Representation of the Fundamental Period}\de{Hypergeometrische Darstellung der Basisperiode} $\widehat{\omega_1}(s)$}
\transl{In this chapter we prove Thm.~\ref{\en{EN}theodirekt} with the help of several auxiliary results. In these we show that the left-hand side and the right-hand side satisfy the same differential equation (\ref{\en{EN}dglll}), and that the space of holomorphic solutions of (\ref{\en{EN}dglll}) is one-dimensional. }%
{}%
{In diesem Kapitel beweisen wir Thm.~\ref{\en{EN}theodirekt} mit Hilfe einiger Hilfssätze. In diesen zeigen wir, dass die linke und die rechte Seite die gleiche Differentialgleichung (\ref{\en{EN}dglll}) erfüllen und zeigen, dass der Raum der holomorphen Lösungen von (\ref{\en{EN}dglll}) eindimensional ist.}

\begin{bem}
\transl{The classical way of proving Thm.~\ref{\en{EN}theodirekt} consists of four steps:
(1) a Kummer solution of the Picard Fuchs differential equation,
(2) a Pfaff transformation,
(3) a quadratic transformation and then
(4) the Clausen formula: }%
{}%
{Die klassische Art, Thm~\ref{\en{EN}theodirekt} zu beweisen besteht aus vier Schritten:
(1) eine Kummer'sche Lösung der Picard-Fuchs-Differentialgleichung,
(2) eine Pfaff-Transformation,
(3) eine quadratische Transformation und dann
(4) die Clausen-Formel:}
\begin{align*}
    \frac{9(1+s)}{2\pi^2}\cdot\widehat{\omega_1}^2
    &\overset{~(1)~}{=} \sqrt{1+s}\;{_2F_1}\bigl(\tfrac14,\tfrac14;1; -s\bigr)^2
    \overset{~(2)~}{=} {_2F_1}\bigl(\tfrac14,\tfrac34;1; \tfrac{s}{1+s}\bigr)^2\\
    &\overset{~(3)~}{=} {_2F_1}\bigl(\tfrac18,\tfrac38;1; w\bigr)^2
    \overset{~(4)~}{=} {_3F_2}\bigl(\tfrac14,\tfrac34,\tfrac12;1,1; w\bigr).
\end{align*}
\transl{Our proof bypasses these intermediate results.}%
{}%
{Unser Beweisweg verzichtet auf die Zwischenresultate.}
\end{bem}

\begin{defi}\label{\en{EN}defiFW}
    \transl{For $|w|<1$ we define }%
    {}%
    {Für $|w|<1$ definieren wir}
    $$F(w):={_3F_2}\lk\frac14,\frac34,\frac12;1,1;w\rk.$$
\end{defi}
\begin{bem}
     \transl{With $w=w(s)=\frac{4s}{(1+s)^2}$, Prop.~\ref{\en{EN}satz1234} gives $|w|<\frac{32}{49}<1$ for $\im(\tau)>1$, so the series $F(w)$ converges there. Figure \ref{\en{EN}abbPunkte} on p.~\pageref{\en{EN}abbPunkte} shows the region of convergence, and Lemma \ref{\en{EN}lemfaku} states the series representation explicitly. }%
     {}%
     {Mit $w=w(s)=\frac{4s}{(1+s)^2}$ gilt nach Satz \ref{\en{EN}satz1234} für $\im(\tau)>1$, dass $|w|<\frac{32}{49}<1$ ist, die Reihe $F(w)$ konvergiert dort also. Abbildung \ref{\en{EN}abbPunkte} auf S.~\pageref{\en{EN}abbPunkte} zeigt den Konvergenzbereich, Lemma \ref{\en{EN}lemfaku} gibt die Reihendarstellung explizit an.}
\end{bem}

\begin{thm}\label{\en{EN}satz65}
\transl{If $f=f(s)$ satisfies the Picard Fuchs differential equation }%
{}%
{Wenn $f=f(s)$ die Picard-Fuchs-Differentialgleichung}
$$f''(s)+\varrho_1 f'(s)+\varrho_0 f(s) = 0\qquad\text{\mitt}\quad \varrho_1=\frac{2s+1}{s(s+1)}\quad\text{\und}\quad \varrho_0 = \frac{4s+5}{16s(s+1)^2}$$
\transl{then $h=h(s):=(1+s)\cdot f(s)^2$ satisfies the following differential equation: }%
{}%
{erfüllt, dann erfüllt $h=h(s):=(1+s)\cdot f(s)^2$ die folgende Differentialgleichung:}
\begin{align}
h'''(s)+{\underbrace{\frac{3}{s}}_{\beta_2}}\cdot h''(s) + {\underbrace{\frac{4s^2+5s+4}{4s^2(s+1)^2}}_{\beta_1}}\cdot h'(s) + {\underbrace{\frac{3(s-1)}{8s^2(s+1)^3}}_{\beta_0}}\cdot h(s) = 0.\label{\en{EN}dglll}
\end{align}
\end{thm}
\begin{proof}
    \transl{Let $f(s)$ be a solution of the Picard Fuchs differential equation }%
    {}%
    {Sei $f(s)$ eine Lösung der Picard-Fuchs-Differentialgleichung}
\begin{align}
    f''(s)+\varrho_1 f'(s)+\varrho_0 f(s) = 0.\label{\en{EN}dglfpq}
\end{align}
\transl{For the square $u=f^2$ we have $u'=2ff'$ and $u''=2f'^2+2ff''$. Using the representation of $f''$ from (\ref{\en{EN}dglfpq}), it follows that: }%
{}%
{Für das Quadrat $u=f^2$ gilt $u'=2ff'$ und $u''=2f'^2+2ff''$. Mit der Darstellung von $f''$ aus (\ref{\en{EN}dglfpq}) folgt:}
\begin{align*}
    u''&=2f'^2+2ff''=2f'^2+2f(-\varrho_1f'-\varrho_0f)=2f'^2-2\varrho_1ff'-2\varrho_0f^2,\\
u'''&=4f'f''-2\varrho_1'ff'-2\varrho_1f'^2-2\varrho_1ff''-2\varrho_0'f^2-4\varrho_0ff'\\
    &=4f'(-\varrho_1f'-\varrho_0f)-2\varrho_1'ff'-2\varrho_1f'^2-2\varrho_1f(-\varrho_1f'-\varrho_0f)-2\varrho_0'f^2-4\varrho_0ff'\\
&=(-4\varrho_1-2\varrho_1)f'^2+(-4\varrho_0-2\varrho_1'+2\varrho_1^2-4\varrho_0)ff'+(2\varrho_1\varrho_0-2\varrho_0')f^2\\
&=(-6\varrho_1)f'^2+(2\varrho_1^2-8\varrho_0-2\varrho_1')ff'+(2\varrho_1\varrho_0-2\varrho_0')f^2.
\end{align*}
\transl{Thus we can express all derivatives of $u$ as linear combinations of $f'^2$, $ff'$ and $f^2$. First we eliminate $f'^2$ and compute }%
{}%
{Somit können wir alle Ableitungen von $u$ als Linearkombination in $f'^2$, $ff'$ und $f^2$ darstellen. Zunächst eliminieren wir $f'^2$ und berechnen}
\begin{align*}
    u'''+3\varrho_1u''&= 0 f'^2 +(2\varrho_1^2-8\varrho_0-2\varrho_1'-6\varrho_1^2)ff' + (2\varrho_1\varrho_0-2\varrho_0'-6\varrho_1\varrho_0)f^2\\
    &= (-4\varrho_1^2-8\varrho_0-2\varrho_1')ff' + (-2\varrho_0'-4\varrho_1\varrho_0)f^2.
\end{align*}
\transl{Here we use $u'=2ff'$ and $u=f^2$ and obtain }%
{}%
{Hier verwenden wir $u'=2ff'$ und $u=f^2$ und erhalten}
\begin{align}\label{\en{EN}dgl-u}
    u''' + \underbrace{3\varrho_1}_{=:\alpha_2} u'' + \underbrace{(2\varrho_1^2+4\varrho_0+\varrho_1')}_{=:\alpha_1} u' + \underbrace{(2\varrho_0'+4\varrho_1\varrho_0)}_{=:\alpha_0} u = 0.
\end{align}
\transl{With $\varrho_1=\frac{1+2s}{s(1+s)}=\frac{1}{s}+\frac{1}{1+s}$ it follows
$\varrho_1'=-\frac{1+2s+2s^2}{s^2(1+s)^2}$. Besides, }%
{}%
{Mit $\varrho_1=\frac{1+2s}{s(1+s)}=\frac{1}{s}+\frac{1}{1+s}$ folgt
$\varrho_1'=-\frac{1+2s+2s^2}{s^2(1+s)^2}$. Weiter ist} 
\transl{$\varrho_0'=-\frac{5+15s+8s^2}{16s^2(1+s)^3}$, so }%
 {}%
 {$\varrho_0'=-\frac{5+15s+8s^2}{16s^2(1+s)^3}$, also}
\begin{align*}
    \alpha_2 &= 3\varrho_1=\frac{3(1+2s)}{s(1+s)},\\
    \alpha_1 &= 2\varrho_1^2+4\varrho_0+\varrho_1'
    = \frac{2(1+2s)^2}{s^2(1+s)^2}+\frac{4s+5}{4s(s+1)^2}-\frac{1+2s+2s^2}{s^2(1+s)^2}\\
    &= \frac{8(1+4s+4s^2)+s(4s+5)-4(1+2s+2s^2)}{4s^2(1+s)^2}
    =\frac{4+29s+28s^2}{4s^2(1+s)^2},\\
    \alpha_0 &= 2\varrho_0'+4\varrho_1\varrho_0
    = \frac{-2(5+15s+8s^2)}{16s^2(1+s)^3}+\frac{4(1+2s)}{s(1+s)}\frac{(5+4s)}{16s(s+1)^2}\\
    &
    =\frac{10+26s+16s^2}{16s^2(1+s)^3}
    =\frac{2(1+s)(5+8s)}{16s^2(1+s)^3}
    =\frac{5+8s}{8s^2(1+s)^2}.
\end{align*}
\transl{With $h(s)=(1+s) u(s)$ and the abbreviation $r=\frac{1}{1+s}$ (so $r'=-r^2$), we get $u=rh$ and }%
{}%
{Mit $h(s)=(1+s) u(s)$ und der Abkürzung $r=\frac{1}{1+s}$ (also $r'=-r^2$) folgt $u=rh$ und}
\begin{align*}
    u'=rh'-r^2h,\quad
    u''=rh''-2r^2h'+2r^3h,\quad
    u'''=rh'''-3r^2h''+6r^3h'-6r^4h.
\end{align*}
\transl{Inserting this into (\ref{\en{EN}dgl-u}) yields: }%
{}%
{Einsetzen in (\ref{\en{EN}dgl-u}) liefert:}
\begin{align*}
    \left(rh'''-3r^2h''+6r^3h'-6r^4h\right)  + \alpha_2\cdot\left(rh''-2r^2h'+2r^3h\right) &\\
   {~} + {\alpha_1\cdot\left(rh'-r^2h\right) + \alpha_0\cdot\left(rh\right)}& =0\\
   \Longrightarrow\quad rh'''+(\alpha_2r-3r^2)h''+(6r^3-2\alpha_2r^2+\alpha_1r)h'&\\
   {~} +(-6r^4+2r^3\alpha_2-r^2\alpha_1+\alpha_0r)h&=0
\end{align*}
\transl{Dividing by $r$ gives }%
{}%
{Eine Division durch $r$ liefert hier}
\begin{align*}
    h'''+{\underbrace{(\alpha_2-3r)}_{=:\beta_2}}h''
    +{\underbrace{(6r^2-2\alpha_2r+\alpha_1)}_{=:\beta_1}}h' 
    +{\underbrace{(-6r^3+2r^2\alpha_2-r\alpha_1+\alpha_0)}_{=:\beta_0}}h&=0
\end{align*}
\transl{With $r=\frac{1}{1+s}$ and the terms for $\alpha_{0;1;2}$ it follows that }%
{}%
{Mit $r=\frac{1}{1+s}$ und den Termen für $\alpha_{0;1;2}$ folgt}
\begin{align*}
    \beta_2 &= \alpha_2-3r = \frac{3(1+2s)}{s(1+s)}-\frac{3}{1+s} 
    = \frac{3+6s-3s}{s(1+s)}= \frac{3(1+s)}{s(1+s)} = \frac{3}{s},\\
    \beta_1 &= 6r^2-2\alpha_2r+\alpha_1 = \alpha_1-2r\beta_2 = \frac{4+29s+28s^2}{4s^2(1+s)^2}-\frac{6}{s(1+s)}\\
    &= \frac{4+29s+28s^2-24s(1+s)}{4s^2(1+s)^2}=\frac{4+5s+4s^2}{4s^2(1+s)^2},\\
    \beta_0 &= -6r^3+2r^2\alpha_2-r\alpha_1+\alpha_0 = \alpha_0-r\beta_1
    =\frac{5+8s}{8s^2(1+s)^2}-\frac{4+5s+4s^2}{4s^2(1+s)^3}\\
    &= \frac{(5+8s)(1+s)-2(4+5s+4s^2)}{8s^2(1+s)^3}
    = \frac{3s-3}{8s^2(1+s)^3}= \frac{3(s-1)}{8s^2(1+s)^3}.
\end{align*}
\transl{From the values of $\beta_{0;1;2}$ we see that $h$ satisfies the differential equation (\ref{\en{EN}dglll}). }%
{}%
{An den Werten von $\beta_{0;1;2}$ erkennen wir, dass $h$ die Differentialgleichung (\ref{\en{EN}dglll}) erfüllt.}
\end{proof}
\begin{thm}\label{\en{EN}satz66}
\transl{With $F(w)={_3F_2}\lk\frac14,\frac34,\frac12;1,1;w\rk$ and
$w=\frac{4s}{(1+s)^2}$ from Def.~\ref{\en{EN}defiFW}, the function
$H(s)=F(w(s))$ also satisfies the differential equation
(\ref{\en{EN}dglll}).}%
{}%
{Mit $F(w)={_3F_2}\lk\frac14,\frac34,\frac12;1,1;w\rk$ und $w=\frac{4s}{(1+s)^2}$ aus Def.~\ref{\en{EN}defiFW} erfüllt
$H(s)=F(w(s))$ ebenfalls die Differentialgleichung (\ref{\en{EN}dglll}).}
\end{thm}
\begin{proof}
\transl{First, $F(w)$ satisfies the hypergeometric differential equation \cite[Prop.~6.6]{\en{EN}Milla}: }%
{}%
{Zunächst erfüllt $F(w)$ die hypergeometrische Differentialgleichung \cite[Satz~6.6]{\en{EN}Milla}:}
\begin{align}\label{\en{EN}hypo}
\underbrace{w^2(w-1)}_{=:\gamma_3}F'''+\underbrace{\left(\tfrac 9 2 w^2-3w\right)}_{=:\gamma_2}F''+\underbrace{\left(\tfrac{51}{16} w - 1\right)}_{=:\gamma_1}F'+\underbrace{\tfrac{3}{32}}_{=:\gamma_0}F=0.
\end{align}
\transl{With $w=\frac{4s}{(1+s)^2}$ it follows that }%
{}%
{Mit $w=\frac{4s}{(1+s)^2}$ folgt}
\begin{align*}
    \gamma_3&=w^2(w-1)=\frac{16s^2}{(1+s)^4}\cdot\frac{4s-(1+s)^2}{(1+s)^2}=\frac{-16s^2(1-s)^2}{(1+s)^6},\\
    \gamma_2&=\tfrac 9 2 w^2-3w = \frac{72s^2}{(1+s)^4}-\frac{12s}{(1+s)^2}=\frac{72s^2-12s(1+s)^2}{(1+s)^4}=\frac{-12s(1-4s+s^2)}{(1+s)^4},\\
    \gamma_1&= \tfrac{51}{16} w - 1 =\frac{51s}{4(1+s)^2}-1=\frac{51s-4(1+s)^2}{4(1+s)^2}=\frac{-4+43s-4s^2}{4(1+s)^2}.
\end{align*}
\transl{From $H=F\circ w$, the chain and product rules give $H'=F'w'$, $H''=F''w'^2+F'w''$ and $H'''=F'''w'^3+3F''w'w''+F'w'''$, so }%
{}%
{Aus $H=F\circ w$ folgt mit Ketten- und Produktregel $H'=F'w'$ und $H''=F''w'^2+F'w''$ und $H'''=F'''w'^3+3F''w'w''+F'w'''$, also}
\begin{align*}    
    F''w'^3 &= H''w'-F'w'w''=H''w'-H'w'',\\
    F'''w'^3 &= H'''-3F''w'w''-F'w'''=H'''-3(H''w'-H'w'')\frac{w''}{w'^2}-H'\frac{w'''}{w'}.
\end{align*}
\transl{From $w=\frac{4s}{(1+s)^2}$, the quotient rule gives $w'=\frac{4(1+s)^2-8s(1+s)}{(1+s)^4}=\frac{4-4s}{(1+s)^3}=\frac{4(1-s)}{(1+s)^3}$. Hence, by Prop.~\ref{\en{EN}satz1234}, $w'\neq 0$, and we may multiply (\ref{\en{EN}hypo}) by $w'^3$. This yields }%
{}%
{Aus $w=\frac{4s}{(1+s)^2}$ folgt mit der Quotientenregel $w'=\frac{4(1+s)^2-8s(1+s)}{(1+s)^4}=\frac{4-4s}{(1+s)^3}=\frac{4(1-s)}{(1+s)^3}$. Nach Satz \ref{\en{EN}satz1234} ist also $w'\neq 0$ und wir dürfen (\ref{\en{EN}hypo}) mit $w'^3$ multiplizieren. Das liefert}
\begin{align*}
    \gamma_3{\overbrace{\left(H'''-3(H''w'-H'w'')\frac{w''}{w'^2}-H'\frac{w'''}{w'}\right)}^{F'''w'^3}}+\gamma_2{\overbrace{\left(H''w'-H'w''\right)}^{F''w'^3}}&\\
    {}+\gamma_1{\underbrace{\left(H'w'^2\right)}_{F'w'^3}}+\gamma_0{\underbrace{\left(Hw'^3\right)}_{Fw'^3}}&=0.
\end{align*}
\transl{Here we divide by $\gamma_3\neq0$ and sort by derivatives of $H$: }%
{}%
{Hier dividieren wir durch $\gamma_3\neq0$ und sortieren nach Ableitungen von $H$:}
\begin{align*}
    H''' + \Bigl(\underbrace{\frac{\gamma_2 w'}{\gamma_3}-\frac{3w''}{w'}}_{=:\delta_2}\Bigr)H''
    + \Bigl(\underbrace{\frac{3w''^2}{w'^2}-\frac{w'''}{w'}-\frac{\gamma_2w''}{\gamma_3}+\frac{\gamma_1w'^2}{\gamma_3}}_{=:\delta_1}\Bigr)H'
    + \underbrace{\frac{\gamma_0w'^3}{\gamma_3}}_{=:\delta_0}H = 0
\end{align*}
\transl{It remains to show that the $\delta_k$ agree with the $\beta_k$ in (\ref{\en{EN}dglll}). First, }%
{}%
{Es verbleibt zu zeigen, dass die $\delta_k$ den $\beta_k$ aus (\ref{\en{EN}dglll}) entsprechen. Zunächst ist}
\begin{align*}
    \frac{\gamma_2}{\gamma_3} &= \frac{-12s(1-4s+s^2)}{(1+s)^4}\cdot\frac{(1+s)^6}{-16s^2(1-s)^2}=\frac{3(1-4s+s^2)(1+s)^2}{4s(1-s)^2},\\
    \frac{\gamma_1}{\gamma_3} &= \frac{-4+43s-4s^2}{4(1+s)^2}\cdot\frac{(1+s)^6}{-16s^2(1-s)^2}=\frac{(4-43s+4s^2)(1+s)^4}{64s^2(1-s)^2}.
\end{align*}
\transl{With $w'=\frac{4(1-s)}{(1+s)^3}$ and $w''=\frac{-4(1+s)^3-12(1-s)(1+s)^2}{(1+s)^6}=\frac{-4(1+s)-12(1-s)}{(1+s)^4}=\frac{-16+8s}{(1+s)^4}$ it follows that }%
{}%
{Mit $w'=\frac{4(1-s)}{(1+s)^3}$ und $w''=\frac{-4(1+s)^3-12(1-s)(1+s)^2}{(1+s)^6}=\frac{-4(1+s)-12(1-s)}{(1+s)^4}=\frac{-16+8s}{(1+s)^4}$ folgt}
\begin{align*}
\frac{w''}{w'} &= \frac{-16+8s}{(1+s)^4}\frac{(1+s)^3}{4(1-s)}=\frac{-4+2s}{(1+s)(1-s)},\\
    \delta_0 &= \frac{\gamma_0}{\gamma_3}w'^3
    = \frac{3}{32}\cdot\frac{(1+s)^6}{-16s^2(1-s)^2}\cdot \frac{4^3(1-s)^3}{(1+s)^9}
    = \frac{3(s-1)}{8s^2(1+s)^3}=\beta_0,\\
    \delta_2 &= \frac{\gamma_2 }{\gamma_3}w'-\frac{3w''}{w'} 
              =\frac{3(1-4s+s^2)(1+s)^2}{4s(1-s)^2}\cdot\frac{4(1-s)}{(1+s)^3}-\frac{3sw''}{sw'}\\
            &= \frac{3(1-4s+s^2)-3s(-4+2s)}{s(1-s)(1+s)}
            =\frac{3-3s^2}{s(1-s)(1+s)}
            =\frac{3}{s}=\beta_2.
\end{align*}
\transl{To compute $\delta_1$, we factor out $\frac{w''}{w'}$: }%
{}%
{Um $\delta_1$ zu berechnen, klammern wir $\frac{w''}{w'}$ aus:}
\begin{align*}
    \delta_1 
    &= \frac{3w''^2}{w'^2}-\frac{w'''}{w'}-\frac{\gamma_2}{\gamma_3}w''+\frac{\gamma_1}{\gamma_3}w'^2
    = \frac{w''}{w'}\underbrace{\left(\frac{3w''}{w'}-\frac{\gamma_2}{\gamma_3}w'\right)}_{=-\delta_2}
    -\frac{w'''}{w'}+\frac{\gamma_1}{\gamma_3}w'^2.
\end{align*}
\transl{With $\delta_2=\frac{3}{s}$ it thus follows that $\delta_1 = \frac{-3}{s}\frac{w''}{w'}-\frac{w'''}{w'}+\frac{\gamma_1}{\gamma_3}w'^2$. With $w'''=\frac{24(3-s)}{(1+s)^5}$ we obtain }%
{}%
{Mit $\delta_2=\frac{3}{s}$ folgt also $\delta_1 = \frac{-3}{s}\frac{w''}{w'}-\frac{w'''}{w'}+\frac{\gamma_1}{\gamma_3}w'^2$. Mit $w'''=\frac{24(3-s)}{(1+s)^5}$ folgt}
\begin{align*}
    \frac{-3}{s}\frac{w''}{w'}-\frac{w'''}{w'} &= \frac{-3}{s}\frac{(-4+2s)}{(1+s)(1-s)}
    -\frac{24(3-s)}{(1+s)^5}\frac{(1+s)^3}{4(1-s)}\\
    &= \frac{3(4-2s)(1+s)-6s(3-s)}{s(1+s)^2(1-s)}
    =\frac{12(1-s)}{s(1+s)^2(1-s)}
    =\frac{12}{s(1+s)^2}\\
    \text{\und}\quad\frac{\gamma_1}{\gamma_3}w'^2 &=\frac{(4-43s+4s^2)(1+s)^4}{64s^2(1-s)^2}\frac{4^2(1-s)^2}{(1+s)^6} = \frac{4-43s+4s^2}{4s^2(1+s)^2},\\
    \text{\en{thus}\de{also}}\quad\delta_1 
       &= \frac{12}{s(1+s)^2} + \frac{4-43s+4s^2}{4s^2(1+s)^2} 
       =\frac{4+5s+4s^2}{4s^2(1+s)^2}=\beta_1.
\end{align*}
\transl{Since $H'''+\delta_2 H'' + \delta_1 H' + \delta_0 H = 0$ and $\delta_k=\beta_k$, the function $H$ therefore satisfies (\ref{\en{EN}dglll}). }%
{}%
{Die Funktion $H$ erfüllt wegen $H'''+\delta_2 H'' + \delta_1 H' + \delta_0 H = 0$ und $\delta_k=\beta_k$ also (\ref{\en{EN}dglll}).}
\end{proof}

\begin{thm}[\en{Uniqueness}\de{Eindeutigkeit}]\label{\en{EN}satzeindeutig}
\transl{Let $h(s)=\sum_{n=0}^\infty c_n s^{n}$ be a series, convergent for small $|s|$, which solves the differential equation (\ref{\en{EN}dglll}).
Then: if $c_0=0$, all $c_n$ vanish, i.e.\ $h\equiv 0$. }%
{}%
{Sei $h(s)=\sum_{n=0}^\infty c_n s^{n}$ eine für kleine $|s|$ konvergente Reihe, die die Differentialgleichung (\ref{\en{EN}dglll}) löst.
Dann gilt: Wenn $c_0=0$ ist, sind alle $c_n=0$, d.h. $h\equiv 0$.}
\end{thm}
\begin{proof}
    \transl{We multiply (\ref{\en{EN}dglll}) by $s^3$ and write }%
    {}%
    {Wir multiplizieren (\ref{\en{EN}dglll}) mit $s^3$ und schreiben}
    $$s^3h'''+3s^2 h'' + s\,a(s)\,h' + s\,b(s)\,h = 0$$
    \transl{with }%
    {}%
    {mit}
    $$a(s):=\frac{4s^2+5s+4}{4(s+1)^2}=\sum_{k=0}^\infty a_k s^k\qquad\text{\und}\qquad b(s):=\frac{3(s-1)}{8(s+1)^3}=\sum_{k=0}^\infty b_k s^k,$$
    \transl{so $a_0=1$ and $b_0=-\frac{3}{8}$. }%
    {}%
    {also $a_0=1$ und $b_0=-\frac{3}{8}$.}
    \transl{Then we insert $h=\sum c_n s^n$, that is, }%
    {}%
    {Dann setzen wir $h=\sum c_n s^n$ ein, also}
    \begin{align*}
        s^3h'''&= \sum n(n-1)(n-2)c_n s^n,&
        3s^2h'' &= \sum 3n(n-1) c_n s^n,\\
        s\,a\,h' &= \sum_{k,n} a_k n c_n s^{n+k},&
        s\,b\,h &=  \sum_{k,n} b_k c_n s^{n+k+1}.
    \end{align*}
    \transl{The coefficient of $s^m$ must vanish. Since }%
    {}%
    {Der Koeffizient von $s^m$ muss verschwinden. Wegen}
    $$m(m-1)(m-2)+3m(m-1)+a_0 m = m[(m-1)(m+1)+1]=m^3$$
    \transl{we obtain for $m\geq 1$ the recursion }%
    {}%
    {erhalten wir für $m\geq 1$ die Rekursion}
    \begin{align*}
        m^3 c_m &= -\sum_{k=1}^{m-1} a_k (m-k)c_{m-k} - \sum_{k=0}^{m-1}b_kc_{m-1-k}.
    \end{align*}
    \transl{Here we have used that the term for $k=m$ in the first sum vanishes.
By induction, $c_0=0$ implies that all $c_n=0$. Hence $h(s)\equiv 0$. }%
    {}%
    {Dabei haben wir genutzt, dass der Term für $k=m$ in der ersten Summe verschwindet.
    Per vollständiger Induktion folgt aus $c_0=0$ dass alle $c_n=0$ sind. Also gilt $h(s)\equiv 0$.}
\end{proof}

\begin{theo}\label{\en{EN}theodirekt}
    \transl{For all $\tau$ with $\im(\tau)>1$ and $s=s(\tau)$, the basic period $\widehat{\omega_1}$ satisfies }%
    {}%
    {Für alle $\tau$ mit $\im(\tau)>1$ und $s=s(\tau)$ gilt für die Basisperiode $\widehat{\omega_1}$}
    $$(1+s)\cdot\widehat{\omega_1}(s)^2 = \frac{2\pi^2}{9}\cdot{_3F_2}\lk\frac14,\frac34,\frac12;1,1;\frac{4s}{(1+s)^2}\rk.$$
    \transl{This is equivalent to the following representation of the normalized Eisenstein series $E_k$: }%
    {}%
    {Dazu äquivalent ist die folgende Darstellung der normierten Eisensteinreihen $E_k$:}
    $$\frac{E_6(\tau)}{E_4(\tau)} = \frac{1-8s}{1+4s}\cdot {_3F_2}\lk\frac14,\frac34,\frac12;1,1;\frac{4s}{(1+s)^2}\rk.$$
\end{theo}
\begin{proof}
\transl{We denote the left-hand side and the right-hand side (without the prefactor) by }%
{}%
{Wir bezeichnen die linke und rechte Seite (ohne Vorfaktor) mit}
$$L(s):=(1+s)\cdot\widehat{\omega_1}(s)^2,\qquad R(s)=F(w(s)).$$
\transl{For $\widehat{\omega_1}(s)$, the Picard Fuchs differential equation from Thm.~\ref{\en{EN}theopicfu} holds locally. Hence, by Prop.~\ref{\en{EN}satz65}, $L(s)=(1+s)\widehat{\omega_1}(s)^2$ is a local solution of (\ref{\en{EN}dglll}).
By Prop.~\ref{\en{EN}satz66}, $R(s)$ is also a local solution of (\ref{\en{EN}dglll}).
By the linearity of (\ref{\en{EN}dglll}), it follows that }%
{}%
{Für $\widehat{\omega_1}(s)$ gilt lokal die Picard-Fuchs-Differentialgleichung aus Thm.~\ref{\en{EN}theopicfu}. Nach Satz~\ref{\en{EN}satz65} ist daher $L(s)=(1+s)\widehat{\omega_1}(s)^2$ eine lokale Lösung von (\ref{\en{EN}dglll}).
Nach Satz \ref{\en{EN}satz66} ist $R(s)$ ebenfalls eine lokale Lösung von (\ref{\en{EN}dglll}).
Aus der Linearität von (\ref{\en{EN}dglll}) folgt, dass auch}
$$H(s):=L(s)-\tfrac{2\pi^2}{9}\cdot R(s)$$
\transl{is also a solution. Now we examine the behaviour as $s\rightarrow 0$:
Here $w(s)\rightarrow 0$ and hence $R(s)=F(w(s))\rightarrow F(0)=1$.
From Prop.~\ref{\en{EN}satz63} it follows that }%
{}%
{eine Lösung ist. Nun untersuchen wir das Verhalten für $s\rightarrow 0$:
Hier gilt $w(s)\rightarrow 0$ und somit $R(s)=F(w(s))\rightarrow F(0)=1$.
Aus Satz~\ref{\en{EN}satz63} folgt}
$$L(s)=(1+s)\cdot\widehat{\omega_1}(s)^2=(s+1)\cdot\mu=\frac{1+4s}{1-8s}\cdot\frac{2\pi^2}{9}\cdot\frac{E_6(\tau)}{E_4(\tau)}.$$
\transl{From $s\rightarrow 0$ we get $q\rightarrow 0$ and hence $E_k\rightarrow 1$, so $L(s)\rightarrow\frac{2\pi^2}{9}$. With $R(s)\rightarrow 1$ it follows that }%
{}%
{Aus $s\rightarrow 0$ folgt $q\rightarrow 0$ und somit $E_k\rightarrow 1$, also $L(s)\rightarrow\frac{2\pi^2}{9}$. Mit $R(s)\rightarrow 1$ folgt}
$$H(s)\rightarrow 0 \qquad\text{\en{for}\de{für}}\qquad s\rightarrow 0.$$
\transl{Now we show uniqueness near $s=0$: since $s=64q+O(q^2)$ (Prop.~\ref{\en{EN}prods}), $q$ can be written near $0$ as a power series in $s$. So $H$ is holomorphic in a neighbourhood of $s=0$, i.e.\ $H(s)=\sum_{n=0}^\infty c_n s^n$ with $c_0=0$. The uniqueness theorem~\ref{\en{EN}satzeindeutig} gives $H\equiv 0$ for small $|s|$, that is, }%
{}%
{Jetzt zeigen wir die Eindeutigkeit nahe $s=0$: Wegen $s=64q+O(q^2)$ (Satz~\ref{\en{EN}prods}) lässt sich $q$ nahe $0$ als Potenzreihe in $s$ schreiben. $H$ ist also in einer Umgebung von $s=0$ holomorph, d.h. $H(s)=\sum_{n=0}^\infty c_n s^n$ mit $c_0=0$. Aus dem Eindeutigkeitssatz~\ref{\en{EN}satzeindeutig} folgt $H\equiv 0$ für kleine $|s|$, also} $$L(s)=\tfrac{2\pi^2}{9}\cdot R(s)\qquad\text{\en{for small}\de{für kleine} }|s|.$$
\transl{As functions of $\tau$, $L$ and $R$ are holomorphic on $\mathcal U=\{\im(\tau)>1\}$, and $\mathcal U$ is connected. Both agree for sufficiently large $\im(\tau)$ (that is, for small $|s|$). By the identity theorem, $H\equiv 0$ therefore holds on all of $\mathcal U$. }%
{}%
{Als Funktionen von $\tau$ sind $L$ und $R$ auf $\mathcal U=\{\im(\tau)>1\}$ holomorph, und $\mathcal U$ ist zusammenhängend. Beide stimmen für hinreichend große $\im(\tau)$ (also für kleine $|s|$) überein. Nach dem Identitätssatz gilt also $H\equiv 0$ auf ganz $\mathcal U$.}
\transl{Hence for all $\tau$ with $\im(\tau)>1$: }%
{}%
{Somit gilt für alle $\tau$ mit $\im(\tau)>1$:}\belowdisplayskip=-12pt
\begin{align*}
  \frac{1+4s}{1-8s}\cdot\frac{2\pi^2}{9}\cdot\frac{E_6(\tau)}{E_4(\tau)}
  =(s+1)\cdot\widehat{\omega_1}(s)^2 = L(s)
  =\frac{2\pi^2}{9}\cdot R(s)
  &= \frac{2\pi^2}{9}\cdot F(w(s)).
\end{align*}
\end{proof}

\section{\en{Proof of the Main Theorem}\de{Beweis des Hauptsatzes}}\label{\en{EN}kapHauptsatz}
\renewcommand{\leftmark}{\en{Proof of the Main Theorem}\de{Beweis des Hauptsatzes}}
\transl{We now prove the main theorem for $\im(\tau)>1$. First, we write $F(w)$
explicitly as a power series. Then we use the quasi-period
$\widehat{\eta_1}$ to express $E_2$ in terms of $F(w)$ and $F'(w)$.
Combining this with the representation of $E_6/E_4$ from
Thm.~\ref{\en{EN}theodirekt} finally yields the desired series for $1/\pi$.}{}%
{In diesem Kapitel beweisen wir das Haupttheorem für $\im(\tau)>1$. Zuerst schreiben wir $F(w)$ als explizite Potenzreihe. Dann nutzen wir die Quasiperiode $\widehat{\eta_1}$, um $E_2$ durch $F(w)$ und $F'(w)$ auszudrücken. Zusammen mit Thm.~\ref{\en{EN}theodirekt} erhalten wir dann die Reihe für $1/\pi$.}

\begin{lem}\label{\en{EN}lemfaku}
    \transl{For all $w$ with $|w|<1$ we have: }%
    {}%
    {Für alle $w$ mit $|w|<1$ gilt:}
    $$F(w):={_3F_2}\lk\tfrac14,\tfrac34,\tfrac12;1,1;w\rk=\sum_{n=0}^\infty \frac{(4n)!}{(n!)^4}\frac{w^n}{4^{4n}}$$
\end{lem}
\begin{proof}
    \transl{The definition of the Pochhammer symbols gives }%
    {}%
    {Aus der Definition der Pochhammer-Symbole folgt }
    \begin{align*}
        \left(\tfrac{j}{4}\right)_n &= \prod_{k=1}^n\left(\tfrac{j}{4}+k-1\right)=4^{-n}\prod_{k=1}^n\left(4k+j-4\right)\\
        \Longrightarrow\quad\left(\tfrac{1}{4}\right)_n \left(\tfrac{2}{4}\right)_n \left(\tfrac{3}{4}\right)_n \left(\tfrac{4}{4}\right)_n &= 4^{-4n}\prod_{k=1}^n(4k-3)(4k-2)(4k-1)(4k)=\frac{(4n)!}{4^{4n}}
    \end{align*}
    \transl{With the definition of the hypergeometric series ${_3F_2}$ and $\left(\tfrac{4}{4}\right)_n=(1)_n=n!$ it follows that }%
    {}%
    {Mit der Definition der hypergeometrischen Reihe ${_3F_2}$ und $\left(\tfrac{4}{4}\right)_n=(1)_n=n!$ folgt}\belowdisplayskip=-12pt
    \begin{align*}
        F(w)=\sum_{n=0}^\infty\frac{\left(\tfrac{1}{4}\right)_n \left(\tfrac{1}{2}\right)_n \left(\tfrac{3}{4}\right)_n}{(1)_n (1)_n}\frac{w^n}{n!}
        &=\sum_{n=0}^\infty \frac{\,\frac{(4n)!}{n!\,4^{4n}}\,}{(n!)^2}\frac{w^n}{n!}
        =\sum_{n=0}^\infty \frac{(4n)!}{(n!)^4}\frac{w^n}{4^{4n}}.
    \end{align*}
\end{proof}

\begin{theo}\label{\en{EN}theoometa}\transl{With $F(w)={_3F_2}\lk\tfrac14,\tfrac34,\tfrac12;1,1;w\rk$ and $w=\frac{4s}{(1+s)^2}$, we have for $\im(\tau)>1$: }%
{}%
{Mit $F(w)={_3F_2}\lk\tfrac14,\tfrac34,\tfrac12;1,1;w\rk$ und $w=\frac{4s}{(1+s)^2}$ gilt für $\im(\tau)>1$:}
    \begin{align*}
    E_2(\tau)=\frac{1-2s}{s+1}F(w)+\frac{6(1-s)}{s+1}wF'(w).
\end{align*}
\end{theo}
\begin{proof}
\transl{In Lemma \ref{\en{EN}lemquasi} we proved: }%
{}%
{In Lemma \ref{\en{EN}lemquasi} haben wir bewiesen:}
$$\widehat{\eta_1}=18s(s+1)\frac{\mathrm{d}\widehat{\omega_1}}{\mathrm{d}s}+\tfrac32(1+4s)\widehat{\omega_1}.$$
\transl{Multiplying this equation by $\widehat{\omega_1}$ gives }%
{}%
{Wenn wir diese Gleichung mit $\widehat{\omega_1}$ multiplizieren folgt}
$$\widehat{\omega_1}\widehat{\eta_1} 
= 9s(s+1)\frac{\mathrm{d}}{\mathrm{d}s}\lk\widehat{\omega_1}^2\rk+\tfrac32(1+4s)\widehat{\omega_1}^2.$$
\transl{In Thm.~\ref{\en{EN}theodirekt} we proved that }%
{}%
{In Thm.~\ref{\en{EN}theodirekt} haben wir bewiesen, dass}
$$\widehat{\omega_1}(s)^2 = \frac{2\pi^2}{9}\cdot\frac{1}{1+s}\cdot R(s)$$
\transl{holds, where $R(s)={_3F_2}\lk\frac14,\frac34,\frac12;1,1;w(s)\rk$ with $w(s)=\frac{4s}{(1+s)^2}$.
It follows that }%
{}%
{gilt, wobei $R(s)={_3F_2}\lk\frac14,\frac34,\frac12;1,1;w(s)\rk$ mit $w(s)=\frac{4s}{(1+s)^2}$ ist.
Es folgt}
\begin{align*}
    \widehat{\omega_1}\widehat{\eta_1} 
&= 2\pi^2s(s+1)\frac{\mathrm{d}}{\mathrm{d}s}\lk\frac{R(s)}{s+1}\rk+\frac{\tfrac32(1+4s)}{s+1}\frac{2\pi^2}{9}R(s)\\
&= 2\pi^2s(s+1)\left(\frac{R'(s)}{s+1}-\frac{R(s)}{(s+1)^2}\right)+\frac{1+4s}{s+1}\frac{\pi^2}{3}R(s)\\
&= 2\pi^2 s R'(s)+\pi^2\left(\frac{-2s}{s+1}+\frac{1+4s}{3(s+1)}\right)R(s)\\
&= 2\pi^2 s R'(s)+\frac{\pi^2}{3}\frac{1-2s}{s+1}R(s).
\end{align*}
\transl{Now we translate this into $R(s)=F(w(s))$. Then $R'(s)=F'(w)w'(s)$.
From $w(s)=\frac{4s}{(s+1)^2}$ it follows that $w'(s)=\frac{4(s+1)^2-8s(s+1)}{(s+1)^4}=\frac{4(s+1)-8s}{(s+1)^3}=\frac{4(1-s)}{(s+1)^3}$, and hence }%
{}%
{Das übersetzen wir nun in $R(s)=F(w(s))$. Dann gilt $R'(s)=F'(w)w'(s)$.
Aus $w(s)=\frac{4s}{(s+1)^2}$ folgt $w'(s)=\frac{4(s+1)^2-8s(s+1)}{(s+1)^4}=\frac{4(s+1)-8s}{(s+1)^3}=\frac{4(1-s)}{(s+1)^3}$ und somit}
\begin{align*}
    \widehat{\omega_1}\widehat{\eta_1} 
&= 2\pi^2 s\, w'(s)F'(w)+\frac{\pi^2}{3}\frac{1-2s}{s+1}F(w)\\
&=\frac{8\pi^2s(1-s)}{(s+1)^3}F'(w) +\frac{\pi^2}{3}\frac{1-2s}{s+1}F(w)\\
&=\frac{\pi^2}{3}\cdot\left(\frac{1-2s}{s+1}F(w)+\frac{6(1-s)}{s+1}wF'(w)\right).
\end{align*}
\transl{From $\widehat L = \widehat{\omega_1}\cdot L_\tau$ (Prop.~\ref{\en{EN}satz63}) it follows with \cite[Prop.~3.8]{\en{EN}Milla} that $\widehat{\eta_1}=\eta_1(\widehat{L})=\widehat{\omega_1}^{-1}\eta_1(L_\tau)$. With $\eta_1(L_\tau)=\frac{\pi^2}{3}E_2(\tau)$ from \cite[Thm.~4.5]{\en{EN}Milla} we get }%
{}%
{Aus $\widehat L = \widehat{\omega_1}\cdot L_\tau$ (Satz \ref{\en{EN}satz63}) folgt mit \cite[Satz~3.8]{\en{EN}Milla}: $\widehat{\eta_1}=\eta_1(\widehat{L})=\widehat{\omega_1}^{-1}\eta_1(L_\tau)$. Mit $\eta_1(L_\tau)=\frac{\pi^2}{3}E_2(\tau)$ aus \cite[Thm.~4.5]{\en{EN}Milla} folgt}
$$\widehat{\omega_1}\widehat{\eta_1} =\eta_1(L_\tau)=\frac{\pi^2}{3}E_2(\tau)$$
\transl{and hence the claimed statement. }%
{}%
{und somit die behauptete Aussage.}
\end{proof}

\begin{theo}\label{\en{EN}theowfstr}\transl{With $s:=\frac{64\Delta(2\tau)}{\Delta(\tau)}$ and }%
{}%
{Mit $s:=\frac{64\Delta(2\tau)}{\Delta(\tau)}$ und}
    \transl{$s_2(\tau):=\frac{E_4(\tau)}{E_6(\tau)}\cdot\left(E_2(\tau)-\frac{3}{\pi \im(\tau)}\right)$ and }%
    {}%
    {$s_2(\tau):=\frac{E_4(\tau)}{E_6(\tau)}\cdot\left(E_2(\tau)-\frac{3}{\pi \im(\tau)}\right)$ und }
    \begin{align*}
        \lambda &:= \frac{1-2s}{6(1-s)}-\frac{(1+s)(1-8s)}{6(1+4s)(1-s)}\cdot s_2(\tau)
    \end{align*}
    \transl{and $F(w):={_3F_2}\lk\tfrac14,\tfrac34,\tfrac12;1,1;w\rk$ and $w:=\frac{4s}{(1+s)^2}$, we have for $\im(\tau)>1$: }%
    {}%
    {und $F(w):={_3F_2}\lk\tfrac14,\tfrac34,\tfrac12;1,1;w\rk$ und $w:=\frac{4s}{(1+s)^2}$ gilt für $\im(\tau)>1$:}
    \begin{align*}
         \sum_{n=0}^\infty \frac{(4n)!}{(n!)^4}\frac{(n+\lambda)\cdot w^n}{4^{4n}} &= wF'(w)+\lambda F(w) 
         =\frac {1} {2\pi\im(\tau)\sqrt{1-w}}.
    \end{align*}
    \transl{Here $\sqrt{\phantom{J}}$ denotes the principal branch of the root. }%
    {}%
    {Dabei bezeichnet $\sqrt{\phantom{J}}$ den Hauptzweig der Wurzel.}
\end{theo}
\begin{proof}
   \transl{The definition of $s_2$ gives $\frac{E_6(\tau)}{E_4(\tau)}\cdot s_2(\tau) = E_2(\tau)-\frac{3}{\pi \im(\tau)}$, and hence: }%
   {}%
   {Aus der Definition von $s_2$ folgt $\frac{E_6(\tau)}{E_4(\tau)}\cdot s_2(\tau) = E_2(\tau)-\frac{3}{\pi \im(\tau)}$ und somit:}
   $$E_2(\tau)-\frac{E_6(\tau)}{E_4(\tau)}\cdot s_2(\tau)=\frac{3}{\pi \im(\tau)}.$$
    \transl{Here we insert $E_2(\tau)$ from Thm.~\ref{\en{EN}theoometa} and ${E_6(\tau)}/{E_4(\tau)}$ from Thm.~\ref{\en{EN}theodirekt} and obtain: }%
    {}%
    {Hier setzen wir $E_2(\tau)$ aus Thm.~\ref{\en{EN}theoometa} und ${E_6(\tau)}/{E_4(\tau)}$ aus Thm.~\ref{\en{EN}theodirekt} ein und erhalten:}
    \begin{align*}
        \frac{1-2s}{1+s}F(w)+\frac{6(1-s)}{1+s}wF'(w)
        -\frac{1-8s}{1+4s}F(w)s_2(\tau) &= \frac {3} {\pi\im(\tau)}.
    \end{align*}
    \transl{After multiplying by $\frac{1+s}{6(1-s)}$, this simplifies to }%
    {}%
    {Nach Multiplikation mit $\frac{1+s}{6(1-s)}$ vereinfacht sich das zu}
    \begin{align*}
        \frac{1-2s}{6(1-s)}F(w)+wF'(w)
        - \frac{(1-8s)(1+s)}{6(1+4s)(1-s)}F(w)s_2(\tau) &= \frac {1} {2\pi\im(\tau)}\frac{1+s}{1-s}.
    \end{align*}
    \transl{Here we recognize the prefactor of $F(w)$ from Thm.~\ref{\en{EN}theowfstr} }%
    {}%
    {Hier erkennen wir den Vorfaktor von $F(w)$ aus Thm.~\ref{\en{EN}theowfstr}}
    \begin{align*}
        \lambda &= \frac{1-2s}{6(1-s)}-\frac{(1+s)(1-8s)}{6(1+4s)(1-s)}\cdot s_2(\tau)
    \end{align*}
    \transl{and obtain }%
    {}%
    {und erhalten}
    \begin{align*}
        wF'(w)+\lambda F(w) &= \frac {1} {2\pi\im(\tau)}\frac{1+s}{1-s}.
    \end{align*}
    \transl{Here we use the series representation $F(w)=\sum\frac{(4n)!}{(n!)^4}\frac{w^n}{4^{4n}}$ from Lemma \ref{\en{EN}lemfaku} and obtain $wF'(w) = \sum \frac{(4n)!}{(n!)^4}\frac{n w^n}{4^{4n}}$, and hence }%
    {}%
    {Hier nutzen wir die Summendarstellung $F(w)=\sum\frac{(4n)!}{(n!)^4}\frac{w^n}{4^{4n}}$ aus Lemma \ref{\en{EN}lemfaku} und erhalten $wF'(w) = \sum \frac{(4n)!}{(n!)^4}\frac{n w^n}{4^{4n}}$ und somit}
    \begin{align*}
        \sum_{n=0}^\infty \frac{(4n)!}{(n!)^4}\frac{(n+\lambda)\cdot w^n}{4^{4n}} =wF'(w)+\lambda F(w) =  \frac {1} {2\pi\im(\tau)}\frac{1+s}{1-s}.
    \end{align*}
    \transl{It remains to show that for the principal branch of the root $\sqrt{1-w}=\frac{1-s}{1+s}$ holds:
First, $1-w=\frac{(1+s)^2-4s}{(1+s)^2}=\frac{(1-s)^2}{(1+s)^2}$.
Furthermore, since $|s|<1$ (Prop.~\ref{\en{EN}satz1234}), we have $\operatorname{Re}\lk\frac{1-s}{1+s}\rk=\frac{1-|s|^2}{|1+s|^2}>0$.
Hence $\frac{1-s}{1+s}$ is the principal branch. }%
    {}%
    {Es verbleibt zu zeigen, dass für den Hauptzweig der Wurzel $\sqrt{1-w}=\frac{1-s}{1+s}$ gilt:
    Zunächst ist $1-w=\frac{(1+s)^2-4s}{(1+s)^2}=\frac{(1-s)^2}{(1+s)^2}$. 
    Weiter gilt wegen $|s|<1$ (Satz \ref{\en{EN}satz1234}), dass $\operatorname{Re}\lk\frac{1-s}{1+s}\rk=\frac{1-|s|^2}{|1+s|^2}>0$ ist. 
    Also ist $\frac{1-s}{1+s}$ der Hauptzweig.}
\end{proof}

\section{\en{Continuation to}\de{Fortsetzung zu} \texorpdfstring{$\tau=i$}{\emph{tau=i}}}
\renewcommand{\leftmark}{\en{Continuation to}\de{Fortsetzung zu} $\tau=i$}\label{\en{EN}kapforts}
\transl{We have proved the main theorem (Thm.~\ref{\en{EN}theowfstr}) only for $\im(\tau)>1$. The point $\tau=i$ lies on the boundary of this region and also yields a formula for $\pi$; however, $s_2(\tau)$ is not continuous as $\tau\rightarrow i$. We therefore first state a version of the main theorem that does not involve $s_2(\tau)$ and then take the limit $\tau\rightarrow i$. The proof of the corresponding formula for $\pi$ in Thm.~\ref{\en{EN}theo-i} relies entirely on complex analysis and real analysis. }%
{}%
{Wir haben den Hauptsatz (Thm.~\ref{\en{EN}theowfstr}) nur für $\im(\tau)>1$ bewiesen. $\tau=i$ liegt auf dem Rand dieses Gebiets und liefert auch eine $\pi$-Formel, allerdings ist $s_2(\tau)$ für $\tau\rightarrow i$ nicht stetig. Wir geben also erst eine Version des Hauptsatzes, die ohne $s_2(\tau)$ auskommt und bilden danach den Grenzwert $\tau\rightarrow i$. Der Beweis der entsprechenden $\pi$-Formel in Thm.~\ref{\en{EN}theo-i} kommt dabei vollständig mit Funktionentheorie und Analysis aus.}

\begin{figure}[ht]\iffalse 
    \fbox{\parbox[c][9.5cm][c]{10.5cm}{\centering TikZ-Platzhalter}}
\else\begin{tikzpicture}[x=2cm, y=2cm] \def\anzPunkte{127}
  \def\mypath{{-0.4907*pow(abs(\x-round(\x)),4)+0.8965*pow(abs(\x-round(\x)),3)-1.4282*pow(abs(\x-round(\x)),2)+1.0001*(abs(\x-round(\x)))+0.7071}}
  \path[fill=lightgray, pattern=north east lines, pattern color=black] (-1.5,1) -- plot[samples=\anzPunkte,domain=-1.5:1.5] (\x,\mypath) -- (1.5,1) -- cycle;
  \path[fill=lightgray] (-1.5,4.1) -- (-1.5,1)-- (1.5,1) -- (1.5,4.1) -- cycle;
  \draw[->,thick] (-1.6,0) -- (1.7,0) node[right] {$\operatorname{Re}(\tau)$};
  \draw[->,thick] (0,0) -- (0,4.2) node[above] {$\im(\tau)$};
  \foreach \c in {-1,0,1}{ \draw (\c,-.08) -- (\c,.08) node[below=12pt] {$\c$}; }
  \foreach \c in {2,3,4} { \draw (-.08,\c) -- (.08,\c) node[left=12pt] {$\c$}; }
  \foreach \c in {-1.5,-0.5,0.5,1.5}{ \draw (\c,-.05) -- (\c,.05); }
  \foreach \c in {0.5,1.5,2.5,3.5} { \draw (-.05,\c) -- (.05,\c); }
  \draw plot[samples=\anzPunkte,domain=-1.5:1.5] (\x,\mypath)  node[right] {};
  \draw[<-] (1.55,0.9315) --(1.7,0.9315) node[right,align=center,xshift=-1pt,yshift=-7pt] {\en{limit of convergence}\de{Konvergenzgrenze}:\\$|w(\tau)|=1$};
  \draw[<-] (-1.55,1) --(-1.7,1) node[left,align=center,xshift=1pt,yshift=-7pt] {\en{limit of the proof}\de{Beweisgrenze}:\\$\im(\tau)=1$};
  \draw[dashed] (-1.5,1) -- (1.5,1);
  \draw[fill=black] (0,1.22474) circle (1.5pt) node[right] {$\tau_{6}$};
  \draw[fill=black] (0,1.58114) circle (1.5pt) node[right] {$\tau_{10}$};
  \draw[fill=black] (0,2.12132) circle (1.5pt) node[right] {$\tau_{18}$};
  \draw[fill=black] (0,2.34521) circle (1.5pt) node[right] {$\tau_{22}$};
  \draw[fill=black] (0,3.80789) circle (1.5pt) node[right] {$\tau_{58}$};
  \draw[fill=black] (-0.5,1.11803) circle (1.5pt) node[left] {$\tau_{5}$};
  \draw[fill=black] (-0.5,1.32288) circle (1.5pt) node[left] {$\tau_{7}$};
  \draw[fill=black] (-0.5,1.5) circle (1.5pt) node[left] {$\tau_{9}$};
  \draw[fill=black] (-0.5,1.80278) circle (1.5pt) node[left] {$\tau_{13}$};
  \draw[fill=black] (-0.5,2.5) circle (1.5pt) node[left] {$\tau_{25}$};
  \draw[fill=black] (-0.5,3.04138) circle (1.5pt) node[left] {$\tau_{37}$};
  \draw[black,dotted,thick] (0.7071,0) arc[start angle=0,end angle=180,radius=0.7071] ;
  \draw[black,dotted,thick] (-0.5,0) -- (-0.5,4.1);
  \draw[black,dotted,thick] (0.5,0) -- (0.5,4.1);
  \draw (0.6,0.35) node[right] {\small$|\tau|=\tfrac{1}{\sqrt{2}}$};
  \draw[fill=white] (0.0,1) circle (1.5pt) node[right,fill=lightgray,inner sep=0.5pt,xshift=3pt] {$\tau_4$};
\end{tikzpicture} \fi
\caption{\transl{Gray: region $\im(\tau)>1$. Hatched: extension up to the limit of convergence $|w(\tau)|=1$ of the hypergeometric series. The points $\tau_N$ lead to formulae for $\pi$; the boundary case $\tau_4=i$ is marked in white.}%
{}{Grau: Der Bereich $\im(\tau)>1$. Schraffierter Bereich: Erweiterung bis zur Konvergenzgrenze $|w(\tau)|=1$ der hypergeometrischen Reihe. Die Punkte $\tau_N$ führen auf Formeln zur Berechnung von $\pi$. Der Grenzfall $\tau_4=i$ ist weiß markiert.}}\label{\en{EN}abbPunkte}
\end{figure}

\begin{lem}\label{\en{EN}leme2null}
    \transl{We have $E_2(i)=\frac{3}{\pi}$ and hence $E_2^*(i)=0$. }%
    {}%
    {Es gilt $E_2(i)=\frac{3}{\pi}$ und somit $E_2^*(i)=0$.}
\end{lem}
\begin{proof}
    \transl{The definition \cite[Def.~1.11]{\en{EN}Milla} of the Weierstraß $\zeta$ function of a lattice $L$ reads: }%
    {}%
    {Die Definition \cite[Def.~1.11]{\en{EN}Milla} der Weierstraß'schen $\zeta$-Funktion eines Gitters $L$ lautet:}
    \begin{align*}
\zeta(z;L) &= \frac 1 z + \sum_{\substack{\omega\in L\\ \omega\neq 0}} \left(\frac 1 {z-\omega} +\frac 1 \omega +\frac z {\omega^2}\right)
\end{align*}
    \transl{This implies for $c\neq 0$: $\zeta(cz;cL)=c^{-1}\zeta(z;L)$ (see the proof of \cite[Prop.~3.8]{\en{EN}Milla}).
For $c=i$ and $L=L_i=\mathbb Z+i\mathbb Z$, since $i L_i = L_i$, we therefore have }%
    {}%
    {Daraus folgt für $c\neq 0$: $\zeta(cz;cL)=c^{-1}\zeta(z;L)$ (siehe den Beweis von \cite[Satz~3.8]{\en{EN}Milla}).
    Für $c=i$ und $L=L_i=\mathbb Z+i\mathbb Z$ gilt wegen $i L_i = L_i$ somit}
    \begin{align}
    \zeta(iz;L_i)=-i\zeta(z;L_i).\label{\en{EN}zetai}
    \end{align}
    \transl{By \cite[Def.~2.2]{\en{EN}Milla}, the lattice $L_i$ has the basic quasi-periods }%
    {}%
    {Das Gitter $L_i$ hat nach \cite[Def.~2.2]{\en{EN}Milla} die Basisquasiperioden}
    $$\eta_1=\zeta(z+1;L_i)-\zeta(z;L_i)\qquad\text{\und}\qquad \eta_2=\zeta(z+i;L_i)-\zeta(z;L_i).$$
    \transl{In $\eta_2$ we set $z=iu$ and use (\ref{\en{EN}zetai}) twice: }%
    {}%
    {In $\eta_2$ setzen wir $z=iu$ ein und verwenden zweimal (\ref{\en{EN}zetai}):}
    $$\eta_2=\zeta(iu+i;L_i)-\zeta(iu;L_i)=-i(\zeta(u+1;L_i)-\zeta(u;L_i))=-i\eta_1.$$
    \transl{The Legendre relation \cite[Prop.~2.4]{\en{EN}Milla} reads $\eta_1\omega_2-\eta_2\omega_1=2\pi i$.
For the lattice $L_i$ we have $\omega_1=1$ and $\omega_2=i$, and we have also proven $\eta_2=-i\eta_1$.
Consequently: }%
    {}%
    {Die Legendre-Relation \cite[Satz~2.4]{\en{EN}Milla} lautet $\eta_1\omega_2-\eta_2\omega_1=2\pi i$.
    Fürs Gitter $L_i$ gilt $\omega_1=1$ und $\omega_2=i$, außerdem haben wir $\eta_2=-i\eta_1$ bewiesen.
    Folglich gilt:}
    $$2\pi i =\eta_1\omega_2-\eta_2\omega_1= \eta_1\cdot i-(-i\eta_1)\cdot 1 =i\eta_1+i\eta_1=2i\eta_1$$
    \transl{and hence $\eta_1(L_i)=\pi$. With $\eta_1=\frac{\pi^2}{3}E_2(\tau)$ from \cite[Thm.~4.5]{\en{EN}Milla} it follows that $E_2(i)=\frac{3}{\pi}$.
Finally, since $E_2^*(\tau)=E_2(\tau)-\frac{3}{\pi \im(\tau)}$, we then have $E_2^*(i)=\frac{3}{\pi}-\frac{3}{\pi}=0$. }%
    {}%
    {und somit $\eta_1(L_i)=\pi$. Mit $\eta_1=\frac{\pi^2}{3}E_2(\tau)$ aus \cite[Thm.~4.5]{\en{EN}Milla} folgt $E_2(i)=\frac{3}{\pi}$.
    Schließlich gilt wegen $E_2^*(\tau)=E_2(\tau)-\frac{3}{\pi \im(\tau)}$ dann $E_2^*(i)=\frac{3}{\pi}-\frac{3}{\pi}=0$.}
\end{proof}

\begin{lem}\label{\en{EN}lemdivi}
    \transl{Let $F(w)$ be the ${_3F_2}$ series from Def.~\ref{\en{EN}defiFW}. For $\im(\tau)>1$ we have: }%
    {}%
    {Sei $F(w)$ die ${_3F_2}$-Reihe aus Def.~\ref{\en{EN}defiFW}. Für $\im(\tau)>1$ gilt:}
    \begin{align}
        \lambda &= \frac{1-2s}{6(1-s)}-\frac{(1+s)}{6(1-s)}\cdot\frac{E_2^*(\tau)}{F(w)}\label{\en{EN}lamdivi}
    \end{align}
    \transl{This representation is also continuous in a small neighbourhood of $\tau=i$, and $\lambda(i)=\frac{1}{7}$. }%
    {}%
    {Diese Darstellung ist auch in einer kleinen Umgebung von $\tau=i$ stetig und es gilt $\lambda(i)=\frac{1}{7}$.}
\end{lem}
\begin{proof}
    \transl{The definition of $\lambda$ for $\im(\tau)>1$ is: }%
    {}%
    {Die Definition von $\lambda$ für $\im(\tau)>1$ ist:}
    \begin{align*}
        \lambda &= \frac{1-2s}{6(1-s)}-\frac{(1+s)(1-8s)}{6(1-s)(1+4s)}\cdot \frac{E_4(\tau)}{E_6(\tau)}\cdot\left(E_2(\tau)-\frac{3}{\pi \im(\tau)}\right)
    \end{align*}
    \transl{Furthermore, for $\im(\tau)>1$, Thm.~\ref{\en{EN}theodirekt} with $F(w)$ as in Def.~\ref{\en{EN}defiFW} gives: }%
    {}%
    {Weiter gilt für $\im(\tau)>1$ nach Thm.~\ref{\en{EN}theodirekt} mit $F(w)$ wie in Def.~\ref{\en{EN}defiFW}:}
    $$\frac{E_6(\tau)}{E_4(\tau)} = \frac{1-8s}{1+4s}\cdot F(w).$$
    \transl{Hence, with $E_2^*(\tau):=E_2(\tau)-\frac{3}{\pi \im(\tau)}$, equation (\ref{\en{EN}lamdivi}) of the lemma follows. }%
    {}%
    {Somit folgt mit $E_2^*(\tau):=E_2(\tau)-\frac{3}{\pi \im(\tau)}$ die Gleichung (\ref{\en{EN}lamdivi}) des Lemmas.}
    
    \transl{At $\tau=i$, Lemma \ref{\en{EN}lemwerti} gives $w=\frac{32}{81}$ and hence $\frac{w}{4^4}=\frac{1}{648}$, so Lemma \ref{\en{EN}lemfaku} yields: }%
    {}%
    {Bei $\tau=i$ gilt nach Lemma \ref{\en{EN}lemwerti} $w=\frac{32}{81}$ und somit $\frac{w}{4^4}=\frac{1}{648}$, also liefert Lemma \ref{\en{EN}lemfaku}:}
    $$F(\tfrac{32}{81})=\sum_{n=0}^\infty \frac{(4n)!}{(n!)^4}\frac{1}{648^n}.$$
    \transl{In particular, $|F(w)|>1$ here.
Since moreover $s(i)=\frac18$ (by Lem.~\ref{\en{EN}lemwerti}), there is a neighbourhood of $\tau=i$ in which $F(w)\neq 0$ and $s\neq 1$.
So the representation (\ref{\en{EN}lamdivi}) of $\lambda$ is continuous in this neighbourhood of $\tau=i$.
With $E_2^*(i)=0$ from Lemma \ref{\en{EN}leme2null}, the corresponding term in (\ref{\en{EN}lamdivi}) vanishes,
and with $s(i)=\frac18$ from Lem.~\ref{\en{EN}lemwerti} it follows that }%
    {}%
    {Insbesondere ist hier $|F(w)|>1$.
    Weil außerdem (nach Lem.~\ref{\en{EN}lemwerti}) $s(i)=\frac18$ gilt, gibt es eine Umgebung von $\tau=i$, in der $F(w)\neq 0$ und $s\neq 1$ ist.
    Die Darstellung (\ref{\en{EN}lamdivi}) von $\lambda$ ist in dieser Umgebung von $\tau=i$ also stetig.
    Mit $E_2^*(i)=0$ aus Lemma \ref{\en{EN}leme2null} verschwindet der entsprechende Ausdruck in (\ref{\en{EN}lamdivi}),
    und mit $s(i)=\frac18$ aus Lem.~\ref{\en{EN}lemwerti} folgt }\belowdisplayskip=-12pt
    \begin{align*}
        \lambda(i) &= \frac{1-2\cdot\frac18}{6(1-\frac18)}=\frac{1}{7}.
    \end{align*}
\end{proof}

\begin{theo}\label{\en{EN}theo-i}
    \transl{We have the following formula for computing $\pi$: }%
    {}%
    {Es gilt folgende Formel zur Berechnung von $\pi$:}
    \begin{align*}
         \frac {9} {2\pi} = \sum_{n=0}^\infty \frac{(4n)!}{(n!)^4}\cdot\frac{7n+1}{648^n}.
    \end{align*}
    \transl{It yields about $\log_{10}(\frac{81}{32})\approx 0\ko403$ decimal places per term. }%
    {}%
    {Sie liefert pro Summand etwa $\log_{10}(\frac{81}{32})\approx 0\ko403$ Dezimalen.}
\end{theo}
\begin{proof}
    \transl{The Main Theorem in Thm.~\ref{\en{EN}theowfstr} holds for $\im(\tau)>1$. All quantities there depend continuously on $\tau$, and the limits as $\tau\rightarrow i$ exist for all quantities except $s_2$. However, the alternative representation of $\lambda$ from Lemma \ref{\en{EN}lemdivi} shows that $\lambda$ can nevertheless be extended continuously to $\lambda(i)=\frac17$ as $\tau\rightarrow i$.
At $\tau=i$, Lemma \ref{\en{EN}lemwerti} gives $w=\frac{32}{81}$ and hence $\sqrt{1-w}=\sqrt{1-\frac{32}{81}}=\frac79$ and $\frac{w}{4^4}=\frac{1}{648}$. }%
    {}%
    {Der Hauptsatz in Thm.~\ref{\en{EN}theowfstr} gilt für $\im(\tau)>1$. Alle Größen hängen dabei stetig von $\tau$ ab und die Grenzwerte für $\tau\rightarrow i$ existieren für alle Größen bis auf $s_2$. Die alternative Darstellung von $\lambda$ aus Lemma \ref{\en{EN}lemdivi} zeigt allerdings, dass $\lambda$ für $\tau\rightarrow i$ trotzdem stetig zu $\lambda(i)=\frac17$ fortsetzbar ist.
    Bei $\tau=i$ gilt nach Lemma \ref{\en{EN}lemwerti} $w=\frac{32}{81}$ und somit $\sqrt{1-w}=\sqrt{1-\frac{32}{81}}=\frac79$ und $\frac{w}{4^4}=\frac{1}{648}$.}
    \transl{So at the point $\tau=i$ the Main Theorem reads: }%
    {}%
    {Der Hauptsatz lautet also an der Stelle $\tau=i$:}
    \begin{align*}
         \sum_{n=0}^\infty \frac{(4n)!}{(n!)^4}\frac{n+\frac17}{648^n} 
         =\frac {1} {2\pi\cdot\frac79}.
    \end{align*}
    \transl{Multiplying by $7$ yields the above formula for $\pi$. Its rate of convergence is that of the ${_3F_2}$ series, whose terms decrease roughly like $w^n=\left(\frac{32}{81}\right)^n$. }%
    {}%
    {Multiplikation mit $7$ liefert die obige $\pi$-Formel. Ihre Konvergenzgeschwindigkeit ist die der ${_3F_2}$-Reihe, deren Terme etwa wie $w^n=\left(\frac{32}{81}\right)^n$ kleiner werden.}
\end{proof}

\section{\en{Transformations of}\de{Transformationen von} \texorpdfstring{$s$, $s_2$ \und~$\lambda$}{\emph{s, s2} \und~\emph{lambda}}}\label{\en{EN}kapFricke}
\renewcommand{\leftmark}{\en{Transformations of}\de{Transformationen von} $s$, $s_2$ \und~$\lambda$}\transl{In this section, we prove how $s$, $s_2$ and $\lambda$ transform under $\tau\rightarrow \frac{-1}{\tau}$ and $\tau\rightarrow \frac{-1}{2\tau}$.
We need the invariance of $\lambda$ under $\tau\rightarrow \frac{-1}{2\tau}$ to prove the rationality of $\lambda$ at certain points $\tau_N$ (see Prop.~\ref{\en{EN}lambdaratio}). }%
{}%
{In diesem Kapitel beweisen wir das Transformationsverhalten von $s$, $s_2$ und $\lambda$ unter den Transformationen $\tau\rightarrow \frac{-1}{\tau}$ bzw. $\tau\rightarrow \frac{-1}{2\tau}$.
Die Invarianz von $\lambda$ bei $\tau\rightarrow \frac{-1}{2\tau}$ benötigen wir für den Beweis der Rationalität von $\lambda$ an gewissen Stellen $\tau_N$ (siehe Satz \ref{\en{EN}lambdaratio}).}

\begin{thm}\label{\en{EN}trafo-s}
    \transl{For all $\tau\in\mathbb H$ we have }%
    {}%
    {Für alle $\tau\in\mathbb H$ gilt} $$s\lk\frac{-1}{2\tau}\rk=\frac{1}{s(\tau)}.$$
\end{thm}
\begin{proof}
    \transl{The lattices $L=L_\tau$ and $L'=-\frac{1}{\tau}\cdot L_\tau=L_{-1/\tau}$ are equivalent to each other with scaling factor $a=\frac{-1}{\tau}$.
So it follows from \cite[Prop.~3.7]{\en{EN}Milla} that $J(L')=J(L)$ and $\Delta(L_{-1/\tau})=\Delta(L')=a^{-12}\Delta(L)=\tau^{12}\Delta(L_\tau)$.
In $\tau$-notation, therefore, }%
    {}%
    {Die Gitter $L=L_\tau$ und $L'=-\frac{1}{\tau}\cdot L_\tau=L_{-1/\tau}$ sind äquivalent zueinander mit Skalierungsfaktor $a=\frac{-1}{\tau}$.
    Aus \cite[Satz~3.7]{\en{EN}Milla} folgt also, dass $J(L')=J(L)$ und $\Delta(L_{-1/\tau})=\Delta(L')=a^{-12}\Delta(L)=\tau^{12}\Delta(L_\tau)$ gilt.
    In der $\tau$-Notation also }$$\Delta(-1/\tau)=\tau^{12}\Delta(\tau).$$
    \transl{Likewise, $\Delta(-1/(2\tau))=(2\tau)^{12}\Delta(2\tau)$. From $s=64\frac{\Delta(2\tau)}{\Delta(\tau)}$ it therefore follows that }%
    {}%
    {Genauso gilt $\Delta(-1/(2\tau))=(2\tau)^{12}\Delta(2\tau)$. Aus $s=64\frac{\Delta(2\tau)}{\Delta(\tau)}$ folgt somit}\belowdisplayskip=-12pt
    $$s\lk\frac{-1}{2\tau}\rk=64\frac{\Delta\lk\frac{-1}{\tau}\rk}{\Delta\lk\frac{-1}{2\tau}\rk}=64\frac{\tau^{12}\Delta(\tau)}{(2\tau)^{12}\Delta(2\tau)}=\frac{\Delta(\tau)}{64\Delta(2\tau)}=\frac{1}{s(\tau)}.$$
\end{proof}

\begin{lem}\label{\en{EN}lemezwei} \transl{For all $\tau\in\mathbb H$ we have }%
{}%
{Für alle $\tau\in\mathbb H$ gilt}
$$E_2\lk-\frac{1}{\tau}\rk = \tau^2 E_2(\tau) + \frac{6 \tau}{\pi i}.$$
\end{lem}
\begin{proof}
\transl{For a given $\tau\in\mathbb H$, we consider the lattice $L_\tau:=\mathbb Z + \mathbb Z \tau$.
Then we choose the scaling factor $a:=-1/\tau$ and form the lattice
$L':=a\cdot L_\tau=(-1/\tau)\cdot\mathbb Z - \mathbb Z$. Here we choose the basic periods $\omega'_1=1$ and $\omega'_2=-1/\tau$.
The corresponding basic quasi-periods of $L'$ then satisfy: }%
{}%
{Für gegebenes $\tau\in\mathbb H$ bezeichnen wir das Gitter $L_\tau:=\mathbb Z + \mathbb Z \tau$.
Dann wählen wir den Streckfaktor $a:=-1/\tau$ und bilden das Gitter
$L':=a\cdot L_\tau=(-1/\tau)\cdot\mathbb Z - \mathbb Z$. Hier wählen wir die Basisperioden $\omega'_1=1$ und $\omega'_2=-1/\tau$.
Für die zugehörigen Basisquasiperioden von $L'$ gilt dann:}
\begin{align*}
    \eta'_2 &= \eta_2(L')=\zeta(z-1/\tau;L')-\zeta(z;L')\\
    &= \zeta(z+a;a\cdot L_\tau)-\zeta(z;a\cdot L_\tau)\\
    &= \zeta(az+a;a\cdot L_\tau)-\zeta(az;a\cdot L_\tau)\qquad\text{(\en{cf.}\de{vgl.} \cite[\en{Prop.}\de{Satz}~2.1]{\en{EN}Milla})}\\
    &= \tfrac{1}{a}\cdot\left(\zeta(z+1; L_\tau)-\zeta(z; L_\tau)\right)\qquad\text{(\en{cf.}\de{vgl.} \cite[\en{Prop.}\de{Satz}~3.8]{\en{EN}Milla})}\\
    &= \tfrac{1}{a}\cdot\eta_1(L_\tau)
    = \tfrac{1}{a}\cdot\tfrac{\pi^2}{3} E_2(\tau)
    =-\tau\cdot\tfrac{\pi^2}{3} E_2(\tau)\qquad\text{(\en{cf.}\de{vgl.} \cite[Thm.~4.5]{\en{EN}Milla})}
\end{align*}
\transl{The Legendre relation (\cite[Prop.~2.4]{\en{EN}Milla}) of the lattice $L'$ reads $\eta'_1\omega'_2-\eta'_2\omega'_1=2\pi i$, that is: }%
{}%
{Die Legendre-Relation (\cite[Satz~2.4]{\en{EN}Milla}) des Gitters $L'$ lautet $\eta'_1\omega'_2-\eta'_2\omega'_1=2\pi i$, also:}
\begin{align*}
    \overbrace{\left(\frac{\pi^2}{3}\cdot E_2(-1/\tau)\right)}^{\eta'_1}\cdot \overbrace{\left(\frac{-1}{\tau}\right)}^{\omega'_2}-\overbrace{\left(-\tau\cdot\frac{\pi^2}{3}\cdot E_2(\tau)\right)}^{\eta'_2}\cdot\overbrace{\left(\vphantom{\frac{-1}{\tau}}1\right)}^{\omega'_1} &= 2\pi i.
\end{align*}
\transl{Multiplying by $\frac{-3\tau}{\pi^2}$ yields $E_2(-\frac1\tau) - \tau^2 E_2(\tau) = \frac{6 \tau}{\pi i}$, as claimed. }%
{}%
{Multiplikation mit $\frac{-3\tau}{\pi^2}$ liefert $E_2(-\frac1\tau) - \tau^2 E_2(\tau) = \frac{6 \tau}{\pi i}$ wie behauptet.}
\end{proof}

\begin{lem}\label{\en{EN}lemdddr}
\transl{For all $\tau\in\mathbb H$, the function $E_2^*(\tau)=E_2(\tau)-\frac{3}{\pi\operatorname{Im}(\tau)}$ satisfies: }%
{}%
{Für alle $\tau\in\mathbb H$ gilt für $E_2^*(\tau)=E_2(\tau)-\frac{3}{\pi\operatorname{Im}(\tau)}$:}
$$E_2^*\lk-\frac{1}{\tau}\rk = \tau^2 E_2^*(\tau).$$
\end{lem}
\begin{proof}
\transl{It follows from Lemma \ref{\en{EN}lemezwei} that: }%
{}%
{Aus Lemma \ref{\en{EN}lemezwei} folgt:}
\begin{align*}
    E_2^*\lk-\frac{1}{\tau}\rk
    &=E_2\lk-\frac{1}{\tau}\rk-\frac{3}{\pi\operatorname{Im}(-1/\tau)}= \tau^2 E_2(\tau) + \frac{6 \tau}{\pi i} -\frac{3}{\pi\operatorname{Im}(-1/\tau)}.
\end{align*}
\transl{From $\operatorname{Im}(\tau)=\frac{\tau-\bar\tau}{2i}$ it follows that
$\operatorname{Im}(-1/\tau)=\frac{-1/\tau+1/\bar\tau}{2i}=\frac{\tau-\bar\tau}{2i\tau\bar\tau}$, and hence }%
{}%
{Aus $\operatorname{Im}(\tau)=\frac{\tau-\bar\tau}{2i}$ folgt 
$\operatorname{Im}(-1/\tau)=\frac{-1/\tau+1/\bar\tau}{2i}=\frac{\tau-\bar\tau}{2i\tau\bar\tau}$ und somit}
\begin{align*}
\frac{6 \tau}{\pi i} -\frac{3}{\pi\operatorname{Im}(-1/\tau)}
&= \frac{6 \tau}{\pi i} -\frac{3\cdot2i\tau\bar\tau}{\pi(\tau-\bar\tau)} 
= \frac{-6i\tau(\tau-\bar\tau)-6i\tau\bar\tau}{\pi(\tau-\bar\tau)}
= \frac{-6i\tau^2}{\pi(\tau-\bar\tau)}
= \frac{-3\tau^2}{\pi\operatorname{Im}(\tau)}.
\end{align*}
\transl{Altogether we therefore have }%
{}%
{Insgesamt gilt also }\belowdisplayskip=-12pt
$$E_2^*\lk-\frac{1}{\tau}\rk
    = \tau^2 E_2(\tau) + \frac{6 \tau}{\pi i} -\frac{3}{\pi\operatorname{Im}(-1/\tau)}
    =\tau^2 E_2(\tau) +\frac{-3\tau^2}{\pi\operatorname{Im}(\tau)}=\tau^2 E_2^*(\tau).$$
\end{proof}

\begin{thm}\label{\en{EN}s2modulsatz} 
\transl{The function }%
 {}%
 {Die Funktion}
$$s_2(\tau)=\frac{E_4(\tau)}{E_6(\tau)}\cdot E_2^*(\tau)\qquad\text{\mitt}\qquad E_2^*(\tau)=E_2(\tau)-\frac{3}{\pi\operatorname{Im}(\tau)}$$
\transl{is invariant under modular transformations, i.e.\ for all $\tau\in\mathbb H$ with $E_6(\tau)\neq 0$ we have }%
{}%
{ist invariant unter Modultransformationen, d.h. für alle $\tau\in\mathbb H$ mit $E_6(\tau)\neq 0$ gilt }
$$s_2(\tau+1)=s_2(\tau)\qquad\text{\und}\qquad s_2(-1/\tau)=s_2(\tau).$$
\end{thm}
\begin{proof}
\transl{From the Fourier representations of the Eisenstein series (\cite[Thm.~4.5]{\en{EN}Milla}) we see that $E_{2;4;6}(\tau+1)=E_{2;4;6}(\tau)$, because they depend only on $q=e^{2\pi i \tau}$ and $e^{2\pi i (\tau+1)}=e^{2\pi i \tau}$. With $\operatorname{Im}(\tau+1)=\operatorname{Im}(\tau)$ it then follows that }%
{}%
{In den Fourierdarstellungen der Eisensteinreihen (\cite[Thm.~4.5]{\en{EN}Milla}) erkennen wir $E_{2;4;6}(\tau+1)=E_{2;4;6}(\tau)$, weil diese nur von $q=e^{2\pi i \tau}$ abhängen und $e^{2\pi i (\tau+1)}=e^{2\pi i \tau}$ ist. Mit $\operatorname{Im}(\tau+1)=\operatorname{Im}(\tau)$ folgt dann}
$$s_2(\tau+1)=s_2(\tau).$$

\transl{As in the proof of Lem.~\ref{\en{EN}lemezwei}, we have $L_{-1/\tau}=a\cdot L_\tau$ with the scaling factor $a=-1/\tau$.
From \cite[Prop.~3.7]{\en{EN}Milla} it follows that $G_{4}(a\cdot L_\tau) = a^{-4}\cdot G_{4}(L_\tau)$ and hence }%
{}%
{Wie im Beweis von Lem.~\ref{\en{EN}lemezwei} gilt $L_{-1/\tau}=a\cdot L_\tau$ mit dem Streckfaktor $a=-1/\tau$.
Aus \cite[Satz~3.7]{\en{EN}Milla} folgt $G_{4}(a\cdot L_\tau) = a^{-4}\cdot G_{4}(L_\tau)$ und somit}
$$G_4(L_{-1/\tau})=\tau^4\cdot G_4(L_\tau)\qquad\text{\und}\qquad G_6(L_{-1/\tau})=\tau^6\cdot G_6(L_\tau).$$

\transl{It further follows from \cite[Thm.~4.5]{\en{EN}Milla} that $E_4(\tau)=\frac{60\cdot 3}{4\pi^4}\cdot G_4(L_\tau)$ and $E_6(\tau)=\frac{140\cdot 27}{8\pi^6}\cdot G_6(L_\tau)$ have the same transformation behaviour as $G_{4}$ and $G_{6}$: }%
{}%
{Weiter folgt aus \cite[Thm.~4.5]{\en{EN}Milla}, dass $E_4(\tau)=\frac{60\cdot 3}{4\pi^4}\cdot G_4(L_\tau)$ und $E_6(\tau)=\frac{140\cdot 27}{8\pi^6}\cdot G_6(L_\tau)$ das gleiche Transformationsverhalten wie $G_{4}$ und $G_{6}$ haben:}
\begin{align}
    E_4({-1/\tau})=\tau^4\cdot E_4(\tau)\qquad\text{\und}\qquad E_6({-1/\tau})=\tau^6\cdot E_6(\tau).\label{\en{EN}trafoE4E6}
\end{align}
\transl{We now combine this with Lemma \ref{\en{EN}lemdddr} and obtain: }%
{}%
{Dies kombinieren wir nun mit Lemma \ref{\en{EN}lemdddr} und erhalten:}\belowdisplayskip=-12pt
$$s_2(-1/\tau) = \frac{E_4(-1/\tau)}{E_6(-1/\tau)}\cdot E_2^*(-1/\tau)= \frac{\tau^4\cdot E_4(\tau)}{\tau^6\cdot E_6(\tau)}\cdot \tau^2\cdot E_2^*(\tau) = s_2(\tau).$$
\end{proof}

\begin{thm}\label{\en{EN}satzfricke}
    \transl{For all $\tau\in\mathbb H$ with $E_6(\tau)\neq 0$ we have }%
    {}%
    {Für alle $\tau\in\mathbb H$ mit $E_6(\tau)\neq 0$ gilt} $$\lambda\lk\frac{-1}{2\tau}\rk=\lambda(\tau).$$
\end{thm}
\begin{proof}
\transl{Set $k_2:=\frac{E_6}{E_4}$. For $z\in\mathbb H$, (\ref{\en{EN}trafoE4E6}) gives the transformations $E_4\lk\frac{-1}{z}\rk=z^4E_4(z)$ and $E_6\lk\frac{-1}{z}\rk=z^6E_6(z)$, so $k_2\lk\frac{-1}{z}\rk=z^2k_2(z)$ and hence }%
{}%
{Setze $k_2:=\frac{E_6}{E_4}$. Für $z\in\mathbb H$ gilt nach (\ref{\en{EN}trafoE4E6}) die Transformation $E_4\lk\frac{-1}{z}\rk=z^4E_4(z)$ und $E_6\lk\frac{-1}{z}\rk=z^6E_6(z)$, also $k_2\lk\frac{-1}{z}\rk=z^2k_2(z)$ und somit}
\begin{align}k_2\lk\frac{-1}{2\tau}\rk=4\tau^2k_2(2\tau).\label{\en{EN}eqq11}\end{align}
\transl{By Prop.~\ref{\en{EN}trafo-s} we have $s\lk\frac{-1}{2\tau}\rk=\frac{1}{s(\tau)}$. Differentiating $\frac{d}{d\tau}$ with the chain rule yields }%
{}%
{Nach Satz \ref{\en{EN}trafo-s} gilt $s\lk\frac{-1}{2\tau}\rk=\frac{1}{s(\tau)}$. Ableiten $\frac{d}{d\tau}$ mit der Kettenregel liefert}
\begin{align}
    \frac{1}{2\tau^2}s'\lk\frac{-1}{2\tau}\rk=\frac{-1}{s^2}s'(\tau).\label{\en{EN}eqq12}
\end{align}
\transl{With $k_2=\frac{E_6}{E_4}$ and $g(s):=\frac{1+4s}{1-8s}$, Prop.~\ref{\en{EN}satzumkehr} reads as follows: }%
{}%
{Satz \ref{\en{EN}satzumkehr} lautet mit $k_2=\frac{E_6}{E_4}$ und $g(s):=\frac{1+4s}{1-8s}$ wie folgt:}
\begin{align}
    s'\lk\tau\rk &= 2\pi i s g(s) k_2(\tau). \label{\en{EN}sstri}
\end{align}
\transl{With $s\lk\frac{-1}{2\tau}\rk=\frac{1}{s(\tau)}$ and (\ref{\en{EN}eqq11}) it follows that }%
{}%
{Mit $s\lk\frac{-1}{2\tau}\rk=\frac{1}{s(\tau)}$ und (\ref{\en{EN}eqq11}) folgt}
\begin{align*}
    s'\lk\frac{-1}{2\tau}\rk=\frac{2\pi i}{s} g\lk\frac{1}{s}\rk \cdot 4\tau^2k_2(2\tau).
\end{align*}
\transl{Inserting these two equations into (\ref{\en{EN}eqq12}), we obtain }%
{}%
{Wenn wir diese beiden Gleichungen in (\ref{\en{EN}eqq12}) einsetzen erhalten wir}
\begin{align*}
    \frac{2\pi i}{s} g\lk\frac{1}{s}\rk \cdot \frac{4\tau^2}{2\tau^2}k_2(2\tau) = \frac{-2\pi i s}{s^2} g(s) k_2(\tau).
\end{align*}
\transl{Here we use $g(s)=\frac{1+4s}{1-8s}$ and $g(1/s)=\frac{1+4/s}{1-8/s}=\frac{s+4}{s-8}$ and obtain }%
{}%
{Hier nutzen wir $g(s)=\frac{1+4s}{1-8s}$ und $g(1/s)=\frac{1+4/s}{1-8/s}=\frac{s+4}{s-8}$ und erhalten}
\begin{align*}
    k_2(2\tau) = \frac{-g(s)}{2\cdot g(1/s)} \cdot k_2(\tau)=\frac{(1+4s)(8-s)}{2(1-8s)(s+4)}\cdot k_2(\tau).
\end{align*}
\transl{Prop.~\ref{\en{EN}abdelt} shows $\frac{\delta[\Delta]}{\Delta}=E_2$, and since $s=\frac{64\Delta(2\tau)}{\Delta(\tau)}$ it follows that }%
{}%
{Satz \ref{\en{EN}abdelt} zeigt $\frac{\delta[\Delta]}{\Delta}=E_2$, und wegen $s=\frac{64\Delta(2\tau)}{\Delta(\tau)}$ folgt }
$$\frac{s'(\tau)}{s(\tau)}=\frac{2\Delta'(2\tau)}{\Delta(2\tau)}-\frac{\Delta'(\tau)}{\Delta(\tau)}=2\pi i(2E_2(2\tau)-E_2(\tau)).$$
\transl{Here we use $E_2^*(\tau)=E_2(\tau)-\frac{3}{\pi\operatorname{Im}(\tau)}$ and $2\cdot\frac{3}{\pi\operatorname{Im}(2\tau)}=\frac{3}{\pi\operatorname{Im}(\tau)}$: }%
{}%
{Hier nutzen wir $E_2^*(\tau)=E_2(\tau)-\frac{3}{\pi\operatorname{Im}(\tau)}$ und $2\cdot\frac{3}{\pi\operatorname{Im}(2\tau)}=\frac{3}{\pi\operatorname{Im}(\tau)}$:}
$$\frac{s'(\tau)}{2\pi i s(\tau)}=2E_2(2\tau)-E_2(\tau)=2E_2^*(2\tau)-E_2^*(\tau).$$
\transl{With (\ref{\en{EN}sstri}) this implies: }%
{}%
{Daraus folgt mit (\ref{\en{EN}sstri}):}
$$2E_2^*(2\tau)=E_2^*(\tau)+\frac{s'(\tau)}{2\pi i s(\tau)} = E_2^*(\tau)+g(s)k_2(\tau).$$
\transl{By Prop.~\ref{\en{EN}s2modulsatz} we have $s_2\lk\frac{-1}{2\tau}\rk=s_2(2\tau)=\frac{E_2^*(2\tau)}{k_2(2\tau)}$. Here we insert the representations of $E_2^*(2\tau)$ and $k_2(2\tau)$: }%
{}%
{Nach Satz~\ref{\en{EN}s2modulsatz} gilt $s_2\lk\frac{-1}{2\tau}\rk=s_2(2\tau)=\frac{E_2^*(2\tau)}{k_2(2\tau)}$. Hier setzen wir die Darstellungen von $E_2^*(2\tau)$ und $k_2(2\tau)$ ein:}
\begin{align*}
    s_2\lk\frac{-1}{2\tau}\rk&=s_2(2\tau)=\frac{E_2^*(2\tau)}{k_2(2\tau)}
    =\frac{\frac12\left(g(s)k_2(\tau) + E_2^*(\tau)\right)}{\frac{(1+4s)(8-s)}{2(1-8s)(s+4)}\cdot k_2(\tau)}\\
    &=\frac{(1-8s)(s+4)}{(1+4s)(8-s)}\left(g(s)+\frac{E_2^*(\tau)}{k_2(\tau)}\right).
\end{align*}
\transl{With $g(s)=\frac{1+4s}{1-8s}$ and $s_2(\tau)=\frac{E_2^*(\tau)}{k_2(\tau)}$, this yields }%
{}%
{Mit $g(s)=\frac{1+4s}{1-8s}$ und $s_2(\tau)=\frac{E_2^*(\tau)}{k_2(\tau)}$ liefert das}
\begin{align}\label{\en{EN}s2fricke}
    s_2\lk\frac{-1}{2\tau}\rk
    &=\frac{(1-8s)(s+4)}{(1+4s)(8-s)}\left(\frac{1+4s}{1-8s}+s_2(\tau)\right)
\end{align}
\transl{Under $\tau\mapsto\frac{-1}{2\tau}$ we have, besides (\ref{\en{EN}s2fricke}), also $s\mapsto\frac{1}{s}$. For $\lambda(\tau) = \frac{1-2s}{6(1-s)}-\frac{(1+s)(1-8s)}{6(1+4s)(1-s)} s_2(\tau)$ it follows that: }%
{}%
{Für $\tau\mapsto\frac{-1}{2\tau}$ gilt neben (\ref{\en{EN}s2fricke}) noch $s\mapsto\frac{1}{s}$. Für $\lambda(\tau) = \frac{1-2s}{6(1-s)}-\frac{(1+s)(1-8s)}{6(1+4s)(1-s)} s_2(\tau)$ folgt:}\belowdisplayskip=-12pt
\begin{align*}
    \lambda\lk\frac{-1}{2\tau}\rk &= \frac{1-2/s}{6(1-1/s)}-\frac{(1+1/s)(1-8/s)}{6(1+4/s)(1-1/s)}\cdot \frac{(1-8s)(s+4)}{(1+4s)(8-s)}\left(\frac{1+4s}{1-8s}+s_2(\tau)\right)\\
    &=\frac{s-2}{6(s-1)}-\frac{(s+1)(s-8)}{6(s+4)(s-1)}\cdot \frac{(1-8s)(s+4)}{(1+4s)(8-s)}\left(\frac{1+4s}{1-8s}+s_2(\tau)\right)\\
    &=\frac{s-2}{6(s-1)}+\frac{(s+1)(1-8s)}{6(s-1)(1+4s)}\left(\frac{1+4s}{1-8s}+s_2(\tau)\right)\\
     &=\frac{s-2}{6(s-1)}+\frac{(s+1)}{6(s-1)}+\frac{(s+1)(1-8s)}{6(s-1)(1+4s)}s_2(\tau)\\
       &=\frac{s-2+s+1}{6(s-1)}+\frac{(s+1)(1-8s)}{6(s-1)(1+4s)}s_2(\tau)
       =\lambda(\tau).
\end{align*}
\end{proof}

\section{\en{Determination of the Coefficients}\de{Bestimmung der Koeffizienten}}\label{\en{EN}kapWerteFormeln}
\renewcommand{\leftmark}{\en{Determination of the Coefficients}\de{Berechnung der Koeffizienten}}
\transl{In this chapter we prove the exactness of the coefficients $v$ and $\lambda$ at certain points $\tau_N$. We proceed similarly to \cite[chap.~10]{\en{EN}Milla}, but now with class number $2$ instead of $1$, with rational $\lambda$ instead of $s_2$, and with integer $256v$ instead of $1728J$.
The exact values of the coefficients then yield twelve formulae for $\pi$, among them some due to Ramanujan. }%
{}%
{In diesem Kapitel beweisen wir die Exaktheit der Koeffizienten $v$ und $\lambda$ an bestimmten Stellen $\tau_N$. Wir gehen ähnlich vor wie in \cite[Kap.~10]{\en{EN}Milla}, allerdings jetzt mit Klassenzahl $2$ statt $1$, mit rationalem $\lambda$ statt $s_2$ und mit ganzzahligem $256v$ statt $1728J$.
Aus den exakten Werten der Koeffizienten folgen dann zwölf $\pi$-Formeln, darunter einige von Ramanujan.}

\begin{defi}    \transl{An (integral, binary) quadratic form }%
{}%
{Eine (ganzzahlige, binäre) quadratische Form}
    $$f(X,Y)=aX^2+bXY+cY^2,\qquad\text{\en{in brief}\de{kurz}}\qquad f=(a,b,c)\in\mathbb Z^3,$$
    \transl{with discriminant $D:=b^2-4ac$ is called positive definite if $a>0$
and $D<0$. It is called primitive if $\operatorname{gcd}(a,b,c)=1$.
A positive definite form is called reduced if: }%
    {}%
    {mit Diskriminante $D:=b^2-4ac$ heißt positiv definit, wenn $a>0$
    und $D<0$ gilt. Sie heißt primitiv, wenn $\operatorname{ggT}(a,b,c)=1$ ist.
    Eine positiv definite Form heißt reduziert, wenn:}
    \begin{align}
        |b|\leq a\leq c,\quad\text{\und~}b\geq 0\text{, \en{if}\de{falls} }|b|=a\text{ \en{or}\de{oder} }a=c.
        \label{\en{EN}cox27-def}
    \end{align}
    \transl{If $f$ is positive definite, then $f(\tau,1)=a\tau^2+b\tau+c=0$ has exactly one
solution in the upper half-plane $\mathbb H$, namely }%
    {}%
    {Wenn $f$ positiv definit ist, hat $f(\tau,1)=a\tau^2+b\tau+c=0$ also genau eine
    Lösung in der oberen Halbebene $\mathbb H$, nämlich}
    $$\tau=\frac{-b+i\sqrt{|D|}}{2a}.$$
    \transl{We then say ``$\tau$ belongs to the form $f$''.
Likewise, every imaginary quadratic $\tau\in\mathbb H$ belongs to exactly one primitive, positive definite form: to obtain it, one multiplies the minimal polynomial of $\tau$ over $\mathbb Q$ so that the coefficients become coprime integers with $a>0$. }%
    {}%
    {Wir sagen dann \glqq$\tau$ gehört zur Form $f$\grqq.
    Genauso gehört jedes imaginär-quadratische $\tau\in\mathbb H$ zu genau einer primitiven, positiv definiten Form: dazu multipliziert man das Minimalpolynom von $\tau$ über $\mathbb Q$ so, dass die Koeffizienten teilerfremde ganze Zahlen mit $a>0$ werden.}
\end{defi}

\begin{defi}\label{\en{EN}def-tau-n}
    \transl{For $N$ from
$\mathcal N:=\{6,10,18,22,58\}\cup\{5,9,13,25,37\}$
we define }%
    {}%
    {Für $N$ aus 
    $\mathcal N:=\{6,10,18,22,58\}\cup\{5,9,13,25,37\}$
    definieren wir} 
    $$\tau_N:=\begin{cases}\frac{i\sqrt{N}}{2} & \text{\en{if}\de{falls} $N$ \en{even}\de{gerade},}\\[1mm]
    \frac{-1+i\sqrt{N}}{2} & \text{\en{if}\de{falls} $N$ \en{odd}\de{ungerade}.}\end{cases}$$
\end{defi}

\begin{lem}\label{\en{EN}lem-formen}
    \transl{For $N\in\mathcal N$, $\tau_N$ belongs to the form }%
    {}%
    {Für $N\in\mathcal N$ gehört $\tau_N$ zur Form}
    $$f_N=\begin{cases}(2,0,\tfrac{N}{2})&\text{\en{if}\de{falls} $N$ \en{even}\de{gerade},}\\[1mm]
                    (2,2,\tfrac{N+1}{2})&\text{\en{if}\de{falls} $N$ \en{odd}\de{ungerade}.}\end{cases}$$
    \transl{and $\sigma_N=i\sqrt{N}$ belongs to the form $g_N=(1,0,N)$.
For all $N\in\mathcal N$, these forms are reduced, primitive and have discriminant $b^2-4ac=-4N$. }%
    {}%
    {und $\sigma_N=i\sqrt{N}$ gehört zur Form $g_N=(1,0,N)$.
    Diese Formen sind für alle $N\in\mathcal N$ reduziert, primitiv und haben die Diskriminante $b^2-4ac=-4N$.}
\end{lem}
\begin{proof}
    \transl{For $\tau_N$ and even $N$, since $\tau_N^2=-\frac N4$, we get the equation }%
    {}%
    {Für $\tau_N$ folgt für gerades $N$ wegen $\tau_N^2=-\frac N4$ die Gleichung}
    $$2\tau_N^2+\tfrac N2=0,$$
    \transl{and for odd $N$, since $(2\tau_N+1)^2=-N$, the equation }%
    {}%
    {und für ungerades $N$ wegen $(2\tau_N+1)^2=-N$ die Gleichung}
    $$2\tau_N^2+2\tau_N+\tfrac{N+1}2=0.$$
    \transl{Hence $\tau_N$ belongs to $f_N$.
The number $\sigma_N=i\sqrt N$ satisfies $\sigma_N^2+N=0$, so $\sigma_N$ belongs to $g_N$.
The form $g_N$ is primitive since $a=1$.
Furthermore, for every $N\in\mathcal N$ the coefficient $c$ in $f_N$ (namely $\frac N2$ or $\frac{N+1}2$) is odd and therefore coprime to $a=2$, so $f_N$ is primitive as well.
Since $N\geq 5$, all forms satisfy $|b|\leq a\leq c$. Moreover, $b\geq 0$ in each case, so all $f_N$ and $g_N$ are reduced in the sense of (\ref{\en{EN}cox27-def}).
Finally, inserting into $b^2-4ac$ gives the discriminant $-4N$ in all cases. }%
    {}%
    {Also gehört $\tau_N$ zu $f_N$.
    Die Zahl $\sigma_N=i\sqrt N$ erfüllt $\sigma_N^2+N=0$, also gehört $\sigma_N$ zu $g_N$. 
    Die Form $g_N$ ist wegen $a=1$ primitiv.
    Weiter gilt für jedes $N\in\mathcal N$, dass der Koeffizient $c$ in $f_N$ (also $\frac N2$ bzw. $\frac{N+1}2$) ungerade und damit teilerfremd zu $a=2$ ist, also ist auch $f_N$ primitiv.
    Aus $N\geq 5$ folgt für alle Formen $|b|\leq a\leq c$. Außerdem ist jeweils $b\geq 0$, also sind alle $f_N$ und $g_N$ reduziert im Sinne von (\ref{\en{EN}cox27-def}).
    Schließlich liefert Einsetzen in $b^2-4ac$ in allen Fällen die Diskriminante $-4N$.}
\end{proof}

\begin{thm}\label{\en{EN}satzjv2}
    \transl{For all $\tau\in\mathbb H$ we have }%
    {}%
    {Für alle $\tau\in\mathbb H$ gilt}
    $$1728J(\tau)\cdot 1728J(2\tau) = \left(256v(\tau)+144\right)^3.$$
    \transl{Here $s=64\frac{\Delta(2\tau)}{\Delta(\tau)}$ and $v=\frac{(1+s)^2}{4s}$. }%
    {}%
    {Dabei ist $s=64\frac{\Delta(2\tau)}{\Delta(\tau)}$ und $v=\frac{(1+s)^2}{4s}$.}
\end{thm}
\begin{proof}
    \transl{Prop.~\ref{\en{EN}trafo-s} states that $s\lk\frac{-1}{2\tau}\rk=\frac{1}{s(\tau)}$. With $J=\frac{(1+4s)^3}{27s}$ from Thm.~\ref{\en{EN}theoJt} and the invariance $J(2\tau)=J\lk\frac{-1}{2\tau}\rk$ from \cite[Prop.~3.7]{\en{EN}Milla} it follows that: }%
    {}%
    {Satz \ref{\en{EN}trafo-s} besagt $s\lk\frac{-1}{2\tau}\rk=\frac{1}{s(\tau)}$. Mit $J=\frac{(1+4s)^3}{27s}$ aus Thm.~\ref{\en{EN}theoJt} und der Invarianz $J(2\tau)=J\lk\frac{-1}{2\tau}\rk$ aus \cite[Satz~3.7]{\en{EN}Milla} folgt:}
    $$J(2\tau)=J\lk\frac{-1}{2\tau}\rk=\frac{\left(1+4s\lk\frac{-1}{2\tau}\rk\right)^3}{27s\lk\frac{-1}{2\tau}\rk}=\frac{\left(1+4/s(\tau)\right)^3}{27/s(\tau)}=\frac{\left(s(\tau)+4\right)^3}{27s(\tau)^2}.$$
    \transl{Hence, with $s=s(\tau)$ and $1728^2=12^6=3^6\cdot 4^6=27^2\cdot 16^3$: }%
    {}%
    {Somit folgt mit $s=s(\tau)$ und $1728^2=12^6=3^6\cdot 4^6=27^2\cdot 16^3$:}
    $$1728J(\tau)\cdot 1728 J(2\tau)=1728^2\cdot\frac{(1+4s)^3}{27s}\cdot\frac{(s+4)^3}{27s^2}=\left(\frac{16(1+4s)(s+4)}{s}\right)^3.$$
    \transl{The definition $v=\frac{(1+s)^2}{4s}$ further gives }%
    {}%
    {Aus der Definition $v=\frac{(1+s)^2}{4s}$ folgt weiter}
    $$256v+144=\frac{64(1+s)^2}{s}+\frac{144s}{s}=\frac{64+272s+64s^2}{s}=\frac{16(1+4s)(s+4)}{s},$$
    \transl{so the statement of the proposition is proven. }%
    {}%
    {also ist die Aussage des Satzes bewiesen.}
\end{proof}

\begin{thm}\label{\en{EN}SatzJProdGanz}
    \transl{Let $J(\tau)$ be the absolute invariant of the lattice $L_\tau$, and let $N\in\mathcal N$ and $\tau=\tau_N$ as in Def.~\ref{\en{EN}def-tau-n}.
Then: }%
    {}%
    {Sei $J(\tau)$ die absolute Invariante des Gitters $L_\tau$, außerdem $N\in\mathcal N$ und $\tau=\tau_N$ wie in Def.~\ref{\en{EN}def-tau-n}.
    Dann gilt:}
    $$1728J(\tau)\cdot 1728J(2\tau)\in\mathbb Z.$$
\end{thm}
\begin{proof}\transl{Let $\tau=\tau_N$ and $\sigma_N=i\sqrt N$. Then $2\tau_N=\sigma_N$ for even $N$ and $2\tau_N=\sigma_N-1$ for odd $N$.
Since $j:=1728J$ is invariant under $\tau\mapsto\tau+1$, in both cases it follows that }%
    {}%
    {Sei $\tau=\tau_N$ und $\sigma_N=i\sqrt N$. Dann ist $2\tau_N=\sigma_N$ für gerades $N$ und $2\tau_N=\sigma_N-1$ für ungerades $N$.
    Weil $j:=1728J$ invariant unter $\tau\mapsto\tau+1$ ist, folgt in beiden Fällen}
    $$1728J(\tau_N)\cdot 1728J(2\tau_N)=j(\tau_N)\cdot j(\sigma_N).$$
    \transl{By Lemma~\ref{\en{EN}lem-formen}, $\tau_N$ and $\sigma_N$ belong to the primitive, reduced forms $f_N$ and $g_N$ with discriminant $D=-4N$.
These have different coefficients $a$, so they are distinct.
By \cite[Thm.~2.8]{\en{EN}Cox}, every primitive, positive definite form is equivalent to exactly one reduced form, so $f_N$ and $g_N$ are not equivalent to each other. }%
    {}%
    {Nach Lemma~\ref{\en{EN}lem-formen} gehören $\tau_N$ und $\sigma_N$ zu den primitiven, reduzierten Formen $f_N$ und $g_N$ mit Diskriminante $D=-4N$.
    Diese haben unterschiedliche Koeffizienten $a$, sind also verschieden.
    Nach \cite[Thm.~2.8]{\en{EN}Cox} ist jede primitive, positiv definite Form zu genau einer reduzierten Form äquivalent, also sind $f_N$ und $g_N$ nicht äquivalent zueinander.}

    \transl{For a reduced form $(a,b,c)$ with discriminant $-4N$, (\ref{\en{EN}cox27-def}) implies }%
    {}%
    {Für eine reduzierte Form $(a,b,c)$ mit Diskriminante $-4N$ gilt wegen (\ref{\en{EN}cox27-def})}
    $$4N=4ac-b^2\geq 4a^2-a^2=3a^2,\qquad\text{\en{thus}\de{also}}\qquad a\leq\sqrt{4N/3}.$$
    \transl{Thus only finitely many values of $a$ are possible, and since $|b|\leq a$, also only finitely many values of $b$. Then $c=(b^2+4N)/(4a)$ is already determined by $a$ and $b$.
If one checks these finitely many candidates for all ten $N\in\mathcal N$ (as in \cite[Exercise~2.9]{\en{EN}Cox}), one obtains in each case exactly two primitive reduced forms: $f_N$ and $g_N$. Hence the class number is $h(-4N)=2$. }%
    {}%
    {Somit kommen nur endlich viele Werte von $a$ in Frage, und wegen $|b|\leq a$ auch nur endlich viele Werte von $b$. Durch $a$ und $b$ ist dann $c=(b^2+4N)/(4a)$ bereits festgelegt.
    Wenn man (wie in \cite[Übung~2.9]{\en{EN}Cox}) diese endlich vielen Kandidaten für alle zehn $N\in\mathcal N$ durchtestet, erhält man jeweils genau zwei primitive reduzierte Formen: $f_N$ und $g_N$. Also ist die Klassenzahl $h(-4N)=2$.}
    
\transl{Therefore, by \cite[Prop.~13.2]{\en{EN}Cox}, the class equation for the discriminant $-4N$ reads }%
    {}%
    {Nach \cite[Prop.~13.2]{\en{EN}Cox} lautet die Klassengleichung zur Diskriminante $-4N$ deshalb}
    $$H_{-4N}(X)=\left(X-j(\tau_N)\right)\left(X-j(\sigma_N)\right).$$
    \transl{By \cite[Thm.~11.1]{\en{EN}Cox}, $j(\tau_N)$ and $j(\sigma_N)$ are algebraic integers, and $H_{-4N}$ has integer coefficients.
Hence the constant term is an integer as well: }%
    {}%
    {Nach \cite[Thm.~11.1]{\en{EN}Cox} sind $j(\tau_N)$ und $j(\sigma_N)$ ganzalgebraisch, und $H_{-4N}$ hat ganzzahlige Koeffizienten.
    Also ist auch das konstante Glied ganzzahlig:}\belowdisplayskip=-12pt
    $$j(\tau_N)\cdot j(\sigma_N)=1728J(\tau_N)\cdot 1728J(2\tau_N)\in\mathbb Z.$$
\end{proof}

\begin{thm}\label{\en{EN}SatzWerteVS}
    \transl{The values of $v$ and $s$ in Tab.~\ref{\en{EN}tabWerteVS} are exact. }%
    {}%
    {Die Werte von $v$ und $s$ aus Tab.~\ref{\en{EN}tabWerteVS} sind exakt.}
\end{thm}
\begin{table}[H]
\centering{\small
\begin{tabular}{c|ccccc}
$N$ & $1728J(\tau)\cdot1728J(2\tau)$ & $256v(\tau)$ & $v(\tau)$ & $s(\tau)$\\
\hline
$6$ & $2448^3$ & $2304$ & $9$ & $17 - 12 \sqrt{2}$\\
$10$ & $20880^3$ & $20736$ & $81$ & $161 - 72 \sqrt{5}$\\
$18$ & $614800^3$ & $614656$ & $2401$ & $4801 - 1960 \sqrt{6}$\\
$22$ & $2509200^3$ & $2509056$ & $9801$ & $19601 - 13860 \sqrt{2}$\\
$58$ & $24591258000^3$ & $24591257856$ & $96059601$ & $192119201 - 35675640 \sqrt{29}$\\
\hline
$5$ & $-880^3$ & $-1024$ & $-4$ & $-9 + 4 \sqrt{5}$\\
$9$ & $-12144^3$ & $-12288$ & $-48$ & $-97 + 56 \sqrt{3}$\\
$13$ & $-82800^3$ & $-82944$ & $-324$ & $-649 + 180 \sqrt{13}$\\
$25$ & $-6635376^3$ & $-6635520$ & $-25920$ & $-51841 + 23184 \sqrt{5}$\\
$37$ & $-199148400^3$ & $-199148544$ & $-777924$ & $-1555849 + 255780 \sqrt{37}$
\end{tabular}}
\caption{\transl{Exact values of $v$ and $s$ for $\tau=\tau_N$. }%
{}{Exakte Werte von $v$ und $s$ für $\tau=\tau_N$.}}
\label{\en{EN}tabWerteVS}
\end{table}

\begin{proof}
    \transl{First, Prop.~\ref{\en{EN}SatzJProdGanz} shows that $z:=1728J(\tau)\cdot 1728J(2\tau)$ is an integer. It therefore suffices to compute $z$ from the $q$-expansion of $J$ in
\cite[Thm.~4.5]{\en{EN}Milla} with a numerical error smaller than $0.5$ in order to obtain the exact values of $z$.
Furthermore, for all $\tau$ used here the value of $q=e^{2\pi i \tau}$ is real, so $v$ is real as well.
By Prop.~\ref{\en{EN}satzjv2} we have $z=(256v+144)^3$, and we need the uniquely determined \emph{real} solution $m$ of the equation $m^3=z$.
All computed values of $z$ can even be written as the cube of an \emph{integer} $m$; this is the form in which $1728J(\tau)\cdot 1728J(2\tau)$ is stated in Tab.~\ref{\en{EN}tabWerteVS}.
With Prop.~\ref{\en{EN}satzjv2} we thus have $z=(256v+144)^3=m^3$ and $256v=m-144$ (see the next column of Tab.~\ref{\en{EN}tabWerteVS}).

Finally, $v=\frac{(1+s)^2}{4s}$, so $4sv=1+2s+s^2$, that is, }%
    {}%
    {Zunächst folgt aus Satz \ref{\en{EN}SatzJProdGanz}, dass $z:=1728J(\tau)\cdot 1728J(2\tau)$ ganzzahlig ist. Es genügt also, $z$ mit Hilfe der $q$-Entwicklung von $J$ aus \cite[Thm.~4.5]{\en{EN}Milla} so genau zu berechnen, dass der numerische Fehler kleiner als $0\ko5$ ist, um die exakten Werte von $z$ zu erhalten.
    Weiter ist für alle verwendeten $\tau$ der Wert von $q=e^{2\pi i \tau}$ reellwertig, also ist auch $v$ reellwertig.
    Nach Satz \ref{\en{EN}satzjv2} gilt $z=(256v+144)^3$ und wir benötigen die eindeutig bestimmte \emph{reelle} Lösung $m$ der Gleichung $m^3=z$.
    Alle berechneten Werte von $z$ lassen sich sogar als dritte Potenz einer \emph{ganzen} Zahl $m$ schreiben, in dieser Form ist $1728J(\tau)\cdot 1728J(2\tau)$ in Tab.~\ref{\en{EN}tabWerteVS} angegeben.
    Mit Satz \ref{\en{EN}satzjv2} gilt also $z=(256v+144)^3=m^3$ und $256v=m-144$ (siehe die nächste Spalte in Tab.~\ref{\en{EN}tabWerteVS}).

    Schließlich gilt $v=\frac{(1+s)^2}{4s}$, also $4sv=1+2s+s^2$ bzw.}
    \begin{align}
        s^2+(2-4v)s+1=0.\label{\en{EN}quadsv}
    \end{align}
    \transl{We now solve this quadratic equation for $s$, using the computed value of $v$.
The factorization of (\ref{\en{EN}quadsv}) into linear factors shows that the product of the two roots is $1$ (Vieta's theorem).
From Prop.~\ref{\en{EN}satz1234} we know that $|s|< \frac{1}{8}$.
So Tab.~\ref{\en{EN}tabWerteVS} lists only the solution of (\ref{\en{EN}quadsv}) which satisfies this condition. The other solution is $1/s$. }%
    {}%
    {Diese quadratische Gleichung lösen wir nun mit dem berechneten Wert von $v$ nach $s$ auf.
    Aus der Linearfaktorzerlegung von (\ref{\en{EN}quadsv}) folgt, dass das Produkt der beiden Nullstellen $1$ ergibt (Satz von Vieta).
    Wir wissen aus Satz \ref{\en{EN}satz1234} dass $|s|< \frac{1}{8}$ ist.
    In Tab.~\ref{\en{EN}tabWerteVS} ist also nur die Lösung von (\ref{\en{EN}quadsv}) angegeben, die diese Bedingung erfüllt. Die andere Lösung ist $1/s$.}
\end{proof}

\begin{thm}\label{\en{EN}lambdaratio}
    \transl{For all $\tau_N$ from Def.~\ref{\en{EN}def-tau-n} we have }%
    {}%
    {Für alle $\tau_N$ aus Def.~\ref{\en{EN}def-tau-n} gilt}
    $$\lambda(\tau_N)\in\mathbb Q.$$
\end{thm}
\begin{proof}
    \transl{First let $\tau=\tau_N$ and $\tau'=\tfrac{-1}{2\tau}$. By Prop.~\ref{\en{EN}SatzWerteVS} and Tab.~\ref{\en{EN}tabWerteVS}, $s(\tau)$ lies in the field $K:=\mathbb Q(\sqrt{d_N})$ with squarefree $d_N\geq 2$, and $s(\tau)$ does not lie in $\mathbb Q$.
We now denote the nontrivial automorphism of $K$ over $\mathbb Q$ by $\kappa$, and we use $\kappa(s(\tau))$, $\kappa(j(\tau))$ and $\kappa(s_2(\tau))$ to prove that $\kappa(\lambda(\tau))=\lambda(\tau)$: }%
    {}%
    {Sei zunächst $\tau=\tau_N$ und $\tau'=\tfrac{-1}{2\tau}$. Nach Satz \ref{\en{EN}SatzWerteVS} und Tab.~\ref{\en{EN}tabWerteVS} liegt $s(\tau)$ im Körper $K:=\mathbb Q(\sqrt{d_N})$ mit quadratfreiem $d_N\geq 2$, und $s(\tau)$ liegt nicht in $\mathbb Q$.
    Wir bezeichnen nun den nichttrivialen Automorphismus von $K$ über $\mathbb Q$ mit $\kappa$ und beweisen nun mit Hilfe von $\kappa(s(\tau))$, $\kappa(j(\tau))$ und $\kappa(s_2(\tau))$, dass $\kappa(\lambda(\tau))=\lambda(\tau)$ ist:}
    
    \transl{By Prop.~\ref{\en{EN}SatzWerteVS} and Tab.~\ref{\en{EN}tabWerteVS} we have $v\in\mathbb Q$, and $s$ satisfies (\ref{\en{EN}quadsv}). Vieta's theorem shows that the product of the two solutions is $1$.
So the other solution of this equation is $1/s$. Since $s\notin\mathbb Q$, it follows that $\kappa(s(\tau))={1}/{s(\tau)}$. Hence, by Prop.~\ref{\en{EN}trafo-s}: }%
    {}%
    {Nach Satz \ref{\en{EN}SatzWerteVS} und Tab.~\ref{\en{EN}tabWerteVS} ist $v\in\mathbb Q$ und $s$ erfüllt (\ref{\en{EN}quadsv}). Aus dem Satz von Vieta folgt, dass das Produkt der beiden Lösungen $1$ ergibt.
    Die andere Lösung dieser Gleichung ist also $1/s$. Weil $s\notin\mathbb Q$ ist folgt $\kappa(s(\tau))={1}/{s(\tau)}$. Wegen Satz \ref{\en{EN}trafo-s} gilt also:}
    $$\kappa(s(\tau))=\tfrac{1}{s(\tau)}=s\lk\tfrac{-1}{2\tau}\rk=s(\tau').$$
    
    \transl{By Thm.~\ref{\en{EN}theoJt}, $j=1728J=\frac{64(1+4s)^3}{s}$ is a rational function of $s$ with rational coefficients. Since $s(\tau)\in K$, it follows that $j(\tau)\in K$ and hence }%
    {}%
    {Nach Thm.~\ref{\en{EN}theoJt} ist $j=1728J=\frac{64(1+4s)^3}{s}$ eine rationale Funktion von $s$ mit rationalen Koeffizienten. Weil $s(\tau)\in K$ ist, folgt $j(\tau)\in K$ und somit}
    $$\kappa(j(\tau)) = \kappa(j(s(\tau))) = j(\kappa(s(\tau)))
    =j(s(\tau'))= j(\tau')=j(\tfrac{-1}{2\tau})=j(2\tau).$$

    \transl{By Lem.~\ref{\en{EN}lem-formen}, $\tau$ and $i\sqrt{N}$ satisfy primitive equations $A+B\sigma+C\sigma^2=0$ with even $B$ and $AC-B^2/4=N$.
In \cite[Thm.~A1]{\en{EN}Masser1975}, Masser proves that for such $\sigma$ (which are not equivalent to $i$) one can write $s_2(\sigma)$ as a rational function of $j(\sigma)$. He derives this rational function explicitly in \cite[eq.~(106)]{\en{EN}Masser1975}: }%
    {}%
    {Nach Lem.~\ref{\en{EN}lem-formen} erfüllen $\tau$ und $i\sqrt{N}$ primitive Gleichungen $A+B\sigma+C\sigma^2=0$ mit geradem $B$ und $AC-B^2/4=N$.
    Masser beweist in \cite[Thm.~A1]{\en{EN}Masser1975} für solche $\sigma$ (die nicht zu $i$ äquivalent sind), dass man $s_2(\sigma)$ als rationale Funktion von $j(\sigma)$ schreiben kann. Diese rationale Funktion leitet er in \cite[Gl.~(106)]{\en{EN}Masser1975} explizit her:}
    \begin{align}s_2(\sigma)=R_N(j(\sigma))=6j\gamma_N+\frac{7j-6912}{j-1728},\qquad j=j(\sigma).\label{\en{EN}masser106}\end{align}
    \transl{Here Masser writes $\Psi=\frac{3}{2}s_2$ and $D=N$. He gives $\gamma=\gamma_N$ as a quotient of certain Taylor coefficients of the modular polynomial $\Phi_N(X,Y)$ about $(j,j)$. These are polynomials in $j$ with rational [even integer] coefficients which depend only on $N$. In the denominator, Thm.~\ref{\en{EN}theoJt} gives: $j-1728=1728(J-1)=64(1-8s)^2(1+s)/s$. By Prop.~\ref{\en{EN}satz1234}, this is nonzero.
Hence }%
    {}%
    {Dabei schreibt Masser $\Psi=\frac{3}{2}s_2$ und $D=N$. Er gibt $\gamma=\gamma_N$ als Quotient gewisser Taylorkoeffizienten des Modulpolynoms $\Phi_N(X,Y)$ um $(j,j)$ an. Diese sind Polynome in $j$ mit rationalen [sogar ganzzahligen] Koeffizienten, die nur von $N$ abhängen. Im Nenner gilt nach Thm.~\ref{\en{EN}theoJt}: $j-1728=1728(J-1)=64(1-8s)^2(1+s)/s$. Nach Satz \ref{\en{EN}satz1234} ist das nicht Null.
     Also gilt}
    $$s_2(\tau)=R_N(j(\tau)),\qquad s_2(2\tau)=R_N(j(2\tau)).$$
    \transl{With the conjugation $\kappa(j(\tau))=j(2\tau)$ (see above) and the invariance of $s_2$ from Prop.~\ref{\en{EN}s2modulsatz}, it follows that: }%
    {}%
    {Mit der Konjugation $\kappa(j(\tau))=j(2\tau)$ (s.o.) und der Invarianz von $s_2$ aus Satz~\ref{\en{EN}s2modulsatz} folgt:}
    $$\kappa(s_2(\tau))=\kappa(R_N(j(\tau)))=R_N(\kappa(j(\tau)))=R_N(j(2\tau))=s_2(2\tau)=s_2(\tfrac{-1}{2\tau})=s_2(\tau').$$
    
    \transl{By its definition, $\lambda=\Lambda(s,s_2)$ with a rational function $\Lambda\in\mathbb Q(X,Y)$. By Tab.~\ref{\en{EN}tabWerteVS} and eq.~(\ref{\en{EN}masser106}) we have $s\in K$ and $s_2\in K$, hence also $\lambda(\tau)\in K$. With $\kappa(s(\tau))=s(\tau')$ and $\kappa(s_2(\tau))=s_2(\tau')$ it follows that }%
    {}%
    {Nach seiner Definition ist $\lambda=\Lambda(s,s_2)$ mit einer rationalen Funktion $\Lambda\in\mathbb Q(X,Y)$. Nach Tab.~\ref{\en{EN}tabWerteVS} und Gl.~(\ref{\en{EN}masser106}) gilt $s\in K$ und $s_2\in K$, also auch $\lambda(\tau)\in K$. Mit $\kappa(s(\tau))=s(\tau')$ und $\kappa(s_2(\tau))=s_2(\tau')$ folgt}
    $$\kappa(\lambda(\tau))=\kappa(\Lambda(s(\tau),s_2(\tau)))=\Lambda(\kappa(s(\tau)),\kappa(s_2(\tau)))=\Lambda(s(\tau'),s_2(\tau'))=\lambda(\tau').$$
    \transl{Here we use the invariance $\lambda(\tau')=\lambda(\tfrac{-1}{2\tau})=\lambda(\tau)$ from Prop.~\ref{\en{EN}satzfricke} and obtain $\kappa(\lambda(\tau))=\lambda(\tau)$. So $\lambda$ is fixed by $\kappa$. Hence $\lambda(\tau)\in\mathbb Q$ is rational. }%
    {}%
    {Hier nutzen wir die Invarianz $\lambda(\tau')=\lambda(\tfrac{-1}{2\tau})=\lambda(\tau)$ aus Satz~\ref{\en{EN}satzfricke} und erhalten $\kappa(\lambda(\tau))=\lambda(\tau)$. Also wird $\lambda$ von $\kappa$ festgehalten. Somit ist $\lambda(\tau)\in\mathbb Q$ rational.}
\end{proof}

\begin{theo}\label{\en{EN}lamganz}
   \transl{For $N\in\mathcal N$, let $\tau_N$ be as in Def.~\ref{\en{EN}def-tau-n}, $f_N=(a_N,b_N,c_N)$ the corresponding form from Lemma~\ref{\en{EN}lem-formen} and $s(\tau_N)$ as in Tab.~\ref{\en{EN}tabWerteVS}.
Let $d_N$ be the squarefree natural number with $s(\tau_N)\in\mathbb Q(\sqrt{d_N})$ and }%
   {}%
   {Für $N\in\mathcal N$ sei $\tau_N$ wie in Def.~\ref{\en{EN}def-tau-n}, $f_N=(a_N,b_N,c_N)$ die zugehörige Form aus Lemma~\ref{\en{EN}lem-formen} und $s(\tau_N)$ wie in Tab.~\ref{\en{EN}tabWerteVS}.
   Sei $d_N$ die quadratfreie natürliche Zahl mit $s(\tau_N)\in\mathbb Q(\sqrt{d_N})$ und}
   $$W_N:=\begin{cases}
       \frac{1+\sqrt{d_N}}{2}&\text{\en{if}\de{falls}}\quad d_N\equiv 1 \pmod 4,\\[1mm]
       \sqrt{d_N}&\text{\en{else}\de{sonst}.}
   \end{cases}$$
   \transl{Furthermore, let $s(\tau_N)-1=u_N+r_N W_N$ with $u_N,r_N\in\mathbb Z$ and $\gamma_N:=\operatorname{gcd}(u_N,r_N)$.
Then for $B_N:=24(a_Nc_N)^2N\gamma_N$ we have: }%
   {}%
   {Sei weiter $s(\tau_N)-1=u_N+r_N W_N$ mit $u_N,r_N\in\mathbb Z$ und $\gamma_N:=\operatorname{ggT}(u_N,r_N)$.
   Dann gilt für $B_N:=24(a_Nc_N)^2N\gamma_N$:}
   $$B_N\,\lambda(\tau_N)\in\mathbb Z.$$
   \transl{In particular, the denominator of $\lambda(\tau_N)$ divides $B_N$. }%
   {}%
   {Insbesondere ist der Nenner von $\lambda(\tau_N)$ ein Teiler von $B_N$.}
\end{theo}

\begin{proof}
    \transl{We abbreviate $\tau=\tau_N$, $s=s(\tau_N)$, $\lambda=\lambda(\tau_N)$ and $ac=a_Nc_N$, and set }%
    {}%
    {Wir schreiben kurz $\tau=\tau_N$, $s=s(\tau_N)$, $\lambda=\lambda(\tau_N)$ und $ac=a_Nc_N$ und setzen}
    \begin{align*}
    X_2:=(ac)^2\sqrt{-4N}\,\frac{E_2^*(\tau)}{\eta^4(\tau)},\qquad
    X_4:=\frac{E_4(\tau)}{4(1+4s)\eta(\tau)^8},\qquad
    X_6:=\frac{E_6(\tau)}{8(1-8s)\eta(\tau)^{12}}.
    \end{align*}
    \transl{Here $\eta$ denotes the Dedekind $\eta$ function from Prop.~\ref{\en{EN}satzproddelta} with $1728\eta^{24}=E_4^3-E_6^2$.
We have }%
    {}%
    {Dabei bezeichnet $\eta$ die Dedekind'sche $\eta$-Funktion aus Satz \ref{\en{EN}satzproddelta} mit $1728\eta^{24}=E_4^3-E_6^2$.
 Es gilt}
    \begin{align*}
        X_4^3&=\frac{E_4^3}{\eta^{24}}\cdot\frac{1}{4^3(1+4s)^3}
              =\frac{1728J}{4^3(1+4s)^3}
              =\frac1s,\\
        X_6^2&=\frac{E_6^2}{\eta^{24}}\cdot\frac{1}{8^2(1-8s)^2}
              =\frac{1728(J-1)}{8^2(1-8s)^2}
              =\frac{1+s}{s}=1+\frac{1}{s}.
    \end{align*}
    \transl{By Tab.~\ref{\en{EN}tabWerteVS} we have $v(\tau)\in\mathbb Z$. So $s$ and $1/s$, being roots of the monic polynomial $x^2+(2-4v)x+1\in\mathbb Z[x]$, are algebraic integers, and consequently so are $X_4$ and $X_6$.
Finally, $X_2$ is an algebraic integer by \cite[Thm.~B.9]{\en{EN}Milla}, since $f_N$ has discriminant $-4N$. }%
    {}%
    {Nach Tab.~\ref{\en{EN}tabWerteVS} ist $v(\tau)\in\mathbb Z$. Also sind $s$ und $1/s$ als Nullstellen des normierten Polynoms $x^2+(2-4v)x+1\in\mathbb Z[x]$ ganzalgebraisch und folglich auch $X_4$ und $X_6$.
    Schließlich ist $X_2$ nach \cite[Thm.~B.9]{\en{EN}Milla} ganzalgebraisch, denn $f_N$ hat die Diskriminante $-4N$.}

    \transl{From the definitions of $\lambda$, $s_2$ and the $X_k$ it follows that }%
    {}%
    {Aus der Definition von $\lambda$ und $s_2$ und den $X_k$ folgt}
    \begin{align*}
    6(1-s)\lambda &=(1-2s)-\frac{(1+s)(1-8s)}{1+4s}\cdot\frac{E_4}{E_6}\cdot E_2^*\\
        &=(1-2s)-(1+s)\frac{X_4}{2X_6}\cdot\frac{X_2}{(ac)^2\sqrt{-4N}}.
    \end{align*}
    \transl{From $X_6^2=\frac{1+s}{s}$ it follows that $\frac{1+s}{X_6}=sX_6$, and therefore }%
    {}%
    {Aus $X_6^2=\frac{1+s}{s}$ folgt $\frac{1+s}{X_6}=sX_6$ und damit}
    \begin{align*}
        6(1-s)\lambda &=(1-2s)-\frac{sX_2X_4X_6}{2(ac)^2\sqrt{-4N}}.
    \end{align*}
    \transl{Since $\sqrt{-4N}=2\sqrt{-N}$, multiplying by $4N(ac)^2$ gives }%
    {}%
    {Wegen $\sqrt{-4N}=2\sqrt{-N}$ ergibt eine Multiplikation mit $4N(ac)^2$}
    \begin{align}\label{\en{EN}schlue}
        \underbrace{24(ac)^2N\lambda}_{=:R}\cdot(1-s)
        =\underbrace{4(ac)^2N(1-2s)+\sqrt{-N}\,sX_2X_4X_6}_{=:Z}.
    \end{align}
    \transl{$Z$ is a sum of products of algebraic integers, so $Z$ is an algebraic integer as well.
Since $\lambda\in\mathbb Q$ (Prop.~\ref{\en{EN}lambdaratio}), we have $R\in\mathbb Q$.
Let $K=\mathbb Q(\sqrt{d_N})$. As $d_N$ is squarefree, $\{1,W_N\}$ is an integral basis of $K$, i.e.\ the algebraic integers in $K$ are exactly the numbers $z_1+z_2W_N$ with $z_1,z_2\in\mathbb Z$ (see e.g.\ \cite{\en{EN}Cox}).
Since $s\in K$ is an algebraic integer, we have $s-1=u_N+r_NW_N$ with $u_N,r_N\in\mathbb Z$. }%
    {}%
    {$Z$ ist eine Summe von Produkten ganzalgebraischer Zahlen, also ist $Z$ auch ganzalgebraisch.
    Wegen $\lambda\in\mathbb Q$ (Satz~\ref{\en{EN}lambdaratio}) ist $R\in\mathbb Q$.
    Sei $K=\mathbb Q(\sqrt{d_N})$. Da $d_N$ quadratfrei ist, ist $\{1,W_N\}$ eine Ganzheitsbasis von $K$, d.h. die ganzalgebraischen Zahlen in $K$ sind genau die Zahlen $z_1+z_2W_N$ mit $z_1,z_2\in\mathbb Z$ (siehe z.B. \cite{\en{EN}Cox}).
    Weil $s\in K$ ganzalgebraisch ist, gilt $s-1=u_N+r_NW_N$ mit $u_N,r_N\in\mathbb Z$.}
    \transl{Since, along with $Z$, }%
    {}%
    {Weil mit $Z$ auch}
    $$-Z=R(s-1)=Ru_N+Rr_NW_N$$
    \transl{is also an algebraic integer in $K$, it follows that $Ru_N\in\mathbb Z$ and $Rr_N\in\mathbb Z$.
By Bézout, the greatest common divisor can be written as $\gamma_N=ku_N+lr_N$ with integers $k\in\mathbb Z$ and $l\in\mathbb Z$, i.e. }%
    {}%
    {eine ganzalgebraische Zahl in $K$ ist, folgt $Ru_N\in\mathbb Z$ und $Rr_N\in\mathbb Z$.
    Nach Bézout kann man den $\operatorname{ggT}$ als $\gamma_N=ku_N+lr_N$ mit ganzzahligen $k\in\mathbb Z$ und $l\in\mathbb Z$ darstellen, d.h.}
    $$\gamma_NR=k\cdot(Ru_N)+l\cdot(Rr_N)\in\mathbb Z$$
    \transl{and hence $B_N\lambda\in\mathbb Z$. }%
    {}%
    {und somit $B_N\lambda\in\mathbb Z$.}
\end{proof}

\pagebreak
    \begin{thm}\label{\en{EN}SatzWerteLambda}
    \transl{The values of $\lambda(\tau_N)$ in Tab.~\ref{\en{EN}tabbn} are exact. }%
    {}%
    {Die Werte von $\lambda(\tau_N)$ aus Tab.~\ref{\en{EN}tabbn} sind exakt.}
\end{thm}
\begin{table}[H]
\centering\small
\setlength{\tabcolsep}{2.5pt}
\renewcommand{\arraystretch}{1.5}
\makebox[\textwidth][c]{%
\begin{tabular}{c|c|c|c|c|r|r|r|r|r|c}
$N$ & $\tau_N$ & $f_N$ & $a_Nc_N$ & $d_N$ & $u_N$ & $r_N$ & $\gamma_N$ & $B_N$ & $B_N\lambda(\tau_N)$ & $\lambda(\tau_N)$ \\ \hline
$6$  & $\frac{i\sqrt6}{2}$       & $(2,0,3)$  & $6$  & $2$  & $16$ & $-12$ & $4$ & $20\,736$ & $2\,592$ & $\frac{1}{8}$ \\
$10$ & $\frac{i\sqrt{10}}{2}$    & $(2,0,5)$  & $10$ & $5$  & $232$ & $-144$ & $8$ & $192\,000$ & $19\,200$ & $\frac{1}{10}$ \\
$18$ & $\frac{3i\sqrt2}{2}$      & $(2,0,9)$  & $18$ & $6$  & $4\,800$ & $-1\,960$ & $40$ & $5\,598\,720$ & $419\,904$ & $\frac{3}{40}$ \\
$22$ & $\frac{i\sqrt{22}}{2}$    & $(2,0,11)$ & $22$ & $2$  & $19\,600$ & $-13\,860$ & $140$ & $35\,777\,280$ & $2\,427\,744$ & $\frac{19}{280}$ \\
$58$ & $\frac{i\sqrt{58}}{2}$    & $(2,0,29)$ & $58$ & $29$ & $227\,794\,840$ & $-71\,351\,280$ & $3\,640$ & $17\,044\,984\,320$ & $712\,414\,464$ & $\frac{1103}{26390}$ \\ \hline
$5$  & $\frac{-1+i\sqrt5}{2}$    & $(2,2,3)$  & $6$  & $5$  & $-14$ & $8$ & $2$ & $8\,640$ & $1\,296$ & $\frac{3}{20}$ \\
$9$  & $\frac{-1+3i}{2}$         & $(2,2,5)$  & $10$ & $3$  & $-98$ & $56$ & $14$ & $302\,400$ & $32\,400$ & $\frac{3}{28}$ \\
$13$ & $\frac{-1+i\sqrt{13}}{2}$ & $(2,2,7)$  & $14$ & $13$ & $-830$ & $360$ & $10$ & $611\,520$ & $54\,096$ & $\frac{23}{260}$ \\
$25$ & $\frac{-1+5i}{2}$         & $(2,2,13)$ & $26$ & $5$  & $-75\,026$ & $46\,368$ & $322$ & $130\,603\,200$ & $8\,314\,800$ & $\frac{41}{644}$ \\
$37$ & $\frac{-1+i\sqrt{37}}{2}$ & $(2,2,19)$ & $38$ & $37$ & $-1\,811\,630$ & $511\,560$ & $290$ & $371\,858\,880$ & $19\,459\,344$ & $\frac{1123}{21460}$
\end{tabular}}\vspace*{2mm}
\caption{\transl{Auxiliary quantities for the determination of }%
{}{Hilfsgrößen zur Bestimmung von} $\lambda(\tau_N)$.}
\label{\en{EN}tabbn}
\end{table}
\begin{proof}\transl{Let $N\in\mathcal N$ and let $f_N=(a_N,b_N,c_N)$ be the form from Lemma~\ref{\en{EN}lem-formen}.
The values of $s(\tau_N)$ in Tab.~\ref{\en{EN}tabWerteVS} are exact by Prop.~\ref{\en{EN}SatzWerteVS}.
From them we read off $d_N$, decompose $s(\tau_N)-1=u_N+r_NW_N$ as in Thm.~\ref{\en{EN}lamganz}
and obtain $\gamma_N=\operatorname{gcd}(u_N,r_N)$ as well as }%
{}%
{Sei $N\in\mathcal N$ und $f_N=(a_N,b_N,c_N)$ die Form aus Lemma~\ref{\en{EN}lem-formen}.
    Die Werte von $s(\tau_N)$ aus Tab.~\ref{\en{EN}tabWerteVS} sind nach Satz~\ref{\en{EN}SatzWerteVS} exakt.
    Aus ihnen lesen wir $d_N$ ab, zerlegen $s(\tau_N)-1=u_N+r_NW_N$ wie in Thm.~\ref{\en{EN}lamganz}
    und erhalten $\gamma_N=\operatorname{ggT}(u_N,r_N)$ sowie}
    $$B_N=24(a_Nc_N)^2N\gamma_N.$$
    \transl{By Thm.~\ref{\en{EN}lamganz}, $B_N\lambda(\tau_N)$ is an integer.
It therefore suffices to compute $\lambda(\tau_N)$ from its series representation accurately enough that the error in $B_N\lambda(\tau_N)$ is smaller than $0.5$.
Rounding to the nearest integer then gives the exact value of $B_N\lambda(\tau_N)$.
Finally, the last column of Tab.~\ref{\en{EN}tabbn} states
$\lambda(\tau_N)$ as a reduced fraction. }%
    {}%
    {Nach Thm.~\ref{\en{EN}lamganz} ist $B_N\lambda(\tau_N)$ eine ganze Zahl.
    Es genügt also, $\lambda(\tau_N)$ mit Hilfe seiner Reihendarstellung so genau zu berechnen,
    dass der Fehler von $B_N\lambda(\tau_N)$ kleiner als $0\ko5$ ist.
    Runden auf die nächste ganze Zahl liefert dann den exakten Wert von $B_N\lambda(\tau_N)$.
    In der letzten Spalte von Tab.~\ref{\en{EN}tabbn} ist schließlich
    $\lambda(\tau_N)$ als gekürzter Bruch angegeben.}
\end{proof}

\begin{lem}\label{\en{EN}lemsieben}
    \transl{For $\tau_7=\frac{1+i\sqrt{7}}{2}$ we have: }%
    {}%
    {Für $\tau_7=\frac{1+i\sqrt{7}}{2}$ gilt:}
    $$v(\tau_7)=-\frac{3969}{256}\qquad\und\qquad\lambda(\tau_7)=\frac{8}{65}.$$
\end{lem}
\begin{proof}
    \transl{From \cite[Prop.~10.7]{\en{EN}Milla} we get $1728J(\tau_7)=-15^3$. First we determine $s(\tau_7)$ with the help of $J(\tau_7)$. Thm.~\ref{\en{EN}theoJt} gives: }%
    {}%
    {Aus \cite[Satz~10.7]{\en{EN}Milla} folgt $1728J(\tau_7)=-15^3$. Zuerst bestimmen wir $s(\tau_7)$ mit Hilfe von $J(\tau_7)$. Mit Thm.~\ref{\en{EN}theoJt} folgt:}
    $$\frac{-15^3}{12^3}=J(\tau_7)=\frac{(1+4s)^3}{27s}.$$
\transl{But $q(\tau_7)=e^{2\pi i \tau_7}=-e^{-\pi\sqrt7}$ is real, so $s=s(\tau_7)$ is real by the product formula in Prop.~\ref{\en{EN}prods}.
So we need the real roots of $f(s)=64(1+4s)^3+3375s$. One real root is given by $f(\frac{-1}{64})=0$.
However, since $f'(s)=768(1+4s)^2+3375>0$, $f$ is strictly increasing and therefore has exactly one real root. Hence: }%
{}%
{Aber $q(\tau_7)=e^{2\pi i \tau_7}=-e^{-\pi\sqrt7}$ ist reell, also ist $s=s(\tau_7)$ wegen der Produktformel in Satz~\ref{\en{EN}prods} reell.
Wir benötigen also die reellen Nullstellen von $f(s)=64(1+4s)^3+3375s$. Eine reelle Nullstelle liegt bei $f(\frac{-1}{64})=0$.
Wegen $f'(s)=768(1+4s)^2+3375>0$ ist $f$ aber streng monoton steigend und hat also nur genau eine reelle Nullstelle. Es gilt also:}
$$s(\tau_7)=-\frac{1}{64}.$$
\transl{This gives $v(\tau_7)=\tfrac{(1+s)^2}{4s}=-\tfrac{3969}{256}$.
By \cite[Prop.~10.11]{\en{EN}Milla} we have $s_2(\tau_7)=\frac{5}{21}$, and hence: }%
{}%
{Daraus folgt $v(\tau_7)=\tfrac{(1+s)^2}{4s}=-\tfrac{3969}{256}$.
Nach \cite[Satz~10.11]{\en{EN}Milla} gilt $s_2(\tau_7)=\frac{5}{21}$ und somit:}\belowdisplayskip=-12pt
$$\lambda(\tau_7) = \frac{1-2s}{6(1-s)}-\frac{(1+s)(1-8s)}{6(1+4s)(1-s)}\cdot s_2(\tau_7)=\frac{11}{65}-\frac{63}{325}\cdot\frac{5}{21}=\frac{8}{65}.$$
\end{proof}

\pagebreak
\begin{theo}\label{\en{EN}theoformeln12}
\transl{For the twelve values of $N$ in the following table and the corresponding values of $\tau_N$, $v_N=v(\tau_N)$ and $\lambda(\tau_N)=\frac{a_N}{b_N}$ (as a reduced fraction) we have: }%
{}%
{Für die zwölf Werte von $N$ in der folgenden Tabelle und den entsprechenden Werten von $\tau_N$, $v_N=v(\tau_N)$ und $\lambda(\tau_N)=\frac{a_N}{b_N}$ (gekürzt) gilt:}
\begin{align*}
\sum_{n=0}^\infty \frac{(4n)!}{(n!)^4}\cdot\frac{a_N+b_N\,n}{(256v_N)^n}=\frac{c_N}{\pi}
\qquad\text{\mitt}\qquad
c_N=\frac{b_N}{2\im(\tau_N)\sqrt{1-\frac1{v_N}}}.
\end{align*}
\transl{These are twelve rational hypergeometric formulae for computing $\pi$. Their coefficients $a_N$, $b_N$, $c_N$ and $256v_N$ are listed in the following table: }%
{}%
{Das sind zwölf rationale hypergeometrische Formeln zur Berechnung von $\pi$. Ihre Koeffizienten $a_N$, $b_N$, $c_N$ und $256v_N$ stehen in der folgenden Tabelle:}\\[2mm]
{\small\renewcommand{\arraystretch}{1.4}\setlength{\tabcolsep}{4pt}
\begin{tabular}{c|c|c|c|c|c|c|c}
$N$ & $\tau_N$ & $v(\tau_N)$ & $\lambda(\tau_N)$ & $256v_N$ & $a_N+b_N n$ & $c_N$ & \en{source}\de{Quelle} \\ \hline
$4$  & $i$                    & $\frac{81}{32}$     & $\frac{1}{7}$       & $2^3\,3^4$          & $1+7n$      & $\frac{9}{2}$ & \cite[(5.5.16)]{\en{EN}Borwein:1987:agm} \\
$6$  & $\frac{i\sqrt{6}}{2}$  & $9$                 & $\frac{1}{8}$       & $2^8\,3^2$          & $1+8n$      & $2\sqrt3$ & \cite[\en{eq.}\de{Gl.} (40)]{\en{EN}rama1914} \\
$10$ & $\frac{i\sqrt{10}}{2}$ & $81$                & $\frac{1}{10}$      & $2^8\,3^4$          & $1+10n$     & $\frac{9\sqrt2}{4}$ & \cite[\en{eq.}\de{Gl.} (41)]{\en{EN}rama1914} \\
$18$ & $\frac{3i\sqrt{2}}{2}$ & $7^4$              & $\frac{3}{40}$      & $2^8\,7^4$          & $3+40n$     & $\frac{49\sqrt3}{9}$ & \cite[\en{eq.}\de{Gl.} (42)]{\en{EN}rama1914} \\
$22$ & $\frac{i\sqrt{22}}{2}$ & $99^2$              & $\frac{19}{280}$    & $2^8\,3^4\,11^2$ & $19+280n$   & $18\sqrt{11}$ & \cite[\en{eq.}\de{Gl.} (43)]{\en{EN}rama1914} \\
$58$ & $\frac{i\sqrt{58}}{2}$ & $99^4$              & $\frac{1103}{26390}$ & $2^8\,3^8\,11^4$ & $1103+26390n$ & $\frac{9801\sqrt2}{4}$ & \cite[\en{eq.}\de{Gl.} (44)]{\en{EN}rama1914} \\ \hline
$5$  & $\frac{-1+i\sqrt{5}}{2}$  & $-4$              & $\frac{3}{20}$      & $-2^{10}$              & $3+20n$     & $8$ & \cite[\en{eq.}\de{Gl.} (35)]{\en{EN}rama1914} \\
$7$  & $\frac{-1+i\sqrt{7}}{2}$  & $-\frac{3969}{256}$ & $\frac{8}{65}$    & $-3^4\,7^2$         & $8+65n$     & $9\sqrt7$ & \cite[(5.5.17)]{\en{EN}Borwein:1987:agm} \\
$9$  & $\frac{-1+3i}{2}$         & $-48$             & $\frac{3}{28}$      & $-2^{12}\,3$        & $3+28n$     & $\frac{16\sqrt3}{3}$ & \cite[\en{eq.}\de{Gl.} (36)]{\en{EN}rama1914} \\
$13$ & $\frac{-1+i\sqrt{13}}{2}$ & $-324$            & $\frac{23}{260}$    & $-2^{10}\,3^4$      & $23+260n$   & $72$ & \cite[\en{eq.}\de{Gl.} (37)]{\en{EN}rama1914} \\
$25$ & $\frac{-1+5i}{2}$         & $-25920$          & $\frac{41}{644}$    & $-2^{14}\,3^4\,5$ & $41+644n$  & $\frac{288\sqrt5}{5}$ & \cite[\en{eq.}\de{Gl.} (38)]{\en{EN}rama1914} \\
$37$ & $\frac{-1+i\sqrt{37}}{2}$ & $-882^2$         & $\frac{1123}{21460}$ & $-2^{10}\,3^4\,7^4$ & $1123+21460n$ & $3528$ & \cite[\en{eq.}\de{Gl.} (39)]{\en{EN}rama1914}
\end{tabular}}\\[2mm]
\transl{Also given is the earliest publication, by Ramanujan (1914) or the Borwein brothers\footnote{The formulae for $N\in\{4;7\}$ are not stated explicitly by the Borweins, but one can insert $g_4$ and $\alpha(4)$ from their Tab.~5.2b into (5.5.16) with $N=4$; or $G_7$ and $\alpha(7)$ from Tab.~5.2a into (5.5.17) with $N=7$.} (1987). }%
{}%
{Angegeben ist auch die früheste Veröffentlichung durch Ramanujan (1914) oder die Borwein-Brüder\footnote{Die Formeln für $N\in\{4;7\}$ stehen nicht explizit bei den Borweins, aber man kann $g_4$ und $\alpha(4)$ aus ihrer Tab.~5.2b in (5.5.16) mit $N=4$ einsetzen; bzw. $G_7$ und $\alpha(7)$ aus Tab.~5.2a in (5.5.17) mit $N=7$.} (1987).}
\transl{For $N=58$ we obtain Ramanujan's fastest formula for $\pi$: }%
{}%
{Für $N=58$ erhalten wir Ramanujans schnellste $\pi$-Formel:}
\begin{align*}
\frac{9801}{\sqrt8\,\pi}=\sum_{n=0}^\infty\frac{(4n)!}{(n!)^4}\cdot\frac{1103+26390\,n}{396^{4n}}.
\end{align*}
\end{theo}

\begin{proof}
\transl{For $\im(\tau)>1$, Theorem \ref{\en{EN}theowfstr} gives, with $w=\frac1v$: }%
{}%
{Für $\im(\tau)>1$ gilt mit $w=\frac1v$ nach Theorem \ref{\en{EN}theowfstr}:}
\begin{align*}
         \sum_{n=0}^\infty \frac{(4n)!}{(n!)^4}\frac{n+\lambda}{(256v)^n} =\frac {1} {2\pi\im(\tau)\sqrt{1-\frac{1}{v}}}.
\end{align*}
\transl{With $\lambda(\tau_N)=a_N/b_N$, multiplying by $b_N$ gives: }%
{}%
{Mit $\lambda(\tau_N)=a_N/b_N$ folgt daraus, wenn wir mit $b_N$ multiplizieren:}
\begin{align*}
         \sum_{n=0}^\infty \frac{(4n)!}{(n!)^4}\frac{a_N+b_N\cdot n}{(256v_N)^n} =\frac{c_N}{\pi}\qquad\text{\mitt}\qquad c_N:=\frac {b_N} {2\im(\tau_N)\sqrt{1-\frac{1}{v_N}}}.
\end{align*}
\transl{We have proven the exactness and correctness of the values of $v(\tau_N)$ and $\lambda(\tau_N)$ in Thm.~\ref{\en{EN}theo-i} for $N=4$; in Lemma~\ref{\en{EN}lemsieben} for $N=7$; and in Prop.~\ref{\en{EN}SatzWerteVS} and Prop.~\ref{\en{EN}SatzWerteLambda} for the other $N$.
So the table in Thm.~\ref{\en{EN}theoformeln12} merely summarizes these coefficients; each row of the table corresponds to one of the twelve formulae for $\pi$. For Ramanujan's fastest formula we use $2^8\,3^8\,11^4=396^4$ and }%
{}%
{Die Exaktheit und Korrektheit der Werte von $v(\tau_N)$ und $\lambda(\tau_N)$ haben wir für $N=4$ in Thm.~\ref{\en{EN}theo-i}; für $N=7$ in Lemma~\ref{\en{EN}lemsieben}; für die anderen $N$ in Satz~\ref{\en{EN}SatzWerteVS} und Satz~\ref{\en{EN}SatzWerteLambda} bewiesen.
Die Tabelle in Thm.~\ref{\en{EN}theoformeln12} fasst diese Koeffizienten also nur zusammen, jede Zeile der Tabelle entspricht dabei einer der zwölf $\pi$-Formeln. Für Ramanujans schnellste Formel verwenden wir $2^8\,3^8\,11^4=396^4$ und}\belowdisplayskip=-12pt
$$c_{58}=\frac {b_{58}} {2\im(\tau_{58})\sqrt{1-\frac{1}{v_{58}}}}=\frac{26390}{\sqrt{58}\,\sqrt{1-\frac{1}{99^4}}}=\frac{9801\sqrt2}{4}=\frac{9801}{\sqrt{8}}.$$
\end{proof}

\pagebreak
\begin{bem}
\transl{By the ratio test, the Ramanujan series converges at a rate of $\log_{10}(99^4)\approx7\ko98$ decimal places per term. More precisely, if only the first $n$ terms ($k=0\ldots n-1$) are used and $\pi_n$ denotes the resulting approximation of $\pi$, the truncation error satisfies:
$$\left|\pi_n-\pi\right|<99^{-4n}\,\frac{9801\sqrt{\pi}}{1820\sqrt{n}}.$$
Even sharper estimates for this truncation error are proved in \cite[Cor.~1]{\en{EN}MillaChenJMAA} and in \cite[(19)]{\en{EN}Milla2022}.}%
{}{Die Konvergenzgeschwindigkeit der Ramanujan-Reihe folgt aus dem Quotientenkriterium zu $\log_{10}(99^4)\approx7\ko98$ Dezimalen pro Summand. Genauer gilt: Wenn man nur die ersten $n$ Summanden ($k=0\ldots n-1$) verwendet und die daraus resultierende Näherung für $\pi$ mit $\pi_n$ bezeichnet, gilt für den Abschneidefehler:
$$\left|\tilde \pi_n-\pi\right|<99^{-4n}\,\frac{9801\sqrt{\pi}}{1820\sqrt{n}}.$$
Noch genauere Abschätzungen dieses Abschneidefehlers sind in \cite[Kor.~1]{\en{EN}MillaChenJMAA} und in \cite[(19)]{\en{EN}Milla2022} bewiesen.}
\end{bem}

\vfill

\section*{\en{Declaration on the Use of AI}\de{Erklärung zur KI-Nutzung}}\label{\en{EN}declAI}
\transl{The German version was written by the author himself, then translated into English using Claude (Anthropic) and carefully checked. In terms of content, Claude contributed suggestions during drafting and checking, in particular the idea of proving Thm.~\ref{\en{EN}theoJt} via Lem.~\ref{\en{EN}lemabe}.}%
{}%
{Die deutsche Version wurde vom Autor selbst formuliert, danach mit Claude (Anthropic) ins Englische übersetzt und sorgfältig geprüft. Inhaltlich lieferte Claude Anregungen bei Entwürfen und Kontrollen; insbesondere die Idee, Thm.~\ref{\en{EN}theoJt} über Lem.~\ref{\en{EN}lemabe} zu beweisen.}

\vspace*{2cm}

\label{\en{EN}literat}
{\fancyhead[OL]{\emph{\en{References}\de{Literatur}}}
\bibliographystyle{plain}

\begin{thebibliography}{10}
\medskip

\bibitem{\en{EN}Borwein:1987:agm}
Jonathan~M.~Borwein and Peter~B.~Borwein.
\newblock {\em Pi and the AGM: A Study in the Analytic Number Theory and Computational Complexity}.
\newblock Wiley-Interscience, New York, 1987.
\smallskip

\bibitem{\en{EN}CohenGuillera}
Henri Cohen and Jesús Guillera.
\newblock Rational Hypergeometric Ramanujan Identities for $1/\pi^c$: Survey and Generalizations.
\newblock preprint, 2021.
\newblock {\scriptsize\url{https://arxiv.org/abs/2101.12592}}.
\smallskip

\bibitem{\en{EN}CGG}
Imin Chen, Gleb Glebov and Ritesh Goenka.
\newblock Chudnovsky-Ramanujan type formulae for non-compact arithmetic triangle groups.
\newblock {\em Journal of Number Theory} 241, 603-654, 2022.
\newblock {\scriptsize\url{https://doi.org/10.1016/j.jnt.2022.02.013}}.
\newblock {\scriptsize\url{https://arxiv.org/abs/1909.07350}}.
\smallskip

\bibitem{\en{EN}Cox}
David A. Cox.
\newblock Primes of the form $x^2+ny^2$: Fermat, Class Field Theory, and Complex Multiplication.
\newblock 3rd ed., AMS Chelsea Publishing, Vol.~387, 2022.
\smallskip

\bibitem{\en{EN}Masser1975}
David~W.~Masser.
\newblock {\em Elliptic Functions and Transcendence}.
\newblock Springer, Berlin, Heidelberg, 1975.
\smallskip

\bibitem{\en{EN}Milla}
Lorenz Milla.
\newblock A detailed proof of the Chudnovsky formula with means of basic complex analysis.
\newblock preprint (v6), 2021.
\newblock {\scriptsize\url{https://arxiv.org/abs/1809.00533}}.
\smallskip

\bibitem{\en{EN}Milla2022}
Lorenz Milla.
\newblock Asymptotic expansions for the truncation error in Ramanujan-type series.
\newblock {\em Ramanujan Journal} 59(3), 729-744, 2022.
\newblock  {\scriptsize\url{https://doi.org/10.1007/s11139-022-00608-x}}.\\
\newblock 
\en{Free view-only full-text article:}\de{Frei zugängliche Leseversion:} {\scriptsize\url{https://rdcu.be/cT2Sz}}.
\smallskip

\bibitem{\en{EN}MillaChenJMAA}
Lorenz Milla, Chao-Ping Chen.
\newblock Asymptotic expansions of truncated hypergeometric series for $1/\pi$.
\newblock {\em Journal of Mathematical Analysis and Applications}, Volume 541, Issue 1, 2025.
\newblock {\scriptsize\url{https://doi.org/10.1016/j.jmaa.2024.128672}}.
\newblock {\scriptsize\url{https://arxiv.org/abs/2401.05419}}.
\smallskip

\bibitem{\en{EN}rama1914}
Srinivasa Ramanujan.
\newblock Modular equations and approximations to $ \pi $.
\newblock {\em Quarterly Journal of Mathematics}, 45:180, 350--372, 1914.
\newblock
  {\scriptsize\url{http://ramanujan.sirinudi.org/Volumes/published/ram06.pdf}}.
\smallskip

\end{thebibliography}
{\raggedright

}}

  \vfill\pagebreak
  
  \enfalse
  \invisiblepart{Deutsche Version}

\end{document}